\documentclass[amsfonts,refcheck,11pt,verbatim,righttag]{amsart}

\usepackage{amssymb,mathrsfs,hyperref,bm}

\usepackage{graphicx,color,tikz,caption,subcaption}
\RequirePackage{yhmath} 

\numberwithin{equation}{section}
\theoremstyle{plain}
\usepackage[utf8]{inputenc}  
\usepackage[T1]{fontenc}

\usepackage{lmodern}
\usepackage{bm}
\usepackage[english]{babel}

\usepackage{enumitem}
\usepackage{float}
\usepackage{indentfirst}
\usepackage{mathtools}
\usepackage{dsfont} 
\usepackage{epigraph}
\usepackage{hyperref}
\usepackage{url}
\hypersetup{colorlinks,citecolor=blue,filecolor=blue,linkcolor=blue,urlcolor=blue,pdfauthor=author}
\usepackage{verbatim}
\usepackage{setspace}
\newtheorem{theorem}{Theorem}[section]
\newtheorem{proposition}[theorem]{Proposition}
\newtheorem{corollary}[theorem]{Corollary}
\newtheorem{lemma}[theorem]{Lemma}

\theoremstyle{definition}
\newtheorem{definition}[theorem]{Definition}
\newtheorem{remark}[theorem]{Remark}

\newtheorem{fact}[theorem]{Fact}

\DeclareMathOperator\supp{supp}

\allowdisplaybreaks

\setlist[itemize]{label=\textbullet}

\begin{document}

\title{Box dimension of fractal percolation on self-affine~sponges}

\author{Julien Barral}
\address{Laboratoire de G\'eom\'etrie, Analyse et Applications, CNRS, UMR 7539, Universit\'e Sorbonne Paris Nord, CNRS, UMR 7539,  F-93430, Villetaneuse, France}
\email{barral@math.univ-paris13.fr}
\author{Guilhem Brunet}
\address{Laboratoire de G\'eom\'etrie, Analyse et Applications, CNRS, UMR 7539, Universit\'e Sorbonne Paris Nord, CNRS, UMR 7539,  F-93430, Villetaneuse, France}
\email{brunet@math.univ-paris13.fr}


\date{}

\begin{abstract} We establish the existence of the box dimension of random statistically self-affine sponges obtained via fractal percolation on ``good'' sponges introduced by Das and Simmons. The box dimension is expressed via a variational formula, which yields a closed form expression in dimension 2 and  in the case of random statistically self-affine Gatzouras-Lalley sponges in higher dimension. These results are not a mere adaptation of what is already known in both the deterministic case and the case of  random statistically self-affine Sierpi\'nski sponges. We complete our result with a  characterization of the situations for which the box and Hausdorff dimensions of the random attractor coincide. 

We also provide another upper bound for the box dimension based on a different variational formula, which turns out to coincide with the box dimension in the deterministic case. This is useful  to get a closed form expression for the box dimension of some model of Bara\'nski  sponge  considered by Fraser and Jurga. 
\end{abstract}

\maketitle

\raggedbottom
\pagestyle{plain}

\section{Introduction}\label{introduction}

This paper is dedicated to the box dimension of the class of random statistically self-affine sets in the Euclidean space $\mathbb{R}^d$ $(d\ge 2)$ obtained via  fractal percolation processes on the class of ``good'' sponges considered by Das and Simmons in \cite{ref5},  where they establish the unexpected fact that such sets provide examples of non conformal repellers whose Hausdorff dimension cannot be approximated by the Hausdorff dimension of invariant measures. To situate our work with respect to the existing literature, we begin by recalling what types of general results have been established for the box dimension of self-affine sets. Recall that such a set $K$ is obtained as the attractor of an iterated functions system (IFS) $\{f_i\}_{i\in\mathcal I}$  consisting of a non-empty and finite collection of strictly contracting  affine maps $f_i: x\mapsto A_ix+t_i$, $i\in\mathcal I$; specifically,  according to Hutchinson \cite{Hutchinson}, $K$ is the unique non empty compact set such that 
\begin{equation}\label{Hut}
K = \bigcup_{i\in\mathcal{I}} f_i(K).
\end{equation}
The set $K$ is also the image of $\Sigma=\mathcal I^{\mathbb{N}^*}$ by the coding map $$
\pi : \boldsymbol{i}=i_1i_2\cdots  \in \Sigma \longmapsto \lim_{k\to +\infty} f_{i_1}\circ \cdots\circ f_{i_k}(0).
$$
We assume that the maps $f_i$ have no common fixed points, so that $K$ is nontrivial, and that the $A_i$ are invertible.  Falconer \cite{ref28} established  that if the linear parts $A_i$, $i\in\mathcal I$, have   operator norms $<\frac{1}{3}$ (this bound can be relaxed to $<1/2$~\cite{Solomyak}), then for $\mathcal L^{d \#\mathcal I}$-almost every choice of $(t_i)_{i\in\mathcal I}$ ($\mathcal L^{d \#\mathcal I}$ denotes the Lebesgue measure), $\dim_H K=\dim_B K=\min(d,\dim_a(K))$, where  $\dim_H$ and $\dim_B$ denote the Hausdorff and box dimensions, and $\dim_a(K)$ is the affinity dimension of  $K$ defined as the zero of a pressure function involving  the singular values of the elements of the semigroup $S$ generated by $\{A_i:\, i\in\mathcal I\}$. Recently, the previous equalities have been shown to hold, without the restriction on the operator norms, in $\mathbb{R}^2$ upon the assumption that $S$ does not leave invariant any finite union of nontrivial subspaces and the IFS obeys the exponential separation  condition (ESC)~\cite{ref40} (see also~\cite{ref31}, where the strong open set condition (SOSC) is assumed), and in $\mathbb{R}^3$ when the ESC is replaced by the SOSC~\cite{Rapaport1} (crucial in all these results are the ideas developed by Hochman in the self-similar case~\cite{Hochman1,Hochman2}; in dimension 1, the situation is now fully understood~\cite{KiKo}). If the later previous strong irreducibility condition on $S$ fails, the equalities  are known to hold under the ESC, subject to restrictions in specific planar situations (B\'ar\'any, Rams and Simon \cite{BRS,ref39}, B\'ar\'any, Hochman and Rapaport~\cite{ref31,ref40}), and they also hold for any $d\ge 2$ when the $A_i$ are diagonal and the maps $f_i$, restricted to each principal direction, define an IFS satisfying the~ESC, provided some additional mild condition are satisfied (Rapaport~\cite{Rapaport2}). And in~\cite{LiPanZhang}, Li, Pan and Zhang extended the equalities under the SOSC and the assumption that the $A_i$ generate a Zariski dense subgroup of $GL_d(\mathbb{R})$. 

In the 2-dimensional diagonal case, in~\cite{FengWang}  Feng and Wang adopt a different point of view. Under the so-called rectangular open set condition (ROSC) which, after assuming without loss of generality that $f_i([0,1]^2)\subset [0,1]^2$ for all $i\in\mathcal I$, means that the interiors of the rectangles $f_i((0,1)^2)$ are pairwise disjoint, they express $\dim_B K$ in terms of the following variational principle involving the box dimensions of the projections of $K$ on the principal axes: write $A_i=\mathrm{diag}(a_i,b_i)$ and assume that $0<a_i,b_i<1$ for all $i\in\mathcal I$.  Denote by $P_{\mathcal I}$  the set of probability vectors of $\mathbb{R}_+^{\mathcal I}$, and by $\pi^{\{1\}}$ and $\pi^{\{2\}}$ the orthogonal projections on the first and second principal axes respectively. Also, for $p\in P_{\mathcal I}$ denote by $h(p)$  the Shannon entropy of $p$, and define the Lyapunov exponents $\chi^{(a)}(p)=\sum_{i\in\mathcal I} p_i|\log(a_i)|$ and   $\chi^{(b)}(p)=\sum_{i\in\mathcal I} p_i|\log(b_i)|$. 
\begin{theorem}[\cite{FengWang}, Corollary 1]
\begin{equation}\label{VPFW}
\dim_B K=\max(\Delta_1,\Delta_2),
\end{equation}
where 
$$
\Delta_1=\sup\left\{\frac{h(p)}{\chi^{(b)}(p)}+ \Big(1-\frac{\chi^{(a)}(p)}{\chi^{(b)}(p)}\Big ) \dim_B\pi^{\{1\}}(K):\, p\in P_{\mathcal I},\ \chi^{(a)}(p)\le \chi^{(b)}(p)\right\}.
$$
$$
\Delta_2=\sup\left\{\frac{h(p)}{\chi^{(a)}(p)}+ \Big(1-\frac{\chi^{(b)}(p)}{\chi^{(a)}(p)}\Big ) \dim_B\pi^{\{2\}}(K):\, p\in P_{\mathcal I},\ \chi^{(a)}(p)\ge \chi^{(b)}(p)\right\}.
$$
 \end{theorem}
Note that when $\max(a_i,b_i)<1/2$ for all $i\in\mathcal I$, if the closed rectangles $f_i([0,1]^2)$ are pairwise disjoint subsets of $(0,1)^2$, then for $\mathcal L^{2 \#\mathcal I}$-almost every choice of the translations parts $(t'_i)_{i\in\mathcal I}$ in a neighborhood of $(t_i)_{i\in\mathcal I}$, Falconer's and Feng-Wang 's formulas coincide for the attractor of $\{x\mapsto A_i x+t'_i\}_{i\in\mathcal I}$. 

In the so-called ordered case for which for instance  $b_i< a_i$ for all $i\in\mathcal I$, this yields the closed form expression $\sum_{i\in \mathcal I} a_i^{ \dim_B\pi^{\{1\}}(K)}b_i^{\Delta_1-\dim_B\pi^{\{1\}}(K)}=1$ for $\Delta_1=\dim_BK$ upon the knowledge of $\dim_B\pi^{\{1\}}(K)$. This result covers classical self-affine~sets such as self-affine Sierpi\'nski carpets studied by Bedford and McMullen~\cite{ref3,ref12} and their generalization by Gatzouras and Lalley \cite{ref10}, where  for all $(i,j)\in\mathcal I^2$, the orthogonal projections of $f_i((0,1)^2)$ and $f_j((0,1)^2)$ on the first principal axis are either disjoint or equal intervals; in this case $\pi^{\{1\}}(K)$ is a self-similar set satisfying the open set condition and  $\dim_B \pi^{\{1\}}(K)$ is known as being its similarity dimension, given by a closed form expression~\cite{Hutchinson}.  The set $K$ is called a Gatzouras-Lalley carpet.  Bara\'nski considered the situation where the $a_i$ and $b_i$ are not necessarily ordered similarly for all $i\in\mathcal I$, and for each of the principal axes, for all $(i,j)\in\mathcal I^2$, the orthogonal projections of $f_i((0,1)^2)$ and $f_j((0,1)^2)$ on this axis are either disjoint or equal intervals; then both $\pi^{\{1\}}(K)$ and $\pi^{\{2\}}(K)$ are self-similar sets satisfying the open set condition; such an attractor is called a Bara\'nski carpet. 

Using a direct method of counting similar, though trickier, to that used in~\cite{ref10} for Gatzouras-Lalley carpets, Bara\'nski found a natural closed form expression for $\dim_B K$.

\begin{theorem}[\cite{ref1}, Theorem B] \label{thmFW} Let $K$ be a Bara\'nski carpet. Let $t_1$ and $t_2$ be the box dimensions of $\pi^{\{1\}}(K)$ and $\pi^{\{2\}}(K)$ respectively. Define $T_1$ and $T_2$ as the  unique real numbers such that 
$$
\sum_{i \in\mathcal{I}} a_i^{t_1} b_i^{T_1-t_1} = 1 \text{ and } \sum_{i \in\mathcal{I}} b_i^{t_2} a_i^{T_2-t_2} = 1.
$$
Then  $\dim_B(K) = \max\left(T_1,T_2\right)$. 
\end{theorem}
Due to the exact overlapping structure associated to exceptional projections of Gatzouras-Lalley and Bar\'anski carpets, for such a set $K$ in general one has $\dim_HK<\dim_B K<\dim_aK$. Cases of equality between $\dim_HK$ and $\dim_B K$ are characterized: either $K$ is self-similar or  some natural uniform fiber property holds (see~\cite{ref10} and~\cite{QiuWang}).

In higher dimension, when the IFS satisfies the so-called {\it separation of principal projections condition} (SPPC) (see section~\ref{SPPC} for a precise description), a variational approach in the spirit of that of Feng and Wang has been developed by Kolossv\'ary in~\cite{Kol} to describe the box dimension of $K$ and more generally the $L^q$-spectrum of self-affine measures supported on $K$. The class of attractors for which  the SPPC holds strictly contains Gatzouras-Lalley and Bara\'nski sponges, which are natural generalizations of the 2-dimensional carpets of the same name, and extend Sierpi\'nski sponges treated in~\cite{ref18} (we note that the box dimension of Bara\'nski sponges has been studied independently of~\cite{Kol} in~\cite{TY}). 

In $\mathbb{R}^2$ and under the ROSC,  Fraser~\cite{Fr} developes an approach which, somehow, mixes Falconer and Feng-Wang ones in the sense that it introduces modified potentials associated to singular values of the elements of $S$, in which one injects the box dimensions of the projections of the attractor on the principal axes; also, the linear parts of the $f_i$ are allowed to be the product of a contractive invertible diagonal matrix with a similarity preserving the square $[-1,1]^2$.  The box dimension is then given by the root of some pressure function.  This approach has been further elaborated in $\mathbb{R}^3$ by Fraser and Jurga~\cite{FrJu} under the cubic OSC, each $A_i$ being the  product of  permutation matrix with a contractive invertible  diagonal matrix; it provides bounds for $\dim_BK$   under some additional assumptions, with equality in some specific configurations. However, the case of Bar\'anski sponges is not covered in general; this will be discussed in Sections~\ref{secnewformula}. Fraser's approach has been also further investigated in direction of random carpets by Troscheit in~\cite{Tr}; we will  comment on the connections with our results in Section~\ref{planarcase}. 

As we said at the very beginning of this introduction, we will consider good sponges as defined by Das and Simmons, as well as random statistically self-affine attractors obtained after letting some  percolation process act on them. The class of good sponges, to be defined in Section~\ref{sechigherdim},  contains that of sponges obeing the SPPC. 

In dimension 2, both classes essentially reduce to Gatzouras-Lalley and Bar\'anski carpets. Since results for statistically self-affine Gatzouras-Lalley carpets will be entirely covered by a result valid in any dimension (Theorem~\ref{main2}), in the next Section~\ref{planarcase} we focus on random statistically self-affine Bar\'anski carpets, for which the closed form expression obtained by Bara\'nski in the deterministic case can be extended. 

In Section~\ref{sechigherdim}, we present a variational principle for the box dimension of random statistically self-affine good sponges in higher dimension. This variational principle is in the spirit of Feng-Wang and Kolossv\'ary ones. However, as a consequence of the fact that the randomness is associated to a branching process, it shows additional unexpected features and its proof demands new ideas, both with respect to the deterministic case and the case of random statistically self-affine Sierpi\'nski  carpets and sponges studied in~\cite{ref9,ref6}; for random statistically self-affine Gatzouras-Lalley sponges, this formula simplifies to give a closed form expression. We also provide characterizations for the equality with the Hausdorff dimension. Let us mention that  working with the concise axiomatic definition of good sponges makes it possible to provide a formulation of the variational principle, which is more intrinsic than that presented in~\cite{Kol} when the SPPC is satisfied. 

Section~\ref{secnewformula} is dedicated to an alternative variational formula for an upper bound for $\dim_B K_\omega$, which turns out to be an alternative formula for $\dim_B K$ in the deterministic case; obtaining this formula is made possible by the intrinsic formulation mentioned above. As an application, we can provide a closed form expression for $\dim_B K$ when $K$ is a model of Bara\'nski sponge in $\mathbb{R}^3$ introduced by Fraser and Jurga in~\cite{FrJu}, and improving the results obtained in~\cite{FrJu} and~\cite{Kol} which provide upper bounds for  $\dim_B K$. 

In section~\ref{G/SPPC-ext} we present  the SPPC  and explain its close relation to the properties satisfied by good sponges. Then, in the deterministic case, we connect our results to those obtained in~\cite{Kol} for $\dim_B K$ under the SPPC.

\subsection{Box dimension of random statistically self-affine Bara\'nski carpets}\label{planarcase} 
Let us first describe the randomization of Bara\'nski carpets considered in this paper. We will fix such a carpet~$K$, but the construction to follow holds for any self-affine set, and it  will be used verbatim in Section~\ref{sechigherdim}. We use the same presentation as in~\cite{BB25}.

Denote by $\mathcal I^*=\bigcup_{n\ge 0}\mathcal {I}^n$, the set of finite words over the alphabet~$\mathcal {I}$; $\mathcal {I}^0$ contains the empty word denoted by $\boldsymbol{\epsilon}$. The set $\mathcal I^*$ and  the symbolic space $\mathcal{I}^{\mathbb{N}^*}$ made of infinite words over $\mathcal I$ will be also denoted by $\Sigma^*$ and $\Sigma$ respectively. The concatenation of a finite word $u\in\mathcal I^*$ with a finite or infinite word $v\in\mathcal I^*\cup \mathcal I^{\mathbb {N}^*}$ is denoted by $u\cdot v$.  For each $w\in\mathcal{I}^*$, denote by $[w]$ the cylinder generated by $w$, that is the set of infinite words over $\mathcal I$ having $w$ as prefix; also denote by $|w|$ the length of $w\in\mathcal I^*\cup \mathcal{I}^{\mathbb{N}^*}$. If $\boldsymbol{i}\in\Sigma$ and $n\in\mathbb{N}^*$, $\boldsymbol{i}_{|n}=\boldsymbol{i}_1\cdots \boldsymbol{i}_n$ and $\boldsymbol{i}_{|0}=\boldsymbol{\epsilon}$. The set $\Sigma$ is endowed with the $\sigma$-algebra $\mathcal C$ generated by the cylinders, which is also the Borel $\sigma$-algebra  once  $\Sigma$ has been endowed with the standard distance $\mathrm{d}(\boldsymbol{i},\boldsymbol{i'})=\exp(-|\boldsymbol{i}\land\boldsymbol{i'}|)$, where $\boldsymbol{i}\land\boldsymbol{i'}$ is the longest common prefix of $\boldsymbol{i}$ and $\boldsymbol{i'}$. The shift operation on $\Sigma$ is denoted by $T$.

\noindent
\textbf{\textit{Construction of the random attractor.}} Fix a Bara\'nski carpet $K$ as defined above.  Consider a random subset $\mathcal I_\omega$ of $\mathcal{I}$ such that $\mathbb{E}(\# \mathcal{I}_{\cdot} )>1$. This is equivalent to considering $C = (c_{i})_{i \in \mathcal{I}}$, a random vector taking values in $\left\{0,1\right\}^{\mathcal{I}}$ such that $\mathbb{E} \left(\sum_{i\in\mathcal{I}} c_i\right)> 1$ and to setting $\mathcal I_\omega=\{i\in\mathcal{I} :\, c_i(\omega)=1\}$. Without loss of generality we assume that $\mathbb{P}(c_i>0)>0$ for all $i\in\mathcal I$, for otherwise we could reduce $\mathcal I$. 

We  are going to construct a random carpet $K_\omega\subset K$ as the image by $\pi$ of the boundary $\Sigma_\omega$ of a non degenerate Galton-Watson tree included in $\Sigma^*$. This will follow a fractal percolation process, or random curdling, according to Mandelbrot procedure \cite{M74,Mand-Orsay}.  

Let  $(C(v))_{v\in \mathcal{I}^*}$ be a sequence of independent copies of $C$ and  $(\Omega,\mathcal F,\mathbb P)$ the probability space over which these random variables are defined, and simply denote $C(\boldsymbol{\epsilon})$ by $C$. 

For all $\omega\in\Omega$ and $n\ge 0$  set 
\begin{align}\label{Sigman}
\Sigma_{\omega,n} &= \left\{\boldsymbol{i} \in \Sigma: \ c_{i_m}(\boldsymbol{i}_{|m-1}) (\omega)= 1 \ \text{for all }1\le m \le n\right\},\\
\nonumber \text{and }\quad 
\Sigma_\omega &= \bigcap\limits_{n \geq 0} \Sigma_{\omega,n}.
\end{align}
Classical properties of Galton-Watson processes show that under our assumption $\mathbb{E}(\# \mathcal I)>1$,  the set $\Sigma_\omega$ is the boundary of a supercritical Galton-Watson tree, so that  $\mathbb P(\Sigma_\omega \neq \emptyset) > 0$. Set 
\begin{equation*}\label{Kn}
K_\omega = \pi(\Sigma_\omega)=\bigcap_{n\ge 0} K_{\omega,n}, \text{ where }K_{\omega,n} = \pi(\Sigma_{\omega,n}).
\end{equation*}

\noindent 
\textbf{Dimensions of orthogonal projections of $K_\omega$ on principal axes.} Recall that in the deterministic case, $\pi^{\{1\}}(K)$ and $\pi^{\{2\}}(K)$ are attractor of  self-similar IFS satisfying the OSC, so that their Hausdorff and box dimensions equal their similarity dimension~\cite{Hutchinson}. In the random case, $\pi^{\{1\}}(K_\omega)$ and $\pi^{\{2\}}(K_\omega)$ are $\infty$-variable random statistically self-similar sets with overlaps (this model strictly covers the model of random statistically self-similar sets considered in~\cite{LW}), so that according to Troscheit \cite[Theorem 3.5]{Tr0}, $\dim_B \pi^{\{i\}}(K_\omega)$ exists and equals $\dim_H \pi^{\{i\}}(K_\omega)$ for $i\in\{1,2\}$. In order to get the counterpart of Theorem~\ref{thmFW} for the random carpets $K_\omega$, we provide  closed form expressions for $\dim_B \pi^{\{1\}}(K_\omega)$ and $\dim_B \pi^{\{2\}}(K_\omega)$. These formulas will follow from a variational principle based on the Hausdorff dimensions of  projections of Mandelbrot measures (MM) (see Sections~\ref{IMM} and~\ref{dim2.1} for the definition of these measures). 
In the special case of random statistically self-affine Sierpinski carpets, a variational principle based on projections of MM was obtained  in \cite{ref2}, revisiting original  results by Dekking and Grimmett~\cite{DekGri}, and~Falconer~\cite{ref28}. Here, we go beyond these results by considering the case of non uniform contraction ratios. 

To state our result, we need some new definition to get a proper coding for the projections of $K$ on the principal axes: endow $\mathcal I$ with some total order and for each $E\in\{\pi^{\{1\}}\circ f_i((0,1)^2)\}$, denote by $j_E$ the smallest $i$ such that $E=\pi^{\{1\}}\circ f_i((0,1)^2)$. Then, set $\mathcal I_1=\{j_E: E\in \{\pi^{\{1\}}\circ f_i((0,1)^2)\}\}$, and for each $i\in \mathcal I$ such that $\pi^{\{1\}}\circ f_i((0,1)^2)=E$ set $\pi_1(i)=j_E$. For $j\in \mathcal I_1$, set $N^{(1)}_j=\#\pi_1^{-1}(\{j\})$. Similarly, we can also define for each $E\in\{\pi^{\{2\}}\circ f_i((0,1)^2)\}$, $j_E$ the smallest $i$ such that $E=\pi^{\{2\}}\circ f_i((0,1)^2$. Then set $\mathcal I_2=\{j_E: E\in \{\pi^{\{1\}}\circ f_i((0,1)^2)\}\}$, and for each $i\in \mathcal I$ such that $\pi^{\{2\}}\circ f_i((0,1)^2)=E$ set $\pi_2(i)=j_E$. 

For $\omega\in\Omega$, set 
$$
\begin{cases}
N^{(1)}_j(\omega)=\sum_{i\in \pi_1^{-1}(\{j\})}\mathbf{1}_{\{c_i(\omega)=1\}}&\text{ for }j\in \mathcal I_1,\\
N^{(2)}_j(\omega)=\sum_{i\in \pi_2^{-1}(\{j\})}\mathbf{1}_{\{c_i(\omega)=1\}}&\text{ for }j\in \mathcal I_2.
\end{cases}
$$

Note that for $j\in\mathcal{I}_1$ (resp. $\mathcal{I}_2$), $a_i$ is independent of $i\in \pi_1^{-1}(\{j\})$ (resp. $\pi_2^{-1}(\{j\})$); this common contraction ratio will  be denoted $a_j$ (resp. $b_j$) as well. 

Recall that the (upper) Hausdorff dimension of a positive Radon measure $\nu$ on $\mathbb{R}^d$ is defined as $\dim_H(\nu)=\inf\{\dim_H B:\, B\in\mathcal B(\mathbb{R}^d),\ \mu(\mathbb{R}^d\setminus B)=0\}$. 
\begin{theorem}\label{Minkowski-piK}
For $\theta \in \mathbb{R}$, let $t_1(\theta)$ be the unique  real number $t$ such that 
$$
\sum_{j\in\mathcal I_1} \mathbb{E}(N^{(1)}_j)^{\theta} a_j^t= 1.
$$ 
Also, let  $t_1= \min_{\theta \in \left[0,1\right]} t_1(\theta)$. With probability 1, conditional on  $\{K_\omega \neq \emptyset\}$,
\begin{align*}
\dim_H(\pi^{\{1\}}(K_\omega)) &= \max \left\{\dim_H({\pi^{\{1\}}}_*\mu_\omega): \ \mu_\omega \ \text{non degenerate MM supported on} \ K_\omega \right\}\\&= {\dim}_B(\pi^{\{1\}}(K_\omega)) =t_1.
\end{align*}
Moreover, there is a unique law for the couples $(C,W)$  generating a non degenerate MM $\mu_\omega$ supported on $K_\omega$ such that  $\dim_H(\pi^{\{1\}}(K_\omega))=\dim_H((\pi^{\{1\}})_*\mu_\omega)$, if and only if $t_1'(0) \leq 0$.

A similar statement holds for $\dim_H(\pi^{\{2\}}(K_\omega))$, by considering the solution $t=t_2(\theta)$ of  $\sum_{j\in\mathcal I_2} \mathbb{E}(N^{(2)}_j)^{\theta} a_j^t= 1$ for $\theta\in\mathbb{R}$.
\end{theorem}

\noindent
\textbf{Box dimension of $K_\omega$.} Regarding the existence, and the expression via a closed form expression of $\dim_B K_\omega$, we obtain the following result, which contains  the extension to the random case of the characterization of the equality $\dim_HK=\dim_BK$ given in terms of uniform fiber condition by Qiu and Wang~\cite{QiuWang}.
\begin{theorem}\label{Minkowski-K}
Let $t_1$ denote the  box-dimension of $\pi^{\{1\}}(K_\omega)$ determined in Theorem~\ref{Minkowski-piK} whenever $K_\omega\neq\emptyset$, and let  $T_1$ be  the unique solution $T$ of 
$$
\sum_{i\in\mathcal{I}} \mathbb{P}(c_i=1) a_{i}^{t_1} b_{i}^{T-t_1}= 1. 
$$
Also, let $t_2$ denote the  box-dimension of $\pi^{\{2\}}(K_\omega)$ determined in Theorem~\ref{Minkowski-piK} whenever $K_\omega\neq\emptyset$, and let $T_2$ be  the unique solution $T$ of 
$$
\sum_{i\in\mathcal{I}} \mathbb{P}(c_i=1) b_{i}^{t_2} a_{i}^{T-t_2} = 1. 
$$
Consider $\theta_1$ (resp. $\theta_2$) at which $\min_{\theta \in \left[0,1\right]} t_1(\theta)$ (resp. $\min_{\theta \in \left[0,1\right]} t_2(\theta)$) is attained. 

With probability 1, conditional on  $\{K_\omega\neq \emptyset\}$, one has  $\dim_BK_\omega =\max (T_1,T_2)$. Moreover,  either $K$ is self-similar ($a_i=b_i$ for all $i\in\mathcal I$) and one has $\dim_H K_\omega=\dim_BK_\omega$, or  $\dim_H K_\omega=\dim_BK_\omega$ if and only if either $T_1=\max( T_1,T_2)$ and for all $j\in\mathcal I_1$ one has $\sum_{i\in\pi_1^{-1}(\{j\})} \mathbb{P}(c_i=1) b_i^{T_1-t_1}=\mathbb{E}(N^{(1)}_j)^{\theta_1}$, or  $T_2=\max( T_1,T_2)$ and for all $j\in\mathcal I_2$ one has $\sum_{i\in\pi_2^{-1}(\{j\})} \mathbb{P}(c_i=1) a_i^{T_2-t_2}=\mathbb{E}(N^{(2)}_j)^{\theta_2}$.
\end{theorem}
\begin{remark}\label{remTr}
Since conditional on $\{K_\omega\neq\emptyset\}$ the box dimensions of $\pi^{\{1\}}(K_\omega)$ and  $\pi^{\{2\}}(K_\omega)$ do exist,  Troscheit~\cite{Tr} approach to attractors of what he calls $\infty$-variable random IFS in $\mathbb{R}^2$ applies to $K_\omega$, so that $\dim_B K_\omega$ exists as well, and  is given as the root of a kind of pressure function~\cite[Theorem 4.5]{Tr}. The counterpart for $K_\omega$ of the variational  formulation of $\dim_B K$ by Feng and Wang will be provided by Theorem~\ref{main theorem}(1). The proof of  $\dim_BK_\omega =\max (T_1,T_2)$ will use this variational principle as well as the fact that  $\max (T_1,T_2)$ is an upper bound for $\dim_BK_\omega$; in this sense, in the deterministic case, this proof differs in spirit from that of~\cite{ref1}, which, as we said, uses a more direct counting method, in the spirit of~\cite{ref10} for Gatzouras-Lalley carpets.
\end{remark}

\subsection{The higher dimensional case}\label{sechigherdim} We work in $\mathbb{R}^d$ ($d\ge 2$).  In~\cite{BB25} we obtained the packing dimension, hence the upper box dimension,  of random statistically self-affine good sponges as the supremum of the packing dimensions of a certain class of inhomogeneous Mandelbrot measures they support. In this paper, we prove the existence of the box dimension of these sets, and express this dimension via another variational. Several new definitions are required before stating our results, starting with that of good sponges. 

\noindent
\textbf{\textit{``Good'' sponges}} (\cite{ref5})\textbf{.} We assume that for each $i\in\mathcal{I}$, the linear part $A_i$ of $f_i$ is a diagonal matrix $\mathrm{diag}(a_{i,1},\ldots, a_{i,d})$ with $0<|a_{i,k}|<1$ for all $1\le k\le d$, 
and without loss of generality we assume that $f_i([0,1]^d)\subset [0,1]^d$ for all $i\in\mathcal{I}$. If $D\subset\{1,\ldots,d\}$ is non-empty, denote by $\pi^D$ the projection from $\mathbb{R}^d$ to the subspace $\mathbb{R}^{D}$ generated by the coordinate axes indexed by the elements of $D$. 

\begin{definition}\label{setprobavec} If $(p_i)_{i\in\mathcal I}$ is a non negative vector and  $1\le k\le d$, the Lyapunov exponent associated to $p$ in direction $k$ is defined as 
\begin{equation}\label{chip}
\chi_k({p})=-\sum_{i\in\mathcal I} p_i\log(|a_{i,k}|).
\end{equation} 

If $\mathcal J$ is a finite set, the set of probability vectors $(p_j)_{j\in\mathcal J}$ is denoted $P_{\mathcal J}$. 

Denote by $\mathcal P$ the set of probability vectors with finitely many entries.

\end{definition}

\begin{definition}[Good sponges]\label{Good}
According to \cite{ref5}, say that the attractor $K$ of the IFS $\{f_i\}_{i\in\mathcal I}$ is a \textit{good} sponge if, for each $p\in P_{\mathcal{I}}$ and $x\in\mathbb R_+$,  setting $D=D(p,x)=\{1\le k\le d: \chi_k(p)\le x\}$, for all $i,j\in \mathcal I$, either $f_i$ and $f_j$ overlap exactly on $\mathbb R^D$, that is $\pi^D\circ {f_i}_{|[0,1]^d}= \pi^D \circ  {f_j}_{|[0,1]^d}$, or $\pi^D\circ {f_i}((0,1)^d)\cap \pi^D\circ  {f_j}((0,1)^d)=\emptyset$.
\end{definition}

To get sponges satisfying the SPPC as considered in~\cite{FraKol,Kol}, the conditions stated in Definition~\ref{Good} must be reinforced in case the linear parts $A_i$ are similarities in restriction to some subspaces of dimension $\ge 2$ generated by principal axes. In particular SPPC excludes many self-similar sets obeying the OSC (see Section~\ref{G/SPPC-ext}, which links precisely good sponges to those obeying the SPPC).  However SPPC covers many natural examples, starting with Bara\'nski and Gatzouras-Lalley carpets and their higher dimensional versions. Gatzouras-Lalley sponges correspond to the case where there exists a permutation $\sigma\in \mathfrak{S}_d$ such that $|a_{i,\sigma_{k+1}}|<|a_{i,\sigma_{k}}|$ for all $i\in \mathcal I$ and $1\le k\le d-1$ (the case $|a_{i,\sigma_{k+1}}|\le |a_{i,\sigma_{k}}|$ is discussed in Remark~\ref{commentsGL}(4)), and for all $1\le k\le d$, setting $D_k=\{\sigma_k,\ldots,\sigma_d\}$, for all $i,j\in\mathcal{I}$, either $f_i$ and $f_j$ overlap exactly on $\mathbb R^{D_k}$, or $\pi^{D_k}\circ {f_i}((0,1)^d)\cap \pi^{D_k}\circ  {f_j}((0,1)^d)=\emptyset$. Bara\'nski sponges correspond to the situation where for all $1\le k\le d$, for all $i,j\in\mathcal{I}$, either $f_i$ and $f_j$ overlap exactly on $\mathbb R^{\{k\}}$, or $\pi^{\{k\}}\circ {f_i}((0,1)^d)\cap \pi^{\{k\}}\circ  {f_j}((0,1)^d)=\emptyset$ (note that when $d=2$ both previous classes are slightly more general than in Section~\ref{planarcase}). Sierpi\'nski sponges are Gatzouras-Lalley sponges for which there are integers $m_1,\ldots,m_d\ge 2$ such that the linear parts of the $f_i$, $i\in\mathcal I$, are all equal to $\mathrm{diag}(m_1^{-1},\ldots,m_d^{-1})$ and their translation vector parts belong to $\prod_{k=1}^d m_k^{-1}\{0,\ldots, m_k-1\}$.

\begin{definition}[Coding orthogonal projections on principal subspaces]\label{coding} Recall the definition of $D(p,x)$ in Definition~\ref{Good}. Denote by $\mathscr D=\{D(p,x):\, (p,x)\in P_{\mathcal{I}}\times \mathbb{R}_+\}$. Fix $s\in\mathbb{N}^+$ and $D=(D_r)_{1\le r\le s}\in \mathscr{D}^s$, such that  $D_1\supset \cdots\supset D_s\neq\emptyset$ and the $D_r$ are pairwise distinct. The following definitions and notations are identical to those adopted in~\cite{BB25}, and inspired from those used in \cite{Kol}.

For $1\le r\le s-1$, denote by $\pi^D_{r,r+1}$ the orthogonal projection from $\mathbb R^{D_{r}}$ to $\mathbb{R}^{D_{r+1}}$. Also, for $1\le r\le s$, denote $\pi^{D_r}$ by $\pi^D_r$, and set $\mathcal E^D_r=\{\pi^D_r\circ f_i((0,1)^d):\, i\in\mathcal I\}$. We endow $\mathcal I$ with any total order relation.  Set $\mathcal I^D_1=\mathcal I$. If $s\ge 2$, define recursively a non decreasing collection $ \mathcal I=\mathcal {I}^D_1\supset \cdots\supset \mathcal {I}^D_s$, as well as mappings $\Pi^D_{r,r+1}:\mathcal {I}^D_r\to \mathcal {I}^D_{r+1}$ for $1\le r\le s-1$ as follows: for each $E\in \mathcal E^D_2$, pick the smallest $j=j_E\in \mathcal I^D_1$  such that $E=\pi^D_2\circ f_j((0,1)^d)$, set $\mathcal I^D_2=\{j_E: \, E\in \mathcal E^D_2\}$, and for all $j\in \mathcal I^D_2$ and $i\in \mathcal I^D_1$ such that $\pi^D_2\circ f_j((0,1)^d)=\pi^D_2\circ f_i((0,1)^d)$, set $\Pi^D_{1,2}(i)=j$.  Suppose that $2\le r\le s$ and $\mathcal {I}^D_1\supset \cdots\supset \mathcal {I}^D_{r-1}$ have been constructed as well as $\Pi^D_{\ell,\ell+1}: \mathcal I^D_{\ell}\to \mathcal I^D_{\ell+1}$ for all $1\le \ell\le r-2$. For each $E\in \mathcal E^D_r$, pick the smallest $j=j_E\in \mathcal I^D_{r-1}$  such that $E=\pi^D_r\circ f_j((0,1)^d)$ (noting that $\pi^D_r=\pi^{D}_{r-1,r}\circ \pi^{D}_{r-1}$), set $\mathcal I^D_r=\{j_E: \, E\in \mathcal E^D_r\}$, and for all $j\in \mathcal I^D_r$ and $i\in \mathcal I^D_{r-1}$ such that $\pi^D_r\circ f_j((0,1)^d)=\pi^D_r\circ f_i((0,1)^d)$, set $\Pi^D_{r-1,r}(i)=j$. 

By construction, $\mathcal I^D_r\subset \mathcal I^D_{r-1}$ for all $2\le r\le s$, and setting  $\Pi^D_r(i)=j$ for all $j\in \mathcal I^D_r$ and $i\in \mathcal I^D_1$ such that $\pi^D_r\circ f_j((0,1)^d)=\pi^D_r\circ f_i((0,1)^d)$, one has  $\Pi^D_r=\Pi^D_{r-1,r}\circ \cdots\circ \Pi^D_{1,2}$. 

Each mapping $\Pi^D_r$ extends uniquely as a 1-block factor map from $\mathcal I^n$ to $(\mathcal I^D_r)^n$ for all $n\in \mathbb N$ and from $\Sigma=\mathcal I^{\mathbb{N}^*}$ to  $(\mathcal I^D_r)^{\mathbb{N}^*}$. 

\noindent
\textbf{\textit{Projections of non negative vectors.}} If $p=(p_i)_{i\in\mathcal I}\in \mathbb{R}_+^{\# \mathcal I}$ and $1\le r\le s$, denoting $\Pi_r=\Pi_r^D$, we set $\Pi_rp=((\Pi_rp)_j)_{j\in  \Pi_r(\mathcal I)}$, where $(\Pi_rp)_j=\sum_{i\in\Pi_r^{-1}(j)}p_i$.   
\end{definition}
\begin{remark}(Lyapunov exponents and projections)\label{rem1.8}
Notice that for  $1\le r\le s$ and $j\in \mathcal I^D_r$, by construction for all $k\in D_r$, $|a_{i,k}|$ does not depend on $i\in(\Pi^D_r)^{-1}(\{j\})$.  Thus, we can  set $|a_{\Pi^D_r(i),k}|=|a_{i,k}|$, and for $1\le r'\le r$ and $i'\in \mathcal I^D_{r'}$, we can set  $|a_{\Pi^D_{r',r}(i'),k}|=|a_{i,k}|$ as well. Then, for all $p\in P_{\mathcal I}$ we have 
$$
\chi_k(p)=\sum_{j\in \mathcal I^D_r}\sum_{i\in(\Pi^D_r)^{-1}(\{j\})}p_i|\log(|a_{i,k}|)|=\chi_k(\Pi^D_rp), 
$$ 
where $\chi_k(\Pi^D_rp)$ is the Lyapunov exponent associated with the direction $k$ and the vector $\Pi^D_rp$ for the good sponge $\Pi^D_r(K)$.  

Thus,  if $q\in\mathcal I^D_r$, we can define $\chi_k(q)$ as equal to $\chi_k(p)$ for any $p\in P_{\mathcal I}$ such that $\Pi^D_rp=q$. Then, using the definition of $|a_{\Pi^D_{r',r}(i'),k}|$, we note that we also have that if $p'\in P_{\mathcal I^D_{r'}}$ satisfies $\Pi^D_{r'}p=p'$, so that $\Pi_{r',r} p'=\Pi_{r} p=q$, then 
$$
\chi_k(q)=\sum_{j\in\mathcal I^D_{r}} q_j|\log(|a_{j,k}|)|=\sum_{i'\in\mathcal I^D_{r'}}  p'_i|\log(|a_{i',k}|)|= \chi_k(p')=\chi_k(p).
$$
The number $ \sum_{i'\in\mathcal I^D_{r'}} p'_i|\log(|a_{i',k}|)|$ is also denoted $\chi_k(p')$.

\end{remark}

\begin{definition}\label{DefC} Set 
$$
\mathscr C=\bigcup_{s=1}^d\left \{(D,\boldsymbol{q})=\big((D_1,\ldots D_s),(q_1,\ldots,q_s)\big)\in \mathscr D^{s}\times \mathcal P^s: \, \mathscr P(D,\boldsymbol{q})\text{ holds}\right \},
$$ 
where $\mathscr P(D,\boldsymbol{q})$ consists of  the following  properties if $(D,\boldsymbol{q})\in \mathscr D^{s}\times \mathcal P^s$:

$(i)$ $\{1,\ldots,d\}=D_1\supset \cdots\supset D_s\neq\emptyset$ and the $D_r$ are pairwise distinct;

$(ii)$ $q_r\in P_{\mathcal I^D_r}$ for all $1\le r\le s$; 

$(iii)$ Set $D_{s+1}=\emptyset$ and for  $1\le r\le s$, $A_r=D_{r}\setminus D_{r+1}$.  The exponent $\chi_k(q_1)$ is independent of $k\in A_1$ and denoted $\widetilde \chi_1(q_1)$. Set $\alpha^D_1(q_1)=\frac{1}{\widetilde \chi_1(q_1)}$. Suppose $1\le r\le s-1$ and the positive weights $\alpha^D_{r'}(q_1,\ldots,q_{r'})$, $1\le r'\le r-1$, have been constructed. It holds that $\frac{1}{\chi_k(q_r)}\left(1-\sum_{r'=1}^{r-1}\alpha_{r'}(q_1,\ldots,q_{r'})\chi_k(\Pi^D_{r',r}q_{r'})\right)$ is positive and independent of $k\in A_r$ (see Remark~\ref{rem1.8} for the definition of $\chi_k(\Pi^D_{r',r}q_{r'})$). This number is denoted $\alpha^D_{r}(q_1,\ldots,q_{r})$. 

The integer $s$ will be denoted $s(D,\boldsymbol{q})$.
\end{definition}

\begin{remark}\label{rm tilde C} When $K$ is a Gatzouras-Lalley sponge, one can assume without loss of generality that $|a_{i,1}|<\cdots <|a_{1,d}|$ for all $i\in\mathcal I$, so that  for all $1\le k<k'\le d$ and $p,p'\in P_{\mathcal I}$ one has $\chi_k(p)>\chi_{k'}(p')$, hence if $\big (D,\boldsymbol{q}\big )\in\mathscr C$, one has $D=\mathcal D:=(\{1,\ldots,d\},\ldots,\{r,\ldots,d\},\ldots,\{d\})$, and $\mathscr P(\mathcal D,\boldsymbol{q})$ is satisfied by any $\boldsymbol{q}\in  \prod_{r=1}^d P_{\mathcal I^{\mathcal D}_r}$, that is $\mathscr C=\{\mathcal D\}\times  \prod_{r=1}^dP_{\mathcal I^{\mathcal D}_r}$.
\end{remark}

\begin{definition} If $\mathcal J$ is a non empty finite set and $p=(p_j)_{j\in \mathcal J}\in\mathbb R_+^{\mathcal J}$, define  
\begin{equation}\label{entropy}
h(p)=\sum_{j\in \mathcal J}-p_j\log(p_j).
\end{equation} 
When $p$ is a probability vector, i.e. $p\in P_{\mathcal J}$, $h(p)$ is the Shannon entropy of $p$. 
\end{definition}

The following definitions make use of some definitions  introduced in Section~\ref{planarcase}. 

\begin{definition}\label{hrq}
If $p\in P_{\mathcal I}$, define 

$$
\widetilde h(p)=h(p)+\sum_{i\in\mathcal{I}}p_i\log\mathbb{P}(c_i=1),
$$
and if $1\le r\le s$ and $q\in  P_{\mathcal I^D_r}$ define 
$$
\widetilde h^D_r(q)=h(q)+\sum_{j\in \mathcal I^D_r} q_j\log\mathbb{E}(N^D_{r,j}),
$$
where 
$$
N^D_{r,j}=\#\big\{i\in(\Pi^D_r)^{-1}(\{j\}):\, c_i=1\big\}.
$$ 
\end{definition}

\begin{remark}Note that $\widetilde h^{D}_1=\widetilde h$. Also,  in the deterministic case,  one has $\widetilde h^{D}_1=h$ since $\mathbb{E}(N^D_{1,j})=\mathbb{P}(c_j=1)=1$ (noting that $N^D_{1,j}=1$), and more generally $\widetilde h^D_r(\cdot)\ge h(\cdot )$ since the $N^D_{r,j}$ are greater than or equal to 1.
\end{remark}

\begin{definition} Set
\begin{equation}\label{tilde C}
\widetilde{\mathscr C}=\left\{\big(D,\boldsymbol{q}\big )\in \mathscr C:\,  \sum_{r'=1}^r \alpha^D_{r'}(q_1,\ldots,q_{r'})\widetilde h^D_{r'}(q_{r'})\ge0\text{ for all $1\le r\le s(D,\boldsymbol{q})$}\right \},
\end{equation}
and for $\big(D,\boldsymbol{q}\big )\in \widetilde{\mathscr C}$ and $1\le r\le s=s(D,\boldsymbol{q})$
\begin{align}\label{SigmaDqr}
\Delta \big (D,\boldsymbol{q},r\big )=\sum_{r'=1}^{r} \alpha^D_{r'}(q_1,\ldots,q_{r'})\widetilde h^D_{r'}(q_{r'})+ \sum_{r'=r+1}^{s} \alpha^D_{r'}(q_1,\ldots,q_{r'})h(q_{r'})
\end{align}
and 
$$
\Delta(D,\boldsymbol{q})=\min_{1\le r\le s} \Delta \big (D,\boldsymbol{q},r\big )
$$
Note that in the deterministic case one has $\widetilde{\mathscr C}={\mathscr C}$ and $ \Delta(D,\boldsymbol{q})=\Delta(D,\boldsymbol{q},1)$ with $\widetilde h^D_{1}(q_1)=h(q_1)$. 
\end{definition}

The random attractor $K_\omega$ is defined as in Section~\ref{planarcase}. The second part of our first main statement uses the notion of Mandelbrot measure, which will be made explicit in Section~\ref{IMM}.

\begin{theorem}\label{main theorem}With probability 1, conditional on $K_\omega\neq\emptyset$,  $\dim_B K_\omega$ exists and 
\begin{enumerate}
\item 
\begin{itemize}

\item [$(i)$]
\begin{align}\label{varform}
\dim_B K_\omega =\max_{(D,\boldsymbol{q})\in \widetilde{\mathscr{C}}}\Delta(D,\boldsymbol{q}).
 \end{align}

\item [$(ii)$] Moreover, if the above maximum is attained at $((D_1,\ldots,D_s),(q_1,\ldots,q_s))$, the components of the vectors $q_r$, $1\le r\le s$, are positive. 
\end{itemize}
\item One has $\dim_HK_\omega=\dim_BK_\omega$ if and only if $\dim_B K_\omega$ is attained at some $(D,\boldsymbol{q})\in \widetilde{\mathscr{C}}$ such that $q_r=\Pi^D_r(q_1)$ for all $2\le r\le s$, and the Mandelbrot measure generated by the random vectors $W_1(v)=\left(p_{1,i}\frac{\mathbf{1}_{c_i(v)=1}}{\mathbb{P}(c_i=1)}\right)_{i\in\mathcal I}$, $v\in \mathcal I^*$, is of maximal Hausdorff dimension and fully supported on $K_\omega$. 
\end{enumerate}
\end{theorem}

Let us comment on the previous statements, in particular on the ideas required to establish these results. In the deterministic case, under the SPPC, Theorem~\ref{main theorem}(1)$(i)$ recovers the part of \cite[Theorem 3.3]{Kol} dedicated to $\dim_B K$, though the formulation of the variational principle presented in the present paper is more intrinsic due to the consideration of $\widetilde {\mathscr C}$ (see section~\ref{Good/SPPC2} for a precise link). Regarding the proof of Theorem~\ref{main theorem}(1)$(i)$, the branching process underlying the percolation operation makes sharp upper (resp. lower) bound for $\overline \dim_B K_\omega$  (resp. $\underline \dim_B K_\omega)$ more delicate to obtain than in the deterministic case, for which more direct counting of boxes are available.  

For the upper bound, we combine the effect of the percolation process action on $K$ with an adaptation of Feng-Wang's and Kolossv\'ary's approachs to our context: at each scale $e^{-N}$,  we ``partition'' the support of $K$ into almost cubes of sides lengths  $\approx e^{-N}$, these cubes being gathered in families selected according to the behaviors of the Lyapounov exponents along the branches of $\Sigma$; roughly speaking, each such family of almost cubes  is associated to an element $(D,\boldsymbol{q})$ of $\widetilde{\mathscr C}$; let us denoted it by $\mathcal U(D,\boldsymbol{q})$.  The action of fractal percolation essentially gives rise, for each such $(D,\boldsymbol{q})$ of $\widetilde{\mathscr C}$, to $s(D,\boldsymbol{q})$ many different ways to estimate the expected number of almost cubes in $\mathcal U(D,\boldsymbol{q})$, from which the quantities $\min_{1\le r\le s(D,\boldsymbol{q})} \Delta \big (D,\boldsymbol{q},r\big )$ come. 

For the lower bound, until now the results known in the random case concern  random statistically self-affine Sierpi\'nski carpets and sponges studied in~\cite{ref9} and~\cite{ref6}. In these situations, due to the fact that the Lyapunov exponents are constant, it is possible to exploit recursively large deviations estimates for branching random walks in random environment due to Dekking~\cite{Dek}. This approach fails in the more general context of random statistically self-affine good sponges. We have to elaborate new large deviations estimates, or equivalently, concentration inequalities, which imply, for each elements $(D,\boldsymbol{q})$ of $\widetilde{\mathscr C}$ and $\epsilon>0$, that conditional on $\{K_\omega\neq \emptyset\}$, one can find asymptotically at least $\lfloor e^{-N\epsilon} e^{N \min_{1\le r\le s(D,\boldsymbol{q})} \Delta \big (D,\boldsymbol{q},r\big )}\rfloor$ almost cubes with disjoint interiors, and of sides lengths $\approx e^{-N}$, which intersect $K_\omega$. These large deviations estimates are based on the consideration of a sequence $(\mu^{(N)})_{N\in\mathbb N}$ of inhomogeneous Mandelbrot measures associated with $(D,\boldsymbol{q})$, so that at scale $e^{-N}$ the measure  $\mu^{(N)}$ is concentrated on the elements of $\mathcal U(D,\boldsymbol{q})$, and $\mu^{(N)}(Q)\lesssim e^{-N \min_{1\le r\le s(D,\boldsymbol{q})} \Delta \big (D,\boldsymbol{q},r\big )}$ for $Q\in \mathcal U(D,\boldsymbol{q})$. The proof combines some partition functions estimates for inhomogeneous Mandelbrot measures established in~\cite{BB25}, with  upper deviation estimates for the maximum of a branching random walk obtained in~\cite{Luo25}.

Theorem~\ref{main theorem}(1)$(ii)$ is used  to get Theorem~\ref{main theorem}(2). It also shows that a dimension gap for $\dim_B K_\omega$ results from removing one map from $\{f_i\}_{i\in\mathcal I}$, a fact already established for Bara\'nski sponges by Yi~\cite{TY}.

Even in the deterministic case, Theorem~\ref{main theorem}(2)  is not a simple adaptation of the 2-dimensional case, since for $d\ge 3$ we will exploit the variational principle established in~\cite{BB25}, which gives $\dim_H K$ as the supremum of the Hausdorff dimensions of  inhomogeneous Bernoulli measures supported on $K$ rather than on homogeneous ones. 

Next, we complete the previous result in the special case where $K$ is a Gatzouras-Lalley sponge, for which there is always a closed form expression for $\dim_B K_\omega$. 

\begin{theorem}\label{main2} Suppose that $K$ is a Gatzouras-Lalley sponge, and define by descending recursion for all $d \ge r\ge 1$ and $\theta\in [0,1]$  the numbers $\delta_r(\theta)$ and $\delta_r$ via the equations
$$
\sum_{j\in \mathcal I^{\mathscr D}_r}\mathbb{E}(N^{\mathscr D}_{r,j})^\theta |a_{j,r}|^{\delta_r(\theta)}\prod_{r'=r+1}^d|a_{j,r'}|^{\delta_{r'}}=1
$$
and $\delta_r=\inf\{\delta_r(\theta):\, \theta\in[0,1]\}$. 
With probability 1, conditional on $K_\omega\neq\emptyset$, one has 

\begin{enumerate}
\item $\dim_B K_\omega=\sum_{r=1}^d\delta_r.$

\item Moreover, $\dim_H K_\omega=\dim_B K_\omega$ if and only if for all $2\le r\le d$ the following uniform fiber condition holds: for all $i\in \mathcal I_r$, 
$$
\sum_{j\in\Pi_{r-1,r}^{-1}(\{i\})} \mathbb{E}(N^{\mathscr D}_{r-1,j})^{\theta_{r-1}} |a_{j,r-1}|^{\delta_{r-1}}=\mathbb{E}(N^{\mathscr D}_{r,i})^{\theta_{r}},
$$ 
where $\theta_r$ is such that $\delta_r=\delta_r(\theta_r)$; in the deterministic case, $\theta_r=0$ for all $1\le r\le d$, so this simplifies to be 
$$
\sum_{j\in\Pi_{r-1,r}^{-1}(\{i\})}  |a_{j,r-1}|^{\delta_{r-1}}=1.
$$
\end{enumerate}
\end{theorem}

 \begin{remark}\label{commentsGL}(1) In the deterministic case, Theorem~\ref{main2}(1) recovers the part of  \cite[Corollary 3.6]{Kol} dedicated to the box dimension of Gatzouras-Lalley sponges (case $q=0$ of the $L^q$-spectrum); however, in the random case, the formula for the box dimension is derived from Theorem~\ref{main theorem}(1)$(i)$ by solving recursively a non typical optimization problem in thermodynamic formalism (see Section~\ref{proofmain2}). This optimization is also used in the proof of Theorem~\ref{Minkowski-piK}. 
 
Still in the deterministic case, Theorem~\ref{main2}(2) extends the characterization of the equality $\dim_H K=\dim_B K$  obtained in \cite{ref10} for the 2-dimensional case  in terms of  uniform fiber condition. 

\noindent (2) In dimension 2, for the random case,  Theorem~\ref{main2} extends to random Gatzouras-Lalley carpets the result obtained for random Sierpinski carpets by Gatzouras and Lalley~\cite{ref9}.  However, still for $d=2$, we note that using a different method, given that $\dim_B \pi^{\{1\}}(K_\omega)$ exists, Troscheit~\cite[Theorem 4.5]{Tr} already obtained Theorem~\ref{main2}(1) where $\delta_2$ is the non random (non explicit) value of $\dim_B \pi^{\{1\}}(K_\omega)$.

\noindent(3) It is easily deduced from Theorem~\ref{main2} that if the  linear parts of the $f_i$, $i\in\mathcal I$, are all equal to $\mathrm{diag}(a_1,\ldots, a_d)$, then 
$$
\dim_B K_\omega=\frac{\log \mathbb{E}(\# \mathcal I_\omega)}{|\log (|a_1|)|}+\sum_{r=2}^d \left (\frac{1}{{|\log (|a_r|)|}}-\frac{1}{{|\log (|a_{r-1}|)|}}\right) \inf_{\theta\in[0,1]}\log  \sum_{j\in \mathcal I^{\mathcal D}_r}\mathbb{E}(N^{\mathcal D}_{r,j})^\theta,
$$
and $\dim_H K_\omega=\dim_B K_\omega$ if and only if for all $2\le r\le d$, one has 
$$
\sum_{j\in\Pi_{r-1,r}^{-1}(\{i\})} \mathbb{E}(N^{\mathcal D}_{r-1,j})^{\theta_{r-1}}=|a_{r-1}|^{-\delta_{r-1}}\mathbb{E}(N^{\mathcal D}_{r,i})^{\theta_{r}}\text{  for all  $i\in \mathcal I_r$}.
$$
This is also a quite direct extension of~\cite[Theorem 2.4]{ref6} for randomized Sierpi\'nski sponges, and \cite[Proposition 1.3]{ref18}  for Sierpi\'nski sponges.
 
\noindent(4) Suppose that we relax the condition $|a_{i,{k+1}}|<|a_{i,{k}}|$ for all $i\in \mathcal I$ and $1\le k\le d-1$ to $|a_{i,{k+1}}|\le |a_{i,{k}}|$. Since $\dim_BK_\omega$ is attained at $(D,\boldsymbol{q})$ such that the components of the vectors $q_r$ are positive, for $D$ to be distinct from $\mathcal D$ there must exist $1\le k\le d-1$ such that for all $i\in\mathcal I$ one has $|a_{i,{k}}|=|a_{i,{k+1}}|$, which means that in restriction to $\mathbb{R}^{\{k,k+1\}}$, the $f_i$ are similarities. Suppose that $D\neq \mathcal D$.  Consider the collection $\{\widetilde A_{t}\}_{t\in T}$ of maximal subsets of $\{1,\ldots,d\}$ such that $\widetilde A_{t}$ is of the form $\{k,k+1,\ldots, k+\ell\}$ with $\ell\ge 1$ and for all $i\in\mathcal I$,  $|a_{i,{k}}|=|a_{i,{k+1}}|=\cdots=|a_{i,{k+\ell}}|$. The sets $\widetilde A_{t}$, $t\in T$, belong to the collection $A_1,\ldots,A_{s(D,\boldsymbol{q})}$,  and the whole optimization problem reduces back to the case $|a_{i,{k+1}}|<|a_{i,{k}}|$ for all $i\in \mathcal I$ by restricting the action of the $f_i$ to $\prod_{k\not\in \bigcup_{t\in T}\widetilde A_t}^d \mathbb{R}^{\{k\}} \times \prod_{t\in T}\mathbb{R}^{\{k_t\}}$, where $k_t$ is any fixed element of $\widetilde A_t$. 
\end{remark}

\subsection{Alternative upper bound for $\dim_B K_\omega$, with equality  in the deterministic case} \label{secnewformula}

Consider  
\begin{equation}\label{tilde D}
\widetilde{\mathscr{D}}=\left \{D:\, \exists\, \boldsymbol{q},\ (D,\boldsymbol{q})\in \widetilde {\mathscr C}\, \right \},
\end{equation} 
where $\widetilde{\mathscr{C}}$ is defined in \eqref{tilde C}. 

For $D=(D_r)_{r=1}^{s(D)}\in \widetilde{\mathscr{D}}$, let $\Gamma_D$ be the set of those $\big ((\theta_r)_{r=1}^{s(D)},(\gamma_r)_{r=1}^{s(D)}\big)\in [0,1]^{s(D)}\times  \prod_{r=1}^{s(D)}  \mathbb{R}^{A_r}$ such that the following equality holds recursively from $r=s(D)$ to $r=1$: 
\begin{equation}\label{vectorqr}
\sum_{j\in \mathcal I^{D}_r}\underbrace{\mathbb{E}(N^{D}_{r,j})^{\theta_r} \Big (\prod_{k\in A_r}|a_{j,k}|^{\gamma_{r,k}}\Big)\prod_{r'=r+1}^{s(D)} \Big (\prod_{k\in A_{r'}}|a_{j,k}|^{\gamma_{r',k}}\Big)}_{q_{r,j}\big (D,((\theta_{r'},\gamma_{r'}))_{r'=r}^{s(D)}\big )}=1.
\end{equation}
For $(\theta,\gamma)=\big ((\theta_r)_{r=1}^{s(D)},(\gamma_r)_{r=1}^{s(D)}\big)\in \Gamma_D$, define
$$
\delta_r(\theta,\gamma)=\sum_{k\in A_r}\gamma_{r,k} \text{ and }\delta(\theta,\gamma)=\sum_{r=1}^{s(D)}\delta_r(\theta,\gamma).
$$
Finally, let  
\begin{equation}\label{form}
\overline \Delta (D)= \inf \Big \{\delta(\theta,\gamma):\, (\theta,\gamma) \in  \Gamma_D\Big \}.
\end{equation}
and 
\begin{equation}\label{form'}
\overline \Delta_0 (D)= \inf \Big \{\delta(0,\gamma):\, (0,\gamma)\in  \Gamma_D\Big \}.
\end{equation}
\begin{theorem}\label{Formula} 
\begin{enumerate}
\item With probability 1, conditional on $K_\omega\neq\emptyset$, one has 
$$
\dim_BK_\omega\le \max_{D=(D_r)_{r=1}^{s(D)}\in\widetilde{\mathscr{D}}}\overline \Delta (D);
$$
\item In the deterministic case, 
\begin{equation}\label{eqform}
\dim_BK=\max_{D=(D_r)_{r=1}^{s(D)}\in\widetilde{\mathscr{D}}}\overline \Delta_0 (D)=\overline \Delta_0 (D),
\end{equation}
where $D$ is any element of $\widetilde{\mathscr{D}}$ such that  there exists $\boldsymbol{q}$ for which  $\Delta(D,\boldsymbol{q},1)=\dim_BK$. Moreover, for each such $(D,\boldsymbol{q})$, there exists $(0,\gamma)\in \Gamma_D$ for which $\boldsymbol{q}=\boldsymbol{q}_\gamma:=\big (q_r(D,((0,\gamma_{r'}))_{r'=r}^{s(D)}\big)_{1\le r\le s(D)}$, where  the  vectors $q_r\big (D,((0,\gamma_{r'}))_{r'=r}^{s(D)}\big )$, $1\le r\le s(D)$, are defined in \eqref{vectorqr}. In particular, $\overline \Delta_0 (D)$ is attained at $(0,\gamma)$.
\end{enumerate}
\end{theorem}

\begin{remark}\label{clf}(1) We notice that the formula provided by Theorem~\ref{Formula}(1) for an upper bound for $\dim K_\omega$ is a generalization of the formula provided by Theorem~\ref{main2} for $\dim K_\omega$ when $K$ is a Gatzouras-Lalley sponge. 

\noindent
(2)  If $D$ is as in Theorem~\ref{Formula}(2) and each associated $A_r$ has cardinality 1 or is such that the ${f_i}_{|\mathbb{R}^{A_r}}$, $i\in\mathcal I$, are similitudes, then $\overline \Delta_0 (D)$ is a closed form expression for $\dim_B K$ (this will be used to treat a example of application below). However, this condition is not necessary for $\overline \Delta_0 (D)$ to be given by a closed form expression as shows the situation where $K=\prod_{\ell=1}^d K_\ell$ is a Bara\'nski sponges given by the product of $d$ 1-dimensional self-similar sets with the same box dimension. Indeed, in this case $\dim_B K$ is attained by $\overline \Delta_0 (D)$ with $s(D)=1$, $\mathcal I^D_1=\mathcal I$ has a product structure, and one has to take $\gamma_{1,\ell}= \dim_B K_\ell$ for $\ell\in\{1,\ldots,d\}$. 

In Remark~\ref{remimproveKol} we provide an example of Bara\'nski sponge in $\mathbb{R}^3$ for which none of the above situations holds, so that the formula of Theorem~\ref{Formula}(2) does not  simplify to give a closed form expression for $\dim_B K$.
\end{remark}

\subsection*{Application  to the existence of a closed form expression for $\dim_B K$ for some Bara\'nski sponges considered by Fraser and Jurga}

We consider a model of Bara\'nski sponge in $\mathbb R^3$ introduced~in \cite{FrJu}. Fix $a,b,c>0$ such that $0<b<a<1$, $0<c<1-a$ and $b+c<1$. Consider   a positive integer $N\ge 3$ such that $N^{-1}<b$ and $K$, the attractor of the IFS consisting of the maps  $f_i: (x,y,z) \in\mathbb{R}^3\mapsto  (ax,by,N^{-1}(z+i-1))$, $1\le i\le N$, and $f_{N+1}:(x,y,z)\in\mathbb{R}^3\mapsto (cx+1-c,(1-b)y+b, N^{-1})$. The associated attractor $K$ is a Bara\'nski sponge; this model is slightly more general than one  model  considered in~\cite{FrJu} and~\cite{Kol} since we do not require $c<b$. Under this last additional requirement, \cite{FrJu} provides an upper bound for $\dim_B K$, which is shown to be not sharp for some parameters $a,b,c$ when $N$ is large enough, while \cite{Kol} improves the previous upper bound and, supported by numerical experiments,  conjectures that the new bound is sharp. Thanks to Theorem~\ref{Formula}(2), we obtain a closed form expression for $\dim_B K$ provided that $N$ is large enough. The link with the formula proposed in~\cite{Kol} is made in Section~\ref{Good/SPPC2} below. 

Let $D=(\{3\},\{1\},\{2\})$, $D'=(\{3\},\{2\},\{1\})$ and $D''=(\{3\},\{1,2\})$, which are the elements of $\widetilde {\mathscr D}$ for this model. Since for both $D$ and $D'$ the associated $A_r$ are singletons, by definition the set of those $\gamma$ such that $(0,\gamma)\in \Gamma_D$  (resp. $\Gamma_{D'}$) is a singleton $\{\gamma (D)\}$ (resp. $\{\gamma(D')\}$), so that both $\overline \Delta_0 (D)$ and $\overline\Delta_0 (D')$ are given by closed form expressions. 

Recall the definition of $\boldsymbol{q}_\gamma$ given in Theorem~\ref{Formula}(2). 

\begin{theorem}\label{Application}
For $N$ large enough, one has $(D,\boldsymbol{q}_{\gamma(D)})\in\widetilde{\mathscr{C}}$ and $\overline \Delta_0 (D'')\le \overline \Delta_0 (D)$. Consequently, $\dim_B K=\overline \Delta_0 (D)$ if $(D',\boldsymbol{q}_{\gamma(D')})\not\in\widetilde{\mathscr{C}}$ and $\dim_B K=\max(\overline \Delta_0 (D),\overline \Delta_0 (D'))$ otherwise. 

Moreover, denoting  by $\delta$  the unique solution of $a^\delta+c^\delta=1$ (that is the box dimension of $\pi^{\{1\}}(K)$) and $b_0$ the unique $b\in (0,a)$ such that $a^\delta\log(a/b)+c^\delta\log(c/(1-b))=0$, if $b\in [b_0,a)$, for $N$ large enough one has $(D',\boldsymbol{q}_{\gamma(D')})\not\in\widetilde{\mathscr{C}}$, and if $b\in (0,b_0)$, for $N$ large enough one has $(D',\boldsymbol{q}_{\gamma(D')})\in\widetilde{\mathscr{C}}$.
\end{theorem}

\begin{remark}
One can get similar conclusions by replacing $1-b$ by $d\le 1-b$ such that $c<d$.
\end{remark}

\subsection{Good sponges/SPPC condition, and extensions to good sponges of some results of~\cite{Kol} in the deterministic case}\label{G/SPPC-ext}

Let us start by introducing natural objects used along the paper to describe the deformation of the unit cube by successive iterates of the $f_i$ ($i\in \mathcal I$) picked according to a given sequence of probability vectors indexed by $\mathcal I$.

\subsubsection{\textbf{\textit{Nested family of principal subspaces adapted to the  Lyapounov exponents associated to a sequence $\boldsymbol{p}=(p^{(n)})_{n\in\mathbb{N}^+}\in P_{\mathcal I}^{\mathbb{N}^+}$ at scale $e^{-N}$ (I)}} }
Recall the definition of the Lyapunov exponents associated with a non negative vector~\eqref{chip}. 

\begin{definition}\label{objects}
For each $N\in\mathbb{N}^+$, and $\boldsymbol{p}=(p^{(n)})_{n\in\mathbb{N}^+}\in P_{\mathcal I}^{\mathbb{N}^+}$, define $\boldsymbol{p}_N=\sum_{n=1}^N p^{(n)}$ and $\widehat{\boldsymbol{p}}_N=\frac{1}{N} \boldsymbol{p}_N$. Then, for all $k\in\{1,\cdots, d\}$, let 
\begin{equation}\label{lambdakN}
\gamma_k(N)=\inf\{n\in\mathbb{N}^*:\,  n\chi_k(\widehat{\boldsymbol{p}}_n)>N\}.
\end{equation}
There exists a unique integer $s(N)\ge 1$ and a unique partition $({A_r(N)})_{1\le r\le s(N)}$ of $\{1\ldots,d\}$ such that $(i)$ for all $1\le r\le s(N)$, for all $k,k'\in A_r(N)$, one has $\gamma_k(N)=\gamma_{k'}(N):=g_r(N)$ and $(ii)$ for all $r<r'$ one has $g_r(N)<g_{r'}(N)$. 

We set $D_r(N)=\bigcup_{r'=r}^{s(N)} A_{r'}(N)$ for all $1\le r\le s(N)$, and $D(N)= (D_r(N))_{1\le r\le s(N)}$. By construction, for all $2\le r\le s(N)$, $k\in D_r(N)$ and $k'\in \bigcup_{r'=1}^{r-1}A_{r'}(N)$, one has $\chi_{k}(\widehat{\boldsymbol{p}}_{g_{r-1}(N)})\le \frac{N}{g_{r-1}(N)}< \chi_{k'}(\widehat{\boldsymbol{p}}_{g_{r-1}(N)})$. Thus $D_r(N)=D(p, x)\in\mathscr{D}$, where $p=\widehat{\boldsymbol{p}}_{g_{r-1}(N)}$ and $x=\frac{N}{g_{r-1}(N)}$. Also, $D_1(N)=\{1,\ldots,d\}$. 
\end{definition}

For each $\boldsymbol{i}=i_1\ldots i_n\ldots \in \Sigma$, setting $\boldsymbol{p}= \boldsymbol{p}(\boldsymbol{i})= (p(i_n))_{n\in\mathbb{N}^+}=((\mathbf{1}_{\{i\}}(i_n))_{i\in\mathcal I})_{n\in\mathbb{N}^+}$, for each $N\in\mathbb{N}^+$  we can consider $D^{(N)}(\boldsymbol{i})=((D_r(N))_{r=1}^{s(N)})$ defined as above. Then we define the finite set $\boldsymbol{D}=\bigcup_{N\in\mathbb{N}^+}\{D^{(N)}(\boldsymbol{i}):\,\boldsymbol{i}\in\Sigma\}$.

For the sake of completeness, we first give a direct definition of SPPC  starting from the objects defined above, and make the link with the presentation made of this condition in~\cite{Kol}\footnote{In \cite{BB25} the quick description we propose of this condition turns out to be a simplification.}; we also explain why obeying the SPPC implies to be good. Then, we explain that good sponges, whose definition has the virtue of conciseness, satisfy a weakened form of the SPPC.

\subsubsection{\textbf{\textit{Separation of Principal Projections Condition}}}\label{SPPC}  For each $D=(D_r)_{r=1}^s\in\boldsymbol{D}$ and  $1\le r\le s$, set $j_r=\#A_r$ and consider a permutation $\sigma_r$ of $A_r=\{k^{(r)}_1, \ldots, k^{(r)}_{j_r}\}$ identified with a permutation of $\{1,\ldots,j_r\}$.  Then, set $J_0=0$ and $J_r=\sum_{r'=1}^{r}j_{r'}$ for $1\le r\le s$, and define a permutation of $\{1,\ldots,d\}$  by setting, for all $1\le r\le s$ and $J_{r-1}+1\le j\le J_r$, $\sigma_{D,(\sigma_r)_{r=1}^s}(j)= k^{(r)}_{\sigma_r(j-J_{r-1})}$. Also,  if $D$ is associated with $\boldsymbol{i}\in\Sigma$ and $N\in\mathbb{N}^+$,  i.e. $D=D^{(N)}(\boldsymbol{i})$, anticipating the link with~\cite{Kol}, define $L_{e^{-N}}(\boldsymbol{i},j)=g_r(N)$, and for all $1\le j\le d$, set $D_{\sigma_{D,(\sigma_r)_{r=1}^s}}^{(j)}=\{\sigma_{D,(\sigma_r)_{r=1}^s}(j),\ldots, \sigma_{D,(\sigma_r)_{r=1}^s}(d)\}$.

The \textit{SPPC is satisfied} if the following additional geometric property holds: for all $D\in \boldsymbol{D}$,  there exists $(\sigma_r)_{r=1}^s\in\prod_{r=1}^s \mathfrak{S}(A_{r})$ such that for all $1\le j\le d$, for all $i,i'\in \mathcal I$, writing $D^{(j)}$ for $D_{\sigma_{D,(\sigma_r)_{r=1}^s}}^{(j)}$, either $f_i$ and $f_{i'}$ overlap exactly on $\mathbb R^{D^{(j)}}$or $\pi^{D^{(j)}}\circ {f_i}((0,1)^d)\cap \pi^{D^{(j)}}\circ  {f_{i'}}((0,1)^d)=\emptyset$. Fix such a $\sigma=\sigma_D$ and then set ${\boldsymbol{D}}'=\{(D^{(j)})_{j=1}^d: \, D\in \boldsymbol{D}\}$ and $\boldsymbol{S}=\{\sigma_D:\, D\in\boldsymbol{D}\}$. Note that in most of the situations $D\mapsto \sigma_D$ is not injective, while ${\boldsymbol{D}}'$ and $\boldsymbol{S}$ are in bijection. 

\begin{remark}
To relate this to the definition given in \cite{Kol}, for each $\sigma\in \boldsymbol{S}$ associated to some $D\in\boldsymbol{D}$, exactly in the same way  $(\mathcal{I}^D_r)_{r=1}^s$ was defined in Definition~\ref{coding}, using orthogonal projections on the subspaces $\mathbb{R}^{D^{(j)}}$ defined above, one can get a non increasing finite sequence  $(\mathcal{I}^\sigma_j)_{1\le j\le d}$ of subsets of $\mathcal I$ such that $\mathcal {I}^\sigma_1=\mathcal  I$, as well as the associate projections $\Pi^\sigma_j$ from $\mathcal  I$ onto  $\mathcal{I}^\sigma_j$, with the property that $\mathcal {I}^\sigma_{J_{r-1}}+1=\mathcal{I}^D_r$ for all $1\le r\le s$ and $\Pi^\sigma_{J_{r-1}+1}=\Pi^D_r$. 

Note that in \cite{Kol}, a different indexation is used so that, defining $\widetilde\sigma (d-j+1)=\sigma(j)$,  the sets $\mathcal {I}^{\widetilde \sigma}_{d-j+1}=\mathcal {I}^\sigma_{j}$ are considered and $L_{e^{-N}}(\boldsymbol{i},d-j+1)$ plays the role of $L_{e^{-N}}(\boldsymbol{i},j)$; moreover, rather than discretizing the scales as we do by considering the sequence $(e^{-N})_{N\in\mathbb{N}^+}$, all the scales $\delta\in (0,1)$ are considered, but it does not change anything. 
\end{remark}

\textbf{\textit{If the SPPC holds, the attractor $K$ is a good sponge:}} assume that the SPPC holds and take $D(p,x)\in \mathscr{D}$ (recall Definition~\ref{coding}). Upon increasing slightly $x$ we may assume without loss of generality that $\chi_k(p)<x$ for all $k\in D(p,x)$ and $\chi_k(p)>x$ for all $k\in \{1,\ldots,d\}\setminus D(p,x)$. Denote by $\mu_p$ the Bernoulli product measure on $(\Sigma, \mathcal B (\Sigma))$ associated with $p$. We leave the reader check that for $\mu_p$-almost every $\boldsymbol{i}\in \Sigma$, considering $\boldsymbol{p}=\boldsymbol{p}(\boldsymbol{i})$ as in Definition~\ref{objects}, for $N$ large enough, one has $\gamma_k(N)>\gamma_{k'}(N)$ for all $k\in D(p,x)$ and $k'\in \{1,\ldots,d\}\setminus D(p,x)$. It then results from the SPPC that for all $i,i'\in \mathcal I$, either $f_i$ and $f_{i'}$ overlap exactly on $\mathbb R^{D(p,x)}$,  or $\pi^{D(p,x)}\circ {f_i}((0,1)^d)\cap \pi^{D(p,x)}\circ  {f_{i'}}((0,1)^d)=\emptyset$.

\subsubsection{\textbf{\textit{Good sponges satisfy a weakened form of the SPPC}}}\label{Gsponge}  Suppose that $K$ is a good sponge. Let us sart with prelimary observations. 

Given $D\in \boldsymbol{D}$ (associated with $\boldsymbol{i}\in\Sigma$ and $N\ge 1$ as in Definition~\ref{objects}), for each $1\le r\le s=s(D)$ and $k\in A_r$ set  $\varphi_{r,k}: q\in\mathbb R^{\mathcal I^D_r}\mapsto \sum_{i\in\mathcal I^D_r} q_i|\log(|a_{i,k}|)|$ and consider the partition of $A_r$  into the union of equivalent classes $A_{r,m}$, $1\le m\le m_r$, for the relation $k\,\mathcal R\, k'$ if and only if $\varphi_{r,k}:=\varphi_{r,k'}$. By construction each $f_i$, $i\in\mathcal I$, is a similitude in restriction to $\mathbb R^{A_{r,m}}$, and this is a non trivial information only if $m_r\ge 2$. 

Pick one representent $k_{r,m}$ in each equivalence class $A_{r,m}$. By construction of the sets $A_r$, $1\le r\le s$, we can fix $(p_r)_{r=1}^s\in P_{\mathcal I}^s$ and $(x_r)_{r=1}^s\in \mathbb{R}_+^s$ such that for all $2\le r\le s+1$ one has $x_r<x_{r-1}$ and $\chi_k(p_{r-1})< x_{r-1}<\chi_{k'}(p_{r-1})$ for all $k\in D_r$ and $k'\in D_1\setminus D_r$, with the convention $D_{s+1}=\emptyset$ and $x_{s+1}=0$. Note that choosing  for each $1\le r\le s$ a probability vector $p'_r$ close enough to $p_r$, the inequalities  $\chi_k(p'_{r-1})< x_{r-1}<\chi_{k'}(p'_{r-1})$, $k\in D_r$ and $k'\in D_1\setminus D_r$, persist. Moreover, if $m_r\ge 2$, upon modifying slightly the vectors $p'_r$, for $k\in A_{r,m}$ and $k'\in A_{r,m'}$ with $m\neq m'$ one also has  $\chi_k(p_r')=\varphi_{r,k_{r,m}}(\Pi_{1,r}p'_r)\neq\varphi_{r,k_{r,m'}}(\Pi_{1,r}p'_r)=\chi_{k'}(p_r')$, since $\mathbb{R}^{\mathcal I}\setminus \bigcup_{1\le m\neq m'\le m_r} \mathrm{Ker}(\varphi_{r,k_{r,m}}\circ \Pi_{1,r}-\varphi_{r,k_{r,m'}}\circ \Pi_{1,r})$ is a dense open set. 

Take such vectors $(p'_r)_{r=1}^s$ and let $\widetilde \sigma_{r}$ be the permutation of $\{1,\ldots,m_r\}$ such that $\widetilde \varphi_{r,\tilde \sigma_{r}(1)}(p'_r)>\cdots>\widetilde \varphi_{r,\tilde \sigma_{r}(m_r)}(p'_r)$ if $m_r\ge 2$, and $\widetilde \sigma_{r}=\mathrm{Id}_{\{1\}}$ otherwise. For  $1\le r\le s$ and $1\le m\le m_r$ set $D_{r,m}= D_{r+1}\cup \bigcup_{m'=m}^{m_r} A_{r,\widetilde \sigma_r(m')}$; in particular, $D_{r,1}=D_{r}$.  

The previous observations show that for each  $1\le r\le s$ and $1\le m\le m_r$, there exists $x_{r,m}\in\mathbb{R}_+$ such that $(D_{r,m},x_{r,m})\in\mathscr{D}$, and if $1\le m\le m_r$, $D_{r,m+1}\subset D_{r,m}$, and either $\#(D_{r,m}\setminus D_{r,m+1})=1$ or each $f_{i}$, $i\in\mathcal{I}$, is a similitude in restriction to $\mathbb{R}^{D_{r,m+1}\setminus D_{r,m}}$.  To $\{D_{r,m}\}_{\substack{1\le r\le s\\1\le m\le m_r}}$ is associated a non increasing (in the lexicographical order) family $\{\mathcal I^D_{r,m}\}_{\substack{1\le r\le s\\1\le m\le m_r}}$ of subsets of $\mathcal I$ as in Definition~\ref{coding}. 

The  family $\{D_{r,m}\}_{\substack{1\le r\le s\\1\le m\le m_r+1}}$  can be rewritten as a decreasing family $(D^{(\ell)})_{\ell=1}^{L}$, where $L=\sum_{r=1}^s\sum_{m=1}^{m_r}\#A_{r,m}$; we also set $\mathcal I^{(\ell)}=\mathcal I_{r,m}$ if $D^{(\ell)}=D_{r,m}$, and $A^{(\ell)}=A_{r,m}=D^{(\ell)}\setminus   D^{(\ell+1)}$. 

To each $D\in\boldsymbol{D}$ we associate such a sequence $(D^{(\ell)})_{\ell=1}^{L}$, and we denote by $\widetilde {\boldsymbol{D}} $ the collection of such sequences obtained as $D$ describes $\boldsymbol{D}$. 

\textbf{\textit{Link with SPPC:}} the SPPC is satisfied iff, moreover,  for each $(D^{(\ell)})_{\ell=1}^{L}\in\widetilde {\boldsymbol{D}}$, for each $1\le \ell\le L$ such that $A^{(\ell)}=D^{(\ell)}\setminus   D^{(\ell+1)}$ has cardinality  $\ge 2$ (with the convention $D^{(L+1)}=\emptyset$), that is such that the restrictions of the $f_i$, $i\in\mathcal I$, to $\mathbb{R}^{A^{(\ell)}}$ are similitudes, one can find  $\sigma_\ell\in  \mathfrak{S}(A^{(\ell)})$ such that identifying $A^{(\ell)}$ with $\{1,\ldots,\#A^{(\ell)}\}$, for all $i,i'\in \mathcal I$ and $D'\in \big\{D'_{\ell'}=D^{(\ell+1)}\cup\bigcup_{k=\ell'}^{\#A^{(\ell)}} \{\sigma_\ell(k)\}: \, 1\le \ell'\le \#A^{(\ell)}\big \}$, either $f_i$ and $f_{i'}$ overlap exactly on $\mathbb R^{D'}$ or $\pi^{D'}\circ {f_i}((0,1)^d)\cap \pi^{D'}\circ  {f_{i'}}((0,1)^d)=\emptyset$. 

Upon inserting the sets $D'_{\ell'}$, $1\le \ell'\le \#A^{(\ell)}-1$ between $D^{(\ell)}$ and $D^{(\ell+1)}$, we can replace $(D^{(\ell)})_{\ell=1}^{L}$ by a new decreasing sequence $ D'=({D'}^{(\ell)})_{\ell=1}^{d}$ so that the set ${\boldsymbol{D}}'$ made of all these new sequences as $(D^{(\ell)})_{\ell=1}^{L}$ describes $\widetilde{\boldsymbol D}$, and the set $\boldsymbol{S}$ of associated permutations of $\{1,\ldots,d\}$ play the same role as in the first approach to the SPPC in Section~\ref{SPPC}.

\subsubsection{\textbf{Extensions of some results of~\cite{Kol}}}\label{Good/SPPC2}

We will use the objects and notations considered in the two previous sections. 

For $D=(D^{(\ell)})_{\ell=1}^{L}\in\widetilde {\boldsymbol{D}} $, $\boldsymbol{q}=(q_\ell)_{\ell=1}^L \in  \prod_{\ell=1}^L P_{\mathcal I^{(\ell)}}$ and $1\le \ell\le L$, for all $1\le \ell'\le \ell$, denote by $\chi^D_\ell(q_{\ell'})$ the value of $\chi_k(q_{\ell'})$ which is independent of $k\in A^{(\ell)}$. Then, set $C^D_1(\boldsymbol{q})=1/\chi^D_{1}(q_1)$ and recursively, for $2\le \ell\le L$, 
$$
C^D_\ell(\boldsymbol{q})=\Big (1-\sum_{\ell'=1}^{\ell-1} \chi^D_\ell(q_{\ell'})C^D_{\ell'}(\boldsymbol{q})\Big)/ \chi^D_\ell(q_{\ell}).
$$
Also, set
$$
{\widetilde{h}}^{D^{(\ell)}}(q_\ell)=h(q_\ell)+\sum_{j\in \mathcal I^{(\ell)}}q_{\ell,j}\log\mathbb{E}(N^{D^{(\ell)}}_j),
$$
where 
$$
N^{D^{(\ell)}}_j=\#\big\{i\in(\Pi^{D^{(\ell)}})^{-1}(\{j\}):\, c_i=1\big\}.
$$
The equality \eqref{varform} can be reformulated as follows.
\begin{corollary}\label{cormain}With probability 1, conditional on $K_\omega\neq\emptyset$, one has 
\begin{equation}\label{formvarKol}
\dim_B K= \sup_{D\in \widetilde{\boldsymbol{D}}}\max\Big\{\min_{1\le\ell\le L}\sum_{\ell'=1}^\ell C^D_{\ell'}(\boldsymbol{q}) \widetilde {h}^{D^{(\ell')}}(q_{\ell'})+ \sum_{\ell'=\ell+1}^L C^D_{\ell'}(\boldsymbol{q}) h(q_{\ell'}): \, \boldsymbol{q}\in \mathscr{Q}_D \Big\},
\end{equation}
where $\mathscr{Q}_D=\Big \{ \boldsymbol{q}\in\prod_{\ell=1}^L P_{\mathcal I^{(\ell)}},\, C^D_\ell(\boldsymbol{q})\ge 0\ \forall\, 1\le \ell \le L\Big\}$.
\end{corollary}

\begin{remark}When the SPPC holds and $K$ is deterministic, the previous statement  can be reformulated as the variational principle provided by~\cite{Kol} (using different notations), which uses $D'\in {\boldsymbol{D}}'$ rather than $D\in \widetilde{\boldsymbol{D}}$ so that 
$$
\dim_B K= \sup_{D'\in {\boldsymbol{D}}'}\max\Big\{\sum_{\ell'=1}^d C^{D'}_{\ell'} (\boldsymbol{q}) h(q_{\ell'}): \, \boldsymbol{q}\in \mathscr{Q}'_{D'} \Big\},
$$
where $\mathscr{Q}'_{D'}=\Big \{ \boldsymbol{q}\in\prod_{\ell'=1}^d P_{\mathcal I^{(\ell')}},\, C^{D'}_{\ell'}(\boldsymbol{q})\ge 0\ \forall\, 1\le \ell' \le d\Big\}$, the $C^{D'}_{\ell'}(\boldsymbol{q})$ being defined as the $C^{D}_\ell(\boldsymbol{q})$, except that now the $A^{(\ell')}$ are singletons. There is no difference with \eqref{formvarKol} since the difference between considering $\widetilde{\boldsymbol{D}}$ and ${\boldsymbol{D}}'$ is that in the later case one distinguishes all the directions over which the Lyapunov exponents are systematically the same,  which can provide no additional contribution in $\sum_{\ell=1}^d C^{D'}_{\ell'} (\boldsymbol{q}) h(q_{\ell'})$. 
\end{remark}

For $D\in \widetilde{\boldsymbol{D}}$, define by descending recursion for all $L \ge \ell\ge 1$, the number $\delta^D_\ell$ as the unique solution~of 
\begin{equation}\label{exform}
\sum_{i\in \mathcal I^{(\ell)}}\underbrace{|a_{i,k_\ell}|^\delta\prod_{\ell'=\ell+1}^L |a_{i,k_{\ell'}}|^{\delta^D_{\ell'}}}_{q^D_{\ell,i}}=1,
\end{equation}
where $A^{(\ell)}=\{k_\ell\}$ if $\# A^{(\ell)}=1$ and $k_\ell$ is any element of $ A^{(\ell)}$ otherwise. 
\begin{proposition}\label{propKol}One has 
\begin{equation}\label{inegKol}
\dim_B K\le \max_{D=(D^{(\ell)})_{\ell=1}^L\in \widetilde{\boldsymbol{D}}}\sum_{\ell=1}^L\delta^D_\ell.
\end{equation}
Moreover, there is equality as soon as there exists $(D^{(\ell)})_{\ell=1}^L\in \widetilde{\boldsymbol{D}}$ such that the above supremum is attained at $(D^{(\ell)})_{\ell=1}^L$, and the associated ${\boldsymbol{q}}^D=(q^D_\ell)_{\ell=1}^L$ satisfies  $C^{D}_\ell({\boldsymbol{q}}^D)\ge 0$ for all $1\le \ell\le L$. 
\end{proposition}

\begin{remark}\label{remimproveKol} When the SPPC holds, for $D'\in {\boldsymbol{D}}'$ \cite{Kol} defines (using different notations) for all $d\ge \ell'\ge 1$, the number $\delta^{D'}_{\ell'}$ as the unique solution~of 
\begin{equation}\label{exform}
\sum_{i\in \mathcal I^{(\ell')}}\underbrace{|a_{i,k_{\ell'}}|^\delta\prod_{\ell''=\ell'+1}^d |a_{i,k_{\ell''}}|^{\delta^{D'}_{\ell''}}}_{q^{D'}_{\ell',i}}=1,
\end{equation}
where $\{k_{\ell'}\}=A^{(\ell')}$ for all $1\le \ell'\le d$, and obtains  (\cite[Corollary 2.3]{Kol}) the inequality $\dim_B K\le \max_{D'=(D'^{(\ell')})_{\ell'=1}^d\in {\boldsymbol{D}}'}\sum_{\ell=1}^d\delta^{D'}_{\ell'}$. It is easily seen that this upper bound coincides with that of Proposition~\ref{inegKol} in this case.  

\noindent
(3)  It can be checked using  numerical experiments that in dimension $d=3$, there are examples of Bara\'nski sponges  such that $\widetilde{\boldsymbol{D}}={\boldsymbol{D}}'\simeq \boldsymbol{S}=\mathfrak{S}_3$ and for which there may exist or not $D\in \widetilde{\boldsymbol{D}}$ such that the second assertion of Proposition~\ref{propKol} holds (moreover, for a general good sponge, if such a $D$ does not exist, the proof of Proposition~\ref{propupperbound} can be exploited  to show that  $\max_{D\in \widetilde{\boldsymbol{D}}}\sum_{\ell=1}^L\delta^D_\ell$ overestimates $\dim_B K$). 

There are even such sponges  for which $\widetilde{\boldsymbol{D}}={\boldsymbol{D}}'\simeq \boldsymbol{S}=\mathfrak{S}_3$,  and for all $D\in \widetilde{\boldsymbol{D}}$, there exists $\ell\in\{2,3\}$ such that $C^{D}_\ell({\boldsymbol{q}}^D)<0$. Here is an example: 

Consider the three vectors $a^{(1)}=(a^{(1)}_0=0,4042, a^{(1)}_1=0,5958)$, $a^{(2)}=(a^{(2)}_0=0,4186, a^{(2)}_1=0,5814)$ and $a^{(3)}=(a^{(3)}_0=0,7437, a^{(3)}_1=0,2563)$

Then, for $i=(i_1,i_2,i_3)\in\mathcal I= \{(0,0,0), (0,0,1), (0,1,0), (1,0,0), (1,1,0)\}$, set 
$$
f_i:=f_{1,i_1}\otimes f_{2,i_2}\otimes f_{3,i_3}, \text{ where $f_{j,i_j}: x_j\in\mathbb{R}\mapsto a^{(j)}_{i_j}x_j+ t_{i_j}$, with }t_{i_j}=\begin{cases}0&\text{if }i_j=0\\ a^{(j)}_{0}&\text{if } i_j=1\end{cases}.
$$ 
The appoximate values of the  $(C^D_2(\boldsymbol{q}^D),C^D_3(\boldsymbol{q}^D))$, $D\in {\boldsymbol{D}}'=\widetilde{\boldsymbol{D}}$ are gathered in Table~\ref{tab:C2C3}. 
 \begin{table}[ht]
  \centering
  \renewcommand{\arraystretch}{1.2}
  \begin{tabular}{|c|r|r|}
    \hline
    $\sigma(D)$ & \multicolumn{1}{c|}{$C^D_2(\boldsymbol{q}^D)$} & \multicolumn{1}{c|}{$C^D_3(\boldsymbol{q}^D)$} \\
    \hline
    $(1,2,3)$ & $\mathbf{-0{,}009028}$ & $0{,}853299$ \\
    $(1,3,2)$ & $0{,}940191$ & $\mathbf{-0{,}979047}$ \\
    $(2,1,3)$ & $\mathbf{-0{,}005063}$ & $0{,}851642$ \\
    $(2,3,1)$ & $0{,}945831$ & $\mathbf{-0{,}989489}$ \\
    $(3,1,2)$ & $\mathbf{-1{,}070124}$ & $0{,}004382$ \\
    $(3,2,1)$ & $\mathbf{-1{,}065742}$ & $\mathbf{-0{,}004382}$ \\
    \hline
  \end{tabular}
  \caption{The set $\widetilde{\boldsymbol{D}}$ is in bijection with $\mathfrak{S}_3$. In the table the permutation associated with $D\in \widetilde{\boldsymbol{D}}$ is denoted $\sigma (D)$, and the corresponding (approximate) values of  $C^D_2(\boldsymbol{q}^D)$ and $C^D_3(\boldsymbol{q}^D)$ are given.} \label{tab:C2C3}
\end{table}

\noindent
(4) Our approach to derive \eqref{inegKol} differs from that of~\cite{Kol}. Instead of using \eqref{formvarKol} and the thermodynamic formalism, we deduce \eqref{inegKol} from \eqref{eqform}, which is itself derived from natural coverings. 

\noindent
(5) For the example  of Bar\'anski sponge $K$ in $\mathbb{R}^3$ discussed in~Section~\ref{secnewformula}, in the case $c<b$, \cite{Kol} conjectures that \eqref{inegKol} is an equality. When $N$ is large enough, the approach used to get Theorem~\ref{Application} confirms this equality when $(D',\boldsymbol{q}_{\gamma(D')})\in\widetilde{\mathscr{C}}$, but the way it provides $\dim_B K$ cannot say wether or not this property holds when $(D',\boldsymbol{q}_{\gamma(D')})\not\in\widetilde{\mathscr{C}}$.  
\end{remark}

The rest of the paper is organized as follows. Section~\ref{UB} is dedicated to the upper bounds for $\dim_B K_\omega$ provided by Theorems~\ref{main theorem} and~\ref{Formula}. The lower bound for $\dim_B K_\omega $ in  Theorem~\ref{main theorem} is proved in~Section~\ref{LB}. Theorem~\ref{main theorem}(1)$(ii)$ and (2) are established in Sections~\ref{MT(1)(ii)} and~\ref{MT(2)} respectively, while Theorem~\ref{main2} is proved Section~\ref{proofmain2}. Theorems~\ref{Minkowski-piK} and~\ref{Minkowski-K} are proved in Sections~\ref{dim2} and~\ref{dim2'} respectively. Finally Section~\ref{last} gathers the proofs of Theorem~\ref{Formula}(2), Theorem~\ref{Application}, Corollary~\ref{cormain} and Proposition~\ref{propKol}.

\subsection*{Declaration of generative AI use}
In the preparation of this paper, generative AI was used only to write the
Python programs used to search for the example of Remark~\ref{remimproveKol}(3) and
to typeset the associated Table~\ref{tab:C2C3}. Preliminary versions of the programs were
written with the free versions of ChatGPT (OpenAI) and Mistral (Mistral AI) in
March 2026; the final program and the table were produced with Claude Opus 5.6
(Anthropic) in December 2026. The authors have checked the numerical values
in the table. 

\section{Proofs of Theorem~\ref{main theorem}(1)$(i)$ (upper bound for $\overline\dim_B K_\omega$) and Theorem~\ref{Formula}(1)}\label{UB}

\subsection{Some definitions} We start by completing  Definition~\ref{objects}. 

\noindent\textbf{\textit{Nested family of principal subspaces adapted to the Lyapunov exponents associated to a sequence  $\boldsymbol{p}=(p^{(n)})_{n\in\mathbb{N}^+}\in {P_{\mathcal{I}}}^{\mathbb{N}^+}$at scale $e^{-N}$ (II)}}

\begin{definition}
Let $N\in\mathbb{N}^+$ and  $\boldsymbol{p}=(p^{(n)})_{n\in\mathbb{N}^+}\in P_{\mathcal I}^{\mathbb{N}^+}$. For all $1\le r\le s(N)$, set 
\begin{align}
\label{qrN}q_r(N)&=\frac{\Pi_{1,r}(\boldsymbol{p}_{g_r(N)}-\boldsymbol{p}_{g_{r-1}(N)})}{ g_r(N)-g_{r-1}(N)}\in P_{\mathcal I^{D(N)}_r},\\
\label{alpharq}\text{and }\alpha_r(q_1(N), \ldots, q_r(N))&=\frac{ g_r(N)-g_{r-1}(N)}{N}.
\end{align}
Note that 
$$
g_{r}(N)=N \sum_{r'=1}^r \alpha_{r'}(q_1(N), \ldots, q_{r'}(N)).
$$

By construction, for all $1\le r\le s(N)$, writing $q_{r}$ for $q_{r}(N)$,
$$
N^{-1}\Pi_{1,r}\boldsymbol{p}_{g_r(N)}=\alpha_r(q_1, \ldots, q_r)q_{r}+\sum_{r'=1}^{r-1} \alpha_{r'}(q_1, \ldots, q_{r'})\Pi_{r',r}q_{r'}
$$
so that 
\begin{align}\label{alphar}
\alpha_r(q_1, \ldots, q_r)
&=\frac{1}{\chi_k(q_r)}\left(\frac{\chi_k(\boldsymbol{p}_{g_r(N)})}{N}-\sum_{r'=1}^{r-1} \alpha_{r'}(q_1, \ldots, q_{r'}) \chi_k(q_{r'})\right)
\end{align}
is positive and independent of $k\in A_r(N)$, with $0<\frac{\chi_k(\boldsymbol{p}_{g_r(N)})}{N}-1\le \frac{1}{N}$. 
\end{definition}

Recall Definitions~\ref{coding} and \ref{DefC}. Next, we introduce objects similar to those considered in Definition~\ref{DefC}.

\begin{definition}\label{CN} For $N\in\mathbb{N}^+$ set 
$$
\mathscr C_{N}=\bigcup_{s=1}^d\left \{(D,\boldsymbol{q})=\big((D_1,\ldots D_s),(q_1,\cdots,q_s)\big)\in \mathscr D^{s}\times \mathcal P^s: \, \mathscr P_N(D,\boldsymbol{q})\text{ holds}\right \},
$$ 
where $\mathscr P_N(D,\boldsymbol{q})$ consists of  the following  properties: 

$(i)$ $\{1,\ldots,d\}=D_1\supset \cdots\supset D_s\neq\emptyset$ and the $D_r$ are pairwise distinct;

$(ii)$ $q_r\in P_{\mathcal I^D_r}$ for all $1\le r\le s$; 

$(iii)$ Set $D_{s+1}=\emptyset$ and for  $1\le r\le s$, $A_r=D_{r}\setminus D_{r+1}$.  There exists $(c_1,\ldots,c_d)\in (1,1+\frac{1}{N}]^d$ such that: 

$(a)$ for all $1\le r\le s$ and $k\in A_r$, $c_k$ depends on $(q_1,\ldots,q_r)$; 

$(b)$ $\frac{c_k}{\chi_k(q_1)}$ is a number independent of $k\in A_1$ that we denote by  $\alpha_1(q_1)$; 

$(c)$ Suppose that  $1\le r\le s-1$ and the positive weights $\alpha_{r'}(q_1,\ldots,q_{r'})$, $1\le r'\le r-1$, have been constructed. It holds that $\frac{1}{\chi_k(q_r)}\left(c_k-\sum_{r'=1}^{r-1}\alpha_{r'}(q_1,\ldots,q_{r'})\chi_k(q_{r'})\right)$ is positive and independent of $k\in A_r$. This number is denoted $\alpha_{r}(q_1,\ldots,q_{r})$. 
\end{definition}

\begin{definition}\label{DeltaDN}
At first, note that if $\boldsymbol{p} \in P_{\mathcal I}^{\mathbb{N}^+}$, then  $\big (D(N),\big (q_r(N)\big)_{r=1}^{s(N)}\big)\in \mathscr{C}_{N}$ for all $N\in\mathbb{N}^+$. 

For $1\le r\le s(N)$, similarly to what was done for the elements of $\widetilde {\mathscr{C}}$ in \eqref{SigmaDqr}, set
$$
\Delta(D(N),(q_1(N),\ldots,q_{s}(N)),r)=\sum_{r'=1}^r\alpha_{r'}(q_1(N),\ldots,q_{r'}(N))\widetilde h_{r'}(q_{r'}(N))+\sum_{r'=r+1}^{s(N)}h(q_{r'}(N)).
$$
\end{definition}

For each $\boldsymbol{i}=i_1\ldots i_n\ldots \in \Sigma$ and $N\in\mathbb{N}^+$  we will consider the objects defined just above for the sequence $\boldsymbol{p}= \boldsymbol{p}(\boldsymbol{i})= (p(i_n))_{n\in\mathbb{N}^+}=((\mathbf{1}_{\{i\}}(i_n))_{i\in\mathcal I})_{n\in\mathbb{N}^+}$.

\begin{definition}\label{DNtDN} Define $\mathcal D_N$ as the set of those $D=(D_1,\ldots, D_s)$ such that $(D,\boldsymbol{q})\in \bigcup_{N\in\mathbb{N}^+} \mathscr C_N$ for some $\boldsymbol{q}=(q_1,\ldots,q_s)\in \prod_{r=1}^sP_{\mathcal I^D_r}$.

Also, define $\widetilde {\mathcal D}_N$ as the subset of those $D\in\mathcal D_N$ for which there exits $\boldsymbol{i}\in\Sigma$ such that taking $\boldsymbol{p}= \boldsymbol{p}(\boldsymbol{i})$, one has $D=D(N)$. 

Finally, for $D\in \widetilde {\mathcal D}_N$, denote by $Q_N^D$ the set of those $(q_1(N),\ldots,q_s(N))$ associated to $\boldsymbol{p}= \boldsymbol{p}(\boldsymbol{i})$ for some $\boldsymbol{i}\in\Sigma$ and such that $D(N)=D$. 
\end{definition}

Note that $\bigcup_{N\in\mathbb{N}^+} \mathcal D_N$ is finite.  

The product $\prod_{r=1}^s P_{\mathcal I^D_r}$ is endowed with the distance $d_\infty$ associated to the norm 
$$
\|(q_r)_{r=1}^s\|=\max_{1\le r\le s} \|q_{r}\|_\infty.
$$

\subsection{Proof of Theorem~\ref{main theorem}(1)$(i)$; upper bound for $\overline\dim_B K_\omega$}\label{sec.2.1.2} 

Fix $\epsilon\in (0,1)$. For each $N\in\mathbb{N}^+$ and each $D=(D_1,\ldots D_s)\in \widetilde{\mathcal D}_N$, fix a finite  $\epsilon/2$-covering  $\widetilde Q^D_{\epsilon/2}$ of $\prod_{r=1}^s P_{\mathcal I^D_r}$, such that the elements of $\widetilde Q^D_{\epsilon/2}$ are vectors whose components are $\ge \epsilon/2$.
From this covering, as soon as $N$ is large enough, we can easily get an $\epsilon$-covering $Q^D_{N,\epsilon}$ of $Q_N^D$ of cardinality $\le \# \widetilde Q^D_{\epsilon/2}$. Note that $\# \widetilde Q^D_{\epsilon/2}$ can be taken smaller than or equal to $\lceil \frac{4}{\epsilon}\rceil ^{\sum_{r=1}^s \#\mathcal I^D_r}$, but only the finiteness of this cardinality will matter. 

We index the elements of $Q^D_{N,\epsilon}$ by a set $\mathcal J^D_{N,\epsilon}$ so that 
$$
Q^D_{N,\epsilon}=\left \{\boldsymbol{q}^{(j)}: j\in \mathcal J^D_{N,\epsilon}\right\},
$$ 
where $\boldsymbol{q}^{(j)}=(q^{(j)}_1(N),\ldots, q^{(j)}_s(N))$ is associated to $\boldsymbol{p}(\boldsymbol{i^}{(j)})$ for some  $\boldsymbol{i^}{(j)}\in\Sigma$. The associated integers $g_1(N),\ldots,g_s(N)$ as in Definition~\ref{objects} are denoted  $g^{(j)}_1(N),\ldots,g^{(j)}_s(N)$.

In order to construct appropriate coverings of $\Sigma_\omega$ and $K_\omega$, for each $\boldsymbol{i}\in \Sigma$ such that  $\boldsymbol{p}=\boldsymbol{p}(\boldsymbol{i})$ satisfies that $D(N)=D$ and $d_\infty((q_r(N))_{r=1}^s, (q^{(j)}_r(N))_{r=1}^s)\le \epsilon$ for some $j\in \mathcal J^D_{N,\epsilon}$, we need to estimate, for all $1\le r\le s$, the distance between the vectors $\Pi^D_{1,r} \big (\boldsymbol{p}_{g^{(j)}_{r}(N)}(\boldsymbol{i}^{(j)})-\boldsymbol{p}_{g^{(j)}_{r-1}(N)}(\boldsymbol{i}^{(j)})\big ) $  and $\Pi^D_{1,r} \big (\boldsymbol{p}_{g_{r}(N)}(\boldsymbol{i})-\boldsymbol{p}_{g_{r-1}(N)}(\boldsymbol{i})\big ) $, that is the distance between the vectors $\sum_{n=g^{(j)}_{r-1}(N)+1}^{g^{(j)}_{r}(N)}\Pi^D_{1,r}p(i^{(j)}_n)$ and $\sum_{n=g^{(j)}_{r-1}(N)+1}^{g^{(j)}_{r}(N)}\Pi^D_{1,r}p(i_n)$. This is done in the following lemma.

\begin{lemma}\label{lemcomp}There exists a constant $C>0$ depending only on $d$ and the diagonal parts of the $f_i$, $i\in\mathcal I$, such that for all  $N\ge 1/\epsilon$, for all $D\in\widetilde{\mathcal D}_N$, for all $\boldsymbol{i}\in \Sigma$ such that  $\boldsymbol{p}=\boldsymbol{p}(\boldsymbol{i})$ satisfies that $D(N)=D$, if  $j\in \mathcal J^D_{N,\epsilon}$  satisfies $d_\infty((q_r(N))_{r=1}^s, (q^{(j)}_r(N))_{r=1}^s)\le \epsilon$, then 
$$
\delta_r=\max_{1\le r\le s}\left\|\sum_{n=g^{(j)}_{r-1}(N)+1}^{g^{(j)}_{r}(N)}\Pi^D_{1,r}p(i^{(j)}_n)-\sum_{n=g^{(j)}_{r-1}(N)+1}^{g^{(j)}_{r}(N)}\Pi^D_{1,r}p(i_n)\right\|_\infty\le C N\epsilon.  
$$
\end{lemma}

\begin{proof} Fix $N\ge 1/\epsilon$, $D\in\widetilde{\mathcal D}_N$, $\boldsymbol{i}\in \Sigma$ such that  $\boldsymbol{p}=\boldsymbol{p}(\boldsymbol{i})$ satisfies that $D(N)=D$, as well as $j\in \mathcal J^D_{N,\epsilon}$  such that $d_\infty((q_r(N))_{r=1}^s, (q^{(j)}_r(N))_{r=1}^s)\le \epsilon$. One has, dropping the dependence in $N$ to shorten the expressions, and using \eqref{qrN}
\begin{align*}
\delta&_r\le \|(g^{(j)}_{r}-g^{(j)}_{r-1})q^{(j)}_r-(g_{r}-g_{r-1}) q_r\|_\infty + |g^{(j)}_{r-1}-g_{r-1}|+|g^{(j)}_{r}-g_{r}|\\
&\le (g^{(j)}_{r}-g^{(j)}_{r-1})\|q^{(j)}_r-q_r\|_\infty+2(|g^{(j)}_{r-1}-g_{r-1}|+|g^{(j)}_{r}-g_{r}|).
\end{align*}
Moreover,
\begin{equation}\label{eqA}
|g^{(j)}_{r}-g_{r}|\le |(g^{(j)}_{r}-g^{(j)}_{r-1})-(g_{r}-g_{r-1})|+|g^{(j)}_{r-1}-g_{r-1}|
\end{equation}
and
\begin{equation}\label{eqB}
|(g^{(j)}_{r}-g^{(j)}_{r-1})-(g_{r}-g_{r-1})|= N|\alpha_r(q^{(j)}_1,\ldots,q^{(j)}_r)-\alpha_r(q_1,\ldots,q_r)|.
\end{equation}
It is easily deduced from \eqref{alphar} and an induction that there exist  constants $C_1$ and $C_1'$ depending only on $d$ and the diagonal parts of the $f_i$, $i\in\mathcal I$, such that 
\begin{align*}
\sup_{1\le r\le s}&|\alpha_r(q^{(j)}_1,\ldots,q^{(j)}_r)-\alpha_r(q_1,\ldots,q_r)|\\
&\le C_1 \left(\frac{1}{N}+\max_{1\le r\le s} \max_{k\in A_r} \left|\frac{1}{\chi_k(q^{(j)}_r)}-\frac{1}{\chi_k(q_r)}\right |+|\chi_k(q^{(j)}_r)-\chi_k(q_r)|\right)\\
&\le C_1'\left(\frac{1}{N}+\|(q^{(j)}_r)_{r=1}^s-(q_r)_{r=1}^s\|\right)\le C_1'\left(\frac{1}{N}+\epsilon\right ).
\end{align*}
This, together with \eqref{eqA} and \eqref{eqB} and the fact that $g^{(j)}_0-g_0=0$, yields $|g^{(j)}_{r}-g_{r}|\le C_1' r\left(1+\epsilon N\right )$ and finally, since  $N\ge 1/\epsilon$, 
$$
\delta_r\le (g^{(j)}_{r}-g^{(j)}_{r-1})\|q^{(j)}_r-q_r\|_\infty +4C_1' r\left(1+\epsilon N\right )\le C N\epsilon,  
$$
where $C$ is a constant depending only on $d$ and the diagonal parts of the $f_i$, $i\in\mathcal I$. 
\end{proof}

\begin{definition}
For  $N\ge 1/\epsilon$, $D=(D_1,\ldots D_s)\in \widetilde{\mathcal D}_N$, $j\in \mathcal J^D_{N,\epsilon}$, $U=(U_1,\ldots,U_s)\in \prod_{r=1}^s(\mathcal I^D_r)^{g^{(j)}_r(N)-g^{(j)}_{r-1}(N)}$, and $1\le r\le s$, set
$$
B_{U_1,\ldots,U_r}=\left \{\boldsymbol{i}\in\Sigma: \, \forall \, 1\le r'\le r, \Pi^D_{1,r}\left (\sigma^{g^{(j)}_{r'-1}(N)}(\boldsymbol{i})_{|g^{(j)}_{r'}(N)-g^{(j)}_{r'-1}(N)}\right )=U_{r'}\right\},
$$ 
and simply denote $B_U=B_{U_1,\ldots,U_s}$. Also, define the parallelepiped 
\begin{equation}\label{QU}
Q_U=\prod_{r=1}^s \pi^{A_r}f_{\boldsymbol{i}_{|g^{(j)}_r(N)}}([0,1]^d),
\end{equation}
where $\boldsymbol{i}$ is any element of $B_U$. 
\end{definition}

\begin{definition} Let $C$ be the constant of Lemma~\ref{lemcomp}. 

For  $N\ge 1/\epsilon$, $D=(D_1,\ldots D_s)\in \widetilde{\mathcal D}_N$, $j\in \mathcal J^D_{N,\epsilon}$
and $1\le r\le s$, denote by $\mathcal{U}^{D,j,r}_{N,\epsilon}$ the set  of those $(U_1,\ldots,U_r)$ in $\prod_{r'=1}^r(\mathcal I^D_{r'})^{g^{(j)}_{r'}(N)-g^{(j)}_{r'-1}(N)}$ such that, writing $g^{(j)}_{r'}$ for $g^{(j)}_{r'}(N)$ and $q^{(j)}_{r'}$ for $q^{(j)}_{r'}(N)$, and $U_{r'}=u^{(r')}_1\cdots u^{(r')}_{g^{(j)}_{r'}-g^{(j)}_{r'-1}}$, one has 
\begin{equation}\label{eqC'}
\max_{1\le r'\le r} \max_{i\in \mathcal I^D_{r'}}\left|\#\{1\le n\le g^{(j)}_{r'}-g^{(j)}_{r'-1}:\, u^{(r')}_n=i\}-(g^{(j)}_{r'}-g^{(j)}_{r'-1})q^{(j)}_{r',i}\right|\le C N\epsilon.
\end{equation}
\end{definition}

We can deduce from Lemma~\ref{lemcomp} that for all integers $N\ge 1/\epsilon$, one has 
\begin{equation}\label{coverings}
\Sigma_\omega\subset\bigcup_{D\in \widetilde {\mathcal D}_N}\bigcup_{j\in\mathcal J^D_{N,\epsilon}}  \bigcup_{\substack{U\in \mathcal{U}^{D,j,s}_{N,\epsilon}\\B_U\cap\Sigma_\omega\neq\emptyset}} B_U\text{ and } K_\omega\subset\bigcup_{D\in \widetilde {\mathcal D}_N}\bigcup_{j\in\mathcal J^D_{N,\epsilon}}  \bigcup_{\substack{U\in \mathcal{U}^{D,j,s}_{N,\epsilon}\\B_U\cap\Sigma_\omega\neq\emptyset}} Q_U.
\end{equation}

Fix  $N\ge 1/\epsilon$, $D=(D_1,\ldots D_s)\in \widetilde{\mathcal D}_N$, and $j\in \mathcal J^D_{N,\epsilon}$. The following lemma provides and upper bound for $\#\left \{U\in \mathcal{U}^{D,j,s}_{N,\epsilon}: \, B_U\cap\Sigma_\omega\neq\emptyset\right\}$, as well as  for $\mathbb{E}(\#\{(U_1,\ldots,U_r)\in \mathcal{U}^{D,j,r}_{N,\epsilon}:\, B_{U_1,\cdots,U_r}\cap\Sigma_\omega\neq\emptyset\})$, for all $1\le r\le s$ (when $r=s$ the bounds are different). 

\begin{lemma}\label{first estimate} There exists a constant $\widetilde C>0$ depending on the linear parts of the $f_i$, $i\in \mathcal I$, and $\#\mathcal I$ only, such that 
\begin{align}\label{eqE}
&\mathbb{E}(\#\{U\in \mathcal{U}^{D,j,s}_{N,\epsilon}:\, B_U\cap\Sigma_\omega\neq\emptyset\})\\
\nonumber&\le \exp \Big (N \min_{1\le r\le s} \sum_{r'=1}^r \alpha_{r'}(q^{(j)}_1(N), \ldots, q^{(j)}_{r'}(N))\widetilde h_{r'}(q^{(j)}_{r'}(N))\\
\nonumber&\quad \quad\quad \quad\quad \quad\quad \quad+\sum_{r'=r+1}^s \alpha_{r'}(q^{(j)}_1(N), \ldots, q^{(j)}_{r'}(N)) h_{r'}(q^{(j)}_{r'}(N)) +\widetilde CN\epsilon |\log(\epsilon)|\Big ).
\end{align}
Also, for all $1\le r\le s$, 
\begin{align}\label{eqE'}
&\mathbb{E}(\#\{(U_1,\ldots,U_r)\in \mathcal{U}^{D,j,r}_{N,\epsilon}:\, B_{U_1,\cdots,U_r}\cap\Sigma_\omega\neq\emptyset\})\\
\nonumber&\le  \exp \Big (N \sum_{r'=1}^r \alpha_{r'}(q^{(j)}_1(N), \ldots, q^{(j)}_{r'}(N))\widetilde h_{r'}(q^{(j)}_{r'}(N))+\widetilde CN\epsilon |\log(\epsilon)|\Big ).
\end{align}
\end{lemma}

\begin{proof}For each $U=(U_1,\ldots,U_s)\in \prod_{r=1}^s(\mathcal I^D_r)^{g^{(j)}_r(N)-g^{(j)}_{r-1}(N)}$, set $\mathcal V_r(U)=\{ (V_1,\ldots,V_r)\in\prod_{r'=1}^r\mathcal I^{g^{(j)}_{r'}(N)-g^{(j)}_{r'-1}(N)}:\, \forall\, 1\le r'\le r,\, \Pi^D_{r'}V_{r'}=U_{r'}\}$. For each $1\le r\le s$, dropping  the dependence upon $N$ and $j$, it is easily seen that writing again $U_r=u^{(r)}_1\cdots u^{(r)}_{g^{(j)}_r-g^{(j)}_{r-1}}$, one has 
\begin{align*}
\mathbb{P}(B_U\cap\Sigma_\omega\neq\emptyset)\le \mathbb{P}(B_U\cap\Sigma_{\omega,g_r}\neq\emptyset)
&\le \mathbb{P}(B_{U_1,\ldots,U_r}\cap\Sigma_{\omega,g_r}\neq\emptyset)\\&\le \mathbb{E}\Big (\sum_{(V_1,\ldots,V_r)\in  \mathcal V_r(U)} \prod_{r'=1}^r \mathbf{1}_{[V_{r'}]\cap \Sigma^{V_1\cdots V_{r'-1}}_{g_{r'}-g_{r'-1},\omega}\neq\emptyset}\Big )\\
&= \prod_{r'=1}^r \prod_{n=g_{r'-1}+1}^{g_{r'}} \mathbb{E}(N^D_{r,u^{(r')}_n}).
\end{align*}
Thus, 
\begin{equation}\label{probaball}
\mathbb{P}(B_U\cap\Sigma_\omega\neq\emptyset)\le \min_{1\le r\le s} \prod_{r'=1}^r \prod_{n=g^{(j)}_{r'-1}(N)+1}^{g^{(j)}_{r'}(N)} \mathbb{E}(N^D_{r,u^{(r')}_n}).
\end{equation}
If, moreover, $U\in \mathcal{U}^{D,j,s}_{N,\epsilon}$, using Lemma~\ref{lemcomp} one gets, for all $1\le r\le s$: 
\begin{align}\label{eqD}
\log \prod_{r'=1}^r \prod_{n=g^{(j)}_{r'-1}(N)+1}^{g^{(j)}_{r'}(N)} \mathbb{E}(N^D_{r,u^{(r')}_n})& \le \sum_{r'=1}^r (g^{(j)}_r(N)-g^{(j)}_{r-1}(N)) \sum_{i\in \mathcal I^D_r} q^{(j)}_{r,i}(N) \log( \mathbb{E}(N^D_{r,i}))\\
\nonumber&+CN\epsilon \cdot (s\#\mathcal I) \max_{1\le r\le s} \max_{i\in\mathcal I^D_r} |\log( \mathbb{E}(N^D_{r,i}))|.
\end{align}
Recall  that we required that for each $(q_r)_{r=1}^s\in \widetilde Q^D_{\epsilon/2}$, the components of each $q_r$ are larger than or equal to $\epsilon/2$. Consider such an element  
for which one has $\|(q_r)_{r=1}^s-(q^{(j)}_r(N))_{r=1}^s\|\le \epsilon/2$, so that \eqref{eqC'} implies
$$
\max_{1\le r\le s} \max_{i\in \mathcal I^D_r}\left|\#\{1\le n\le g^{(j)}_r-g^{(j)}_{r-1}:\, u^{(r)}_n=i\}-(g^{(j)}_r-g^{(j)}_{r-1})q_{r,i}\right|\le CN\epsilon+g^{(j)}_s\epsilon/2.
$$
However, there exists a constant $\Lambda$ depending on the linear parts of the $f_i$, $i\in\mathcal I$, only such that $g^{(j)}_s(N)\le \Lambda N$. Thus, upon replacing $C$ by $C+\Lambda$, one has
$$
\max_{1\le r\le s} \max_{i\in \mathcal I^D_r}\left|\#\{1\le n\le g^{(j)}_r-g^{(j)}_{r-1}:\, u^{(r')}_n=i\}-(g^{(j)}_r-g^{(j)}_{r-1})q_{r,i}\right|\le C N\epsilon.
$$
A standard estimate then yields 
$$
\log \#\mathcal{U}^{D,j,s}_{N,\epsilon}\le \sum_{r=1}^s (g^{(j)}_r(N)-g^{(j)}_{r-1}(N)) h(q_{r}) + CN\epsilon |\log(\frac{\epsilon}{2})|,
$$
and denoting by $M$ an absolute constant such that for all $x,y>0$ satisfying $|x-y|\le \epsilon/2$ one has $|x\log x-y\log y|\le M\epsilon|\log(\epsilon/2)|$, we deduce that 
\begin{align*}
\log \#\mathcal{U}^{D,j,s}_{N,\epsilon}\le \sum_{r=1}^s (g^{(j)}_r(N)-g^{(j)}_{r-1}(N)) h(q^{(j)}_{r}) +( s(\#\mathcal I)M\Lambda+C) N\epsilon |\log(\frac{\epsilon}{2})|.
\end{align*}
Combining this inequality with \eqref{eqD}, we get a constant $\widetilde C>0$ depending only on $\{f_i\}_{i\in\mathcal I}$ and $\# \mathcal I$ such that 
\begin{align*}
&\mathbb{E}(\#\{U\in \mathcal{U}^{D,j,s}_{N,\epsilon}:\, B_U\cap\Sigma_\omega\neq\emptyset\})\\
&\le \exp \Big (\sum_{r=1}^s (g^{(j)}_r(N)-g^{(j)}_{r-1}(N)) h(q^{(j)}_{r}(N))\\
&\quad \quad\quad \quad+\min_{1\le r\le s} \sum_{r'=1}^r (g^{(j)}_r(N)-g^{(j)}_{r-1}(N)) \sum_{i\in \mathcal I^D_r} (q^{(j)}_{r}(N))_i \log( \mathbb{E}(N^D_{r,i})) +\widetilde CN\epsilon |\log(\epsilon)|\Big ).
\end{align*}
Remembering that $\alpha_r(q^{(j)}_1(N), \ldots, q^{(j)}_r(N))=\frac{ g^{(j)}_r(N)-g^{(j)}_{r-1}(N)}{N}$ as well as the definition of $\widetilde h_r(\cdot)$, we get \eqref{eqE}.

Now, for $1\le r\le s$, let us estimate the cardinality of those $(U_1,\ldots,U_r)\in \mathcal{U}^{D,j,r}_{N,\epsilon}$ such that $B_{U_1,\ldots,U_r}\cap\Sigma_\omega\neq\emptyset$ in the following way. We  have already obtained that $ \mathbb{P}(B_{U_1,\ldots,U_r}\cap\Sigma_\omega\neq\emptyset)\le  \prod_{r'=1}^r \prod_{n=g_{r'-1}+1}^{g_{r'}} \mathbb{E}(N^D_{r,u_n})$, and the estimates used to find an upper bound for $\#\mathcal{U}^{D,j,s}_{N,\epsilon}$ also show that 
$$
\log \#\mathcal{U}^{D,j,r}_{N,\epsilon}\le  \sum_{r'=1}^r(g^{(j)}_{r'}(N)-g^{(j)}_{r'-1}(N)) h(q^{(j)}_{r'}) +( r(\#\mathcal I)M\Lambda+C'') N\epsilon |\log(\frac{\epsilon}{2})|;
$$
combining these facts with \eqref{eqD}, we get \eqref{eqE'}.
\end{proof}

Now, we notice that the set $\{U\in \mathcal{U}^{D,j,s}_{N,\epsilon}: \, B_U\neq\emptyset\}$ is non-empty only if for each $1\le r\le s$, the set $\{(U_1,\ldots,U_r)\in \mathcal{U}^{D,j,r}_{N,\epsilon}:\, B_{U_1,\ldots,U_r}\cap\Sigma_\omega\neq\emptyset\}$ is non-empty. Since $\#\widetilde{\mathcal D}_N$ is uniformly bounded with respect to $N$, and given $\epsilon\in (0,1)$,  each $\#\mathcal J^D_{N,\epsilon}$ is uniformly bounded with respect to $D$ and $N$ as well,  we deduce from the Borel-Cantelli lemma the following 

\begin{fact}\label{fact1}
 With probability~1, conditional on $\Sigma_\omega\neq\emptyset$, for $N$ large enough, for all $D\in\widetilde D_N$ and $j\in \mathcal J^D_{N,\epsilon}$, for $\{U\in \mathcal{U}^{D,j,s}_{N,\epsilon}: \, B_U\neq\emptyset\}$ to be non empty one must have 
\begin{equation}\label{eqF}
\min _{1\le r\le s}  \sum_{r'=1}^r \alpha_{r'}(q^{(j)}_1(N), \ldots, q^{(j)}_{r'}(N))\widetilde h_{r'}(q^{(j)}_{r'}(N))\ge -2\widetilde C\epsilon |\log(\epsilon)|.
\end{equation}
\end{fact}
\begin{definition}\label{tildeJ} Set 
$$
\widetilde {\mathcal J}^D_{N,\epsilon}=\{j\in \mathcal J^D_{N,\epsilon}:\, \eqref{eqF} \text{ hods}\}.
$$
\end{definition}
Due to  \eqref{eqE} and the Borel-Cantelli lemma again,  for $N$ large enough one has also has,  for all $D\in\widetilde D_N$ and $j\in \widetilde{\mathcal J}^D_{N,\epsilon}$, for \begin{align*}
&\#\{U\in \mathcal{U}^{D,j,s}_{N,\epsilon}: \, B_U\cap\Sigma_\omega \neq\emptyset\}\\
\nonumber&\le \exp \Big (N \min_{1\le r\le s} \sum_{r'=1}^r \alpha_{r'}(q^{(j)}_1(N), \ldots, q^{(j)}_{r'}(N))\widetilde h_{r'}(q^{(j)}_{r'}(N))\\
\nonumber&\quad \quad\quad \quad\quad \quad\quad \quad+\sum_{r'=r+1}^s \alpha_{r'}(q^{(j)}_1(N), \ldots, q^{(j)}_{r'}(N)) h_{r'}(q^{(j)}_{r'}(N)) +2\widetilde CN\epsilon |\log(\epsilon)|\Big )\\
\nonumber&=\exp \Big (N  \min_{1\le r\le s} \Delta(D,\boldsymbol{q}^{(j)}(N),r)+2\widetilde CN\epsilon |\log(\epsilon)|\Big ) \quad (\text{using Definition~\ref{DeltaDN}}).
\end{align*}
Now, observe that for each $U\in \mathcal{U}^{D,j}_{N,\epsilon}$,  for each $1\le r\le s$ and $k\in A_r$, the side of $Q_U$ in the $k$-th direction has a length equal to 
$$
r_k(U)=\exp\left(\sum_{r'=1}^r\sum_{i\in\mathcal I^D_{r'}}(\#\{1\le n\le g^{(j)}_{r'}(N)-g^{(j)}_{r'-1}(N):\, u^{(r')}_n=i\})\log(|a_{i,k}|)\right),
$$
 so that using \eqref{eqC'} we get $r_k(U)\le e^{-g_r(N)\chi_k(q^{(j)})+\Lambda' N\epsilon}\le e^{-N+\Lambda' N\epsilon}$ for some $\Lambda'>0$ depending on $\{f_i\}_{i\in\mathcal I}$ only. 
 
 Finally, we can cover $K_\omega$ by at most 
 $$
 \mathcal N(N,\epsilon)=\#\widetilde D_N \#\mathcal J^D_{N,\epsilon}\exp \Big (N \sup_{D\in \widetilde D_N, j\in \mathcal J^D_{N,\epsilon}} \min_{1\le r\le s} \Delta(D,\boldsymbol{q}^{(j)}(N),r)+2\widetilde C\epsilon |\log(\epsilon)|\Big )$$
 rectangles of the form $Q_U$ whose sides lengths are bounded by $e^{-N+\Lambda' N\epsilon}$, so $K_\omega$ is covered by at most as many cubes of sides lengths equal  $e^{-N+\Lambda' N\epsilon}$. This yields 
\begin{align*}
\overline \dim_BK_\omega&\le \limsup_{\epsilon\to 0}\limsup_{N\to\infty} \frac{\log (\mathcal N(N,\epsilon))}{N(1-\Lambda'\epsilon)}\\
 &=\limsup_{\epsilon\to 0} \limsup_{N\to\infty}\frac{\log \sup_{D\in \widetilde D_N, j\in \mathcal J^D_{N,\epsilon}} \min_{1\le r\le s} \Delta(D,\boldsymbol{q}^{(j)}(N),r)+2\widetilde C\epsilon |\log(\epsilon)}{1-\Lambda'\epsilon}\\
 &:=\Delta.
\end{align*}
Without loss of generality, we can consider $D\in\bigcup_{N\ge 1}\widetilde D_N$, as well as a positive sequence $(\epsilon_k)_{k\in\mathbb{N}}$, an increasing sequence $(N_k)_{k\in\mathbb{N}}$ and for each $k\in\mathbb{N}$ integers $j_k\in \widetilde{\mathcal J}^D_{N_k,\epsilon_k}$ such that  $\Delta=\displaystyle \lim_{k\to +\infty} \frac{\min_{1\le r\le s} \Delta(D,\boldsymbol{q}^{(j_k)}(N_k),r)+2\widetilde C\epsilon_k |\log(\epsilon_k)|}{1-\Lambda'\epsilon_k}$. Upon extracting a subsequence, we can also assume that $\boldsymbol{q}^{(j_k)}(N_k)$ converges to $\boldsymbol{q}=(q_1,\ldots,q_s)$ as $k\to+\infty$. 

Before continuing the proof we need the following observation.
\begin{remark}\label{equivform}
An equivalent formulation of $(iii)$ in Definition~\ref{DefC} is  

$(iii')$: set $p_1=q_1$. The exponent $\chi_k(q_1)=\chi_k(p_1)$ is independent of $k\in A_1$ and denoted $\widetilde \chi_1(p_1)$.  Assuming that $1\le r\le s-1$ and $(p_1,\ldots, p_{r-1})\in\prod_{r'=1}^{r-1} P_{\mathcal I^D_{r'}}$  has been constructed such that for each $1\le r'\le r-1$, $p_{r'}$ only depends on $(q_1,\ldots, q_{r'})$, $\chi_k(p_{r'})$ is independent of $k\in A_{r'}$ and denoted $\widetilde\chi_{r'}(p_{r'})$, and $\widetilde \chi_{r'}(p_{r'})<\widetilde \chi_{r'-1}(p_{r'-1})$ if $r'\ge 2$. Then, the solution $\chi$ of the equation    
$$
1=\left(\frac{1}{\chi}-\frac{1}{\widetilde\chi_{r-1}(p_{r-1})}\right) \chi_k(q_r)+\sum_{r'=1}^{r-1}  \left(\frac{1}{\widetilde\chi_{r'}(p_{r'})}-\frac{1}{\widetilde\chi_{r'-1}(p_{r'-1})}\right )\chi_k(\Pi^D_{r',r}q_{r'})
$$
is independent of $k\in A_r$. Moreover, $\chi <\widetilde \chi_{r-1}(p_{r-1})$. One sets
\begin{equation}\label{pr}
 p_r=\left(\frac{1}{\chi}-\frac{1}{\widetilde\chi_{r-1}(p_{r-1})}\right )\chi \cdot q_r+\sum_{r'=1}^{r-1}  \left(\frac{1}{\widetilde\chi_{r'}(p_{r'})}-\frac{1}{\widetilde\chi_{r'-1}(p_{r'-1})}\right) \chi \cdot  \Pi^D_{r',r}q_{r'}.
\end{equation}
By construction $p_r\in P_{\mathcal I^D_r}$ and it only depends on $(q_1,\ldots,q_r)$, $\chi_k(p_r)=\chi$ for all $k\in A_r$, and this number is denoted $\widetilde \chi_r(p_r)$. 

The link between $(iii)$ and $(iii')$ is that $\alpha_r(q_1,\ldots,q_r)=\frac{1}{\widetilde \chi_r(p_r)}-\frac{1}{\widetilde\chi_{r-1}(p_{r-1})}$, with the convention $\frac{1}{\widetilde\chi_{0}(p_0)}=0$. Indeed, this directly yields $(iii)$ from $(iii')$ and $(iii')$ follows from $(iii)$ after determining exponents $\overline \chi_r$ via the relation $\frac{1}{\overline \chi_r}-\frac{1}{\overline \chi_{r-1}} = \alpha_r(q_1,\ldots,q_r)$ and with the convention $\frac{1}{\overline \chi_{0}(p_0)}=0$, and defining the vectors $p_r$ via \eqref{pr}, where $\chi$ is replaced by $\overline \chi_r$ and the $\widetilde\chi_{r'}(p_{r'})$ by  the $\overline \chi_{r'}$. 
\end{remark}

Now, recall  Definitions~\ref{DefC} and~\ref{CN} of $\widetilde {\mathscr C}$ and $\mathscr C_N$ respectively,  as well as \eqref{eqF}. All the quantities introduced in Definition~\ref{DefC} are well defined for $(D,\boldsymbol{q})$, with $\chi_k(q_r)$ independent of $k\in A_r$, and the only phenomenon which can prevent $\boldsymbol{q}$ from belonging to $\widetilde{\mathscr C}$ is that $s\ge 2$ and  for some, and possibly several $2\le r\le s$, $\alpha(q_1,\ldots,q_r)$ vanishes, that is $\widetilde \chi_r(p_r)=\widetilde \chi_{r-1}(p_{r-1})$ (with the notation of Remark~\ref{equivform}). To get an element of $\widetilde{\mathscr C}$, first consider $\boldsymbol{\chi}=\{\widetilde \chi_r(p_r):\, 1\le r\le s\}$ and denote by $\beta_1, \ldots, \beta_{s'}$ its elements written in decreasing order. Then for $1\le r'\le s'$ set  $\widetilde A_{r'}=\bigcup_{r: \widetilde \chi_r(p_r)=\beta_{r'}}A_r$, $\widetilde D_{r'}=\bigcup_{r=r(r')}^{s'} \widetilde A_r$, and $\widetilde q_{r'}=q_{r}$ where $r=r(r')=\min\{1\le r\le s: \widetilde \chi_r(p_r)=\beta_{r'}\}$. Finally, set $\widetilde D=(\widetilde D_1,\ldots, \widetilde D_{s'})$ and note that $(\widetilde D, \boldsymbol{\widetilde q})\in\widetilde {\mathscr C}$ with $\Pi^{\widetilde D}_{r'}=\Pi^D_{r(r')}$ and $\widetilde \chi_{r'}(\widetilde p_{r'})=\beta_{r'}$ for all $1\le r'\le s'$, and  $\Delta=\min_{1\le r'\le s'} \Delta(\widetilde D,\boldsymbol{\widetilde q},r')$. 
 
\subsection{Proof of Theorem~\ref{Formula}(1)}

\subsubsection{Preliminary alternative upper bound for $\overline \dim_B K_\omega$}\label{sec1.2.1} We begin with a remark.

\begin{remark}\label{remgammaD} Recall Definition~\ref{DNtDN}. The definition of $\Gamma_D$ given in Section~\ref{secnewformula} for $D\in\widetilde{\mathscr{D}}$ naturally extends to any $D=(D_r)_{r=1}^{s(D)}\in \bigcup_{N\ge 1}\mathcal D_N$. Similarly, one can define for $(\theta,\gamma)\in \Gamma_D$ the quantities $\delta_r(\theta,\gamma)$ for $1\le r\le s(D)$, and then $\overline\Delta(D)$ and $\overline\Delta_0(D)$ as in \eqref{form} and~\eqref{form'} respectively. 

More generally, the same can be done with any $D=(D_r)_{1\le r\le s}\in \mathscr{D}^s$, such that  $D_1\supset \cdots\supset D_s\neq\emptyset$ and the $D_r$ are pairwise distinct. 
\end{remark}

For $\epsilon\in (0,1)$ and $N\in\mathbb N^+\ge 1/\epsilon$, set $\widetilde {\boldsymbol{D}}_{N,\epsilon}=\{D\in\widetilde{\mathcal D}_N: \, \widetilde {\mathcal J}_{N,\epsilon}^D\neq\emptyset\}$ (where $\widetilde {\mathcal J}_{N,\epsilon}^D$ is defined in Fact~\eqref{fact1}, and it equals ${\mathcal J}_{N,\epsilon}^D$ in the deterministic case). Then define $\widetilde{\boldsymbol{D}}_\epsilon=\limsup_{N\to\infty} \widetilde {\boldsymbol{D}}_{N,\epsilon}$.  

\begin{proposition}\label{propupperbound} With probability 1, conditional on $K_\omega\neq\emptyset$, one has 
\begin{align}
\label{B1}\dim_B K_\omega&\le \limsup_{\epsilon \to 0^+}\max_{D\in\widetilde{\boldsymbol{D}}_\epsilon }\overline \Delta (D).
\end{align}
In the deterministic case, this simplifies to be 
\begin{align}
\label{B2}\dim_B K&\le \limsup_{\epsilon \to 0^+}\max_{D\in\widetilde{\boldsymbol{D}}_\epsilon }\overline \Delta_0 (D).
\end{align}
\end{proposition}
Ideas from  the following proof will be used to derive Theorem~\ref{Formula}(1).
\begin{proof}
Fix $\epsilon\in (0,1)$ and recall that Fact~\ref{fact1} tells us that with probability 1,  for $N $ large enough, one has  
\begin{equation}\label{Union}
K_\omega\subset \bigcup_{D\in\widetilde{\mathcal D}(N)}\bigcup_{j\in\widetilde{\mathcal J}^D_{N,\epsilon}}\bigcup_{\substack{U\in\mathcal{U}_{N,\epsilon}^{D,j,s}\\B_U\cap \Sigma_\omega\neq\emptyset}}Q_U.
\end{equation}
 
Fix $N\ge 1/\epsilon$, $D \in\widetilde D(N)$ and $j\in \widetilde{\mathcal J}^D_{N,\epsilon}$.  We will need the following new estimate of $\mathbb{E}(\#\{U\in \mathcal{U}^{D,j,s}_{N,\epsilon}:\, B_U\cap\Sigma_\omega\neq\emptyset\})$ from above, which  is a priori less precise than that provided by~Lemma~\ref{first estimate}. 

\begin{lemma}\label{second estimate} There exists a constant $C>0$ depending on the linear parts of the $f_i$, $i\in \mathcal I$, such that for all $(\theta,\gamma)=\big ((\theta_r)_{r=1}^{s(D)},(\gamma_r)_{r=1}^{s(D)}\big)\in \Gamma_D$, one has 
$$
\mathbb{E}(\#\{U\in \mathcal{U}^{D,j,s}_{N,\epsilon}:\, B_U\cap\Sigma_\omega\neq\emptyset\})\le C e^{N\sum_{r=1}^s\delta_r(\theta,\gamma)}.
$$
\end{lemma}

In particular, taking the infimum over $(\theta,\gamma)$ and setting $\overline{\Delta}_\epsilon=\sup\{\overline{\Delta}(D):\, D\in \widetilde{\boldsymbol{D}}_\epsilon\}$, we get 
$$
\mathbb{E}(\#\{U\in \mathcal{U}^{D,j,s}_{N,\epsilon}:\, B_U\cap\Sigma_\omega\neq\emptyset\})\le  C e^{N \overline{\Delta}(D)}\le C e^{N \overline{\Delta}_\epsilon}.
$$
Then, since  $\bigcup_{N\ge 1}\widetilde{\mathcal D}(N)$ is finite, the expected number of rectangles $Q_U$ in this union written  on the right hand side of \eqref{Union} is $O(e^{N\overline{\Delta}_\epsilon})$. This implies that   with probability 1, conditional on $\{ K_\omega\neq\emptyset\}$, for all $\epsilon>0$, for $N$ large enough this number is not larger than $e^{N(\overline{\Delta}_\epsilon+\epsilon)}$. Since the rectangles $Q_U$ have parwise disjoint interiors and sides lengths $\approx e^{-N}$, we conclude that $\overline \dim_B K_\omega\le \overline{\Delta}_\epsilon +O(\epsilon) $, hence $\overline \dim_B K_\omega\le \limsup_{\epsilon\to 0^+} \overline{\Delta}_\epsilon$. 
 \end{proof}
 
\begin{proof}[Proof of Lemma~\ref{second estimate}]
Our approach is inspired by that used to determine $\dim_B \pi^{\{1\}}(K_\omega)$ when $K$ is a 2-dimensional self-similar Sierpi\'nski carpet (see e.g., \cite{Fal}).   

Fix $(\theta,\gamma)=\big ((\theta_r)_{r=1}^{s(D)},(\gamma_r)_{r=1}^{s(D)}\big)\in  \Gamma_D$. We simply denote $s(D)$ by $s$.

To do so, denote by $\mathscr{U}_{N,\epsilon}^{D,j,s-1}$ the projection of $\mathcal{U}^{D,j,s}_{N,\epsilon}$ on $\prod_{r=1}^{s-1}(\mathcal I^D_r)^{g^{(j)}_r(N)-g^{(j)}_{r-1}(N)}$ (if $s=1$ by convention it contains the empty word $\boldsymbol{\epsilon}$). Then,  given $(U_1,\ldots,U_{s-1})\in\mathscr{U}_{N,\epsilon}^{D,j,s-1}$, set $\mathscr U_s(U_1,\ldots,U_{s-1})=\big \{U_s:\, U=(U_1,\ldots,U_{s-1},U_s)\in \mathcal{U}_{N,\epsilon}^{D,j,s}\big \}$. By construction, the cylinders $[U_s]$, $U_s\in  \mathscr U_s(U_1,\ldots,U_{s-1})$, are pairwise disjoint. Moreover, for $U=(U_1,\ldots,U_s)\in \mathcal{U}_{N,\epsilon}^{D,j,s}$, writing $g_r$ for $g^{(j)}_{r}$ and defining $\mathcal V_r(U)=\{ (V_1,\ldots,V_r)\in\prod_{r'=1}^r\mathcal I^{g_{r'}-g_{r'-1}}:\, \forall\, 1\le r'\le r,\, \Pi^D_{r'}V_{r'}=U_{r'}\}$ for $1\le r\le s$ and  $\mathcal V_0=\{\boldsymbol{\epsilon}\}$, since $\theta_s\in (0,1)$, one has 
\begin{align*}
&\mathbf{1}_{\{B_{U_1\cdots U_s}\cap\Sigma_{\omega, g_s}\neq\emptyset\}}\\
&\le \sum_{(V_1,\ldots,V_{s})\in \mathcal V_{s}(U)}  \prod_{r=1}^{s}\mathbf{1}_{[V_{r}]\cap \Sigma^{V_1\cdots V_{r-1}}_{\omega,g_{r}-g_{r-1}}\neq\emptyset}\\
&=\sum_{(V_1,\ldots,V_{s-1})\in \mathcal V_{s-1}(U)}  \prod_{r=1}^{s-1}\mathbf{1}_{[V_{r}]\cap \Sigma^{V_1\cdots V_{r-1}}_{\omega,g_{r}-g_{r-1}}\neq\emptyset}\sum_{V_{s}\in \mathcal I^{g_{s}-g_{s-1}}_s:\, \Pi^D_s(V_s)=U_s} \mathbf{1}_{[V_{s}]\cap \Sigma^{V_1\cdots V_{s-1}}_{\omega,g_{s}-g_{s-1}}\neq\emptyset}\\
&\le \Big (\sum_{(V_1,\ldots,V_{s-1})\in \mathcal V_{s-1}(U)}  \prod_{r=1}^{s-1}\mathbf{1}_{[V_{r}]\cap \Sigma^{V_1\cdots V_{r-1}}_{\omega,g_{r}-g_{r-1}}\neq\emptyset}\sum_{V_{s}\in \mathcal I^{g_{s}-g_{s-1}}_s:\, \Pi^D_s(V_s)=U_s} \mathbf{1}_{[V_{s}]\cap \Sigma^{V_1\cdots V_{s-1}}_{\omega,g_{s}-g_{s-1}}\neq\emptyset}\Big )^{\theta_s}\\
&\le \sum_{(V_1,\ldots,V_{s-1})\in  \mathcal V_{s-1}(U)}  \prod_{r=1}^{s-1}\mathbf{1}_{[V_{r}]\cap \Sigma^{V_1\cdots V_{r-1}}_{\omega,g_{r}-g_{r-1}}\neq\emptyset}\Big (\underbrace{\sum_{V_{s}\in \mathcal I^{g_{s}-g_{s-1}}_s:\, \Pi^D_s(V_s)=U_s} \mathbf{1}_{[V_{s}]\cap \Sigma^{V_1\cdots V_{s-1}}_{\omega,g_{s}-g_{s-1}}\neq\emptyset}\}}_{Z(V_1,\cdots V_{s-1})}\Big )^{\theta_s}.
\end{align*}
Consequently, taking into account the fact that  by construction the $Z(V_1,\cdots V_{s-1})$s are independent of the $\prod_{r=1}^{s-1}\mathbf{1}_{[V_{r}]\cap \Sigma^{V_1\cdots V_{r-1}}_{\omega,g_{r}-g_{r-1}}\neq\emptyset}$s, and using Jensen's inequality, one gets
\begin{align*}
&\mathbb{P}(B_U\cap\Sigma_{\omega, g_s}\neq\emptyset\}| B_{U_1,\ldots,U_{s-1}}\cap \Sigma_{\omega, g_{s-1}}\neq\emptyset)\\
&\le  \sum_{(V_1,\ldots,V_{s-1})\in  \mathcal V_{s-1}(U)}  \prod_{r=1}^{s-1}\mathbf{1}_{[V_{r}]\cap \Sigma^{V_1\cdots V_{r-1}}_{\omega,g_{r}-g_{r-1}}\neq\emptyset}\mathbb{E}\Big (\Big(\sum_{V_{s}\in \mathcal I^{g_{s}-g_{s-1}}_s} \mathbf{1}_{[V_{s}]\cap \Sigma^{V_1\cdots V_{s-1}}_{\omega,g_{s}-g_{s-1}}\neq\emptyset}\Big )^{\theta_s}\Big) \\
&\le \sum_{(V_1,\ldots,V_{s-1})\in  \mathcal V_{s-1}(U)}  \prod_{r=1}^{s-1}\mathbf{1}_{[V_{r}]\cap \Sigma^{V_1\cdots V_{r-1}}_{\omega,g_{r}-g_{r-1}}\neq\emptyset}\Big(\mathbb{E}\Big (\sum_{V_{s}\in \mathcal I^{g_{s}-g_{s-1}}_s} \mathbf{1}_{[V_{s}]\cap \Sigma^{V_1\cdots V_{s-1}}_{\omega,g_{s}-g_{s-1}}\neq\emptyset}\Big )\Big)^{\theta_s}\\
&= \sum_{(V_1,\ldots,V_{s-1})\in  \mathcal V_{s-1}(U)}  \prod_{r=1}^{s-1}\mathbf{1}_{[V_{r}]\cap \Sigma^{V_1\cdots V_{r-1}}_{\omega,g_{r}-g_{r-1}}\neq\emptyset}\prod_{n=g_{s-1}+1}^{g_{s}} (\mathbb{E}(N^D_{s,u^{(s)}_n}))^{\theta_s}.
\end{align*}
Let $\nu_{s,\gamma_s}$ be the Bernoulli product measure on $\mathcal I_s^{\mathbb{N}^+}$ associated to the probability vector $\Big (\mathbb{E}(N^D_{s,i})^{\theta_{s}} \prod_{k\in A_s}|a_{i,k}|^{\gamma_{s,k}}\Big )_{i\in\mathcal I_s}$. One deduces from the previous estimate that 
\begin{align*}
&\sum_{U_s\in \mathscr U_s(U_1,\ldots,U_{s-1})}\mathbb{P}(B_U\cap\Sigma_{\omega, g_s}\neq\emptyset| B_{U_1,\ldots,U_{s-1}}\cap \Sigma_{\omega, g_{s-1}}\neq\emptyset)\\
& \le \sum_{(V_1,\ldots,V_{s-1})\in  \mathcal  V_{s-1}(U)}  \prod_{r=1}^{s-1}\mathbf{1}_{[V_{r}]\cap \Sigma^{V_1\cdots V_{r-1}}_{\omega,g_{r}-g_{r-1}}\neq\emptyset}\\
&\qquad\qquad\qquad\qquad\qquad \cdot \sum_{U_s\in \mathscr U_s(U_1,\ldots,U_{s-1})}\nu_{s,\gamma_s}([U_s])\prod_{n=g_{s-1}+1}^{g_{s}} \prod_{k\in A_s}|a_{u_n^{(s)},k}|^{-\gamma_{s,k}}.
 \end{align*}
 However, by construction, $\forall\, k\in A_s$, $\prod_{n=g_{s-1}+1}^{g_{s}} |a_{u_n^{(s)},k}| \approx e^{-N}\prod_{r=1}^{s-1}\prod_{n=g_{r-1}+1}^{g_{r}} |a_{u_n^{(r)},k}|^{-1}$, where $\approx$ means that the ratio between the terms on the left hand and right hand side is bounded away from 0 and $+\infty$ by constants depending on $\{f_i\}_{i\in\mathcal I}$ only, and the right hand side does not depend on $U_s$. Moreover, since the cylinders $[U_s]$ are pairwise disjoint, $\sum_{U_s\in \mathscr U_s(U_1,\ldots,U_{s-1})}\nu_{s,k_s}([U_s])^{\otimes (g_s-g_{s-1})}\le \nu_{s,k_s}(\mathcal I_s^{\mathbb{N}^+})^{g_s-g_{s-1}}=1$. Setting 
 $$
 \mathcal A(U_r,\gamma_s)=\prod_{n=g_{r-1}+1}^{g_{r}} \prod_{k\in A_s}|a_{u_n^{(r)},k}|^{\gamma_{s,k}},
$$ 
the previous observation  yields, recalling that $\delta_s(\theta,\gamma)=\sum_{k\in A_s}\gamma_{s,k}$, 
\begin{align*}
&\sum_{U_s\in \mathscr U_s(U_1,\ldots,U_{s-1})}\mathbb{P}(B_U\cap\Sigma_{\omega, g_s}\neq\emptyset| B_{U_1,\ldots,U_{s-1}}\cap \Sigma_{\omega, g_{s-1}}\neq\emptyset)\\
&=O\left[\sum_{(V_r)_{r=1}^{s-1}\in  \mathcal  V_{s-1}(U)}  \Big[\prod_{r=1}^{s-1}\mathbf{1}_{[V_{r}]\cap \Sigma^{V_1\cdots V_{r-1}}_{\omega,g_{r}-g_{r-1}}\neq\emptyset}\Big]\cdot\Big [\prod_{r=1}^{s-1}\prod_{n=g_{r-1}+1}^{g_{r}} \prod_{k\in A_s}|a_{u_n^{(r)},k}|^{\gamma_{s,k}}\Big ]\prod_{k\in A_s}e^{N\gamma_{s,k}}\right]\\
& =O\left[\sum_{((V_r)_{r=1}^{s-1}\in  \mathcal  V_{s-1}(U)}  \Big[\prod_{r=1}^{s-1}\mathbf{1}_{[V_{r}]\cap \Sigma^{V_1\cdots V_{r-1}}_{\omega,g_{r}-g_{r-1}}\neq\emptyset} \mathcal A(U_r,k_s)\Big ]e^{N\delta_s(\theta,\gamma)}\right].
 \end{align*}
Summing up this estimate over $\mathscr{U}_N^{D,j,s-1}$ yields
\begin{align*} 
&e^{-N\delta_s(\theta,\gamma)} \mathbb{E}\sum_{U\in \mathcal{U}_{N,\epsilon}^{D,j,s}}\mathbf{1}_{\{B_U\cap\Sigma_{\omega, g_s}\neq\emptyset\}}\\
&=O\Big (\mathbb{E}\Big ( \sum_{U=(U_r)_{r=1}^{s-1}\in\mathscr{U}_N^{D,j,s-1}} \Big (\prod_{r=1}^{s-1}\mathcal A(U_r,k_s)\Big)\sum_{(V_r)_{r=1}^{s-1}\in  \mathcal V_{s-1}(U)} \prod_{r=1}^{s-1}\mathbf{1}_{[V_{r}]\cap \Sigma^{V_1\cdots V_{r-1}}_{\omega,g_{r}-g_{r-1}}\neq\emptyset}  \Big)\Big ).
\end{align*}
If $s=1$ we are done since the right hand side is a $O(1)$. Otherwise, we can argue as above to get 
\begin{align*} 
&e^{-N\delta_s(\theta,\gamma)} \mathbb{E}\sum_{U\in \mathcal{U}_{N,\epsilon}^{D,j,s}}\mathbf{1}_{\{B_U\cap\Sigma_{\omega, g_s}\neq\emptyset\}}\\
&=O\Big (\mathbb{E}\Big ( \sum_{U=(U_r)_{r=1}^{s-2}\in\mathscr{U}_{N,\epsilon}^{D,s-2}}\Big ( \prod_{r=1}^{s-2}\mathcal A(U_r,\gamma_s)\Big ) \sum_{(V_r)_{r=1}^{s-2}\in  V_{s-2}(U)} \prod_{r=1}^{s-2}\mathbf{1}_{[V_{r}]\cap \Sigma^{V_1\cdots V_{r-1}}_{\omega,g_{r}-g_{r-1}}\neq\emptyset} \\
&\qquad\qquad\cdot  \sum_{U_{s-1}\in  \mathscr U_{s-1}(U_1,\ldots,U_{s-2})} \prod_{n=g_{s-2}+1}^{g_{s-1}}\prod_{k\in A_s}|a_{u_n^{(s-1)},k}|^{\gamma_{s,k}}(\mathbb{E}(N^D_{s-1, u_n^{(s-1)}}))^{\theta_{s-1}}\Big)\Big ).
\end{align*}
We can now consider the Bernoulli product measure on $\mathcal I_{s-1}^{\mathbb{N}^+}$ associated to the probability vector $\Big (\mathbb{E}(N^D_{s-1,i}))^{\theta_{s-1}} \Big (\prod_{k\in A_{s-1}}|a_{i,k}|^{\gamma_{s-1,k}}\Big ) \Big (\prod_{k\in A_s}|a_{i,k}|^{\gamma_{s,k}}\Big )\Big )_{i\in\mathcal I^D_{s-1}}$, together with the pairwise disjointness of the cylinders $[U_{s-1}]$, $U_{s-1}\in U_{s-1}(U_1,\ldots,U_{s-2})$, and the fact that for all $k\in A_{s-1}$ one has $ \prod_{n=g_{s-2}+1}^{g_{s-1}} |a_{u_n^{(s-1)},k}| \approx e^{-N}\prod_{r=1}^{s-2}\prod_{n=g_{r-1}+1}^{g_{r}} |a_{u_n^{(r)},k}|^{-1}$ to get, after setting 
$$
\mathcal A(U_r,\gamma_{s-1})= \prod_{n=g_{r-1}+1}^{g_{r}} \Big (\prod_{k\in A_{s-1}}|a_{u^{(r)}_n,k}|^{\gamma_{s-1,k}}\Big ),
$$
\begin{align*} 
&e^{-N(\delta_s(\theta,\gamma)+ \delta_{s-1}(\theta,\gamma))}\mathbb{E}\sum_{U\in \mathcal{U}_{N,\epsilon}^{D,j,s}}\mathbf{1}_{\{B_U\cap\Sigma_{\omega, g_s}\neq\emptyset\}}\\
&=O\Big (\mathbb{E}\Big ( \sum_{U=(U_r)_{r=1}^{s-2}\in\mathscr{U}_N^{D,j,s-2}} \prod_{r=1}^{s-2}\mathcal A(U_r,\gamma_s)\mathcal A(U_r,\gamma_{s-1}))\\
&\qquad\qquad\qquad\qquad\qquad\qquad\qquad\qquad\qquad\cdot  \sum_{(V_r)_{r=1}^{s-2}\in  V_{s-2}(U)} \prod_{r=1}^{s-2}\mathbf{1}_{[V_{r}]\cap \Sigma^{V_1\cdots V_{r-1}}_{\omega,g_{r}-g_{r-1}}\neq\emptyset}  \Big)\Big ).
\end{align*}
Continuing recursively we get 
$$
e^{-N\sum_{r=1}^s\delta_r(\theta,\gamma)}\, \mathbb{E}\sum_{U\in \mathcal{U}_{N,\epsilon}^{D,j,s}}\mathbf{1}_{\{B_U\cap\Sigma_{\omega, g_s(U_1,\ldots,U_s)}\neq\emptyset\}}=O(1),
$$
where $O$ depends on the linear parts of the $(f_i)_{i\in\mathcal I}$ only. 
 \end{proof}

 \subsubsection{Proof of Theorem~\ref{Formula}(1)} We are going to use arguments coming from both  the proof provided by Section~\ref{sec.2.1.2} and the proof of Proposition~\ref{propupperbound}.
 
 Let 
 $$
\widetilde \Delta=\limsup_{\epsilon\to 0} \limsup_{N\to\infty}\sup_{D\in \widetilde D_N, j\in \widetilde{\mathcal J}^D_{N,\epsilon}} \frac{1}{N}\log \mathbb{E}(\#\{U\in \mathcal{U}^{D,j,s}_{N,\epsilon}:\, B_U\cap\Sigma_\omega\neq\emptyset\}).
 $$

The same type of argument as that used in the paragraph preceding Remark~\ref{equivform} in Section~\ref{sec.2.1.2} naturally yields $\overline \dim_B K_\omega\le  \widetilde \Delta$ almost surely. Moreover, like at the end of Section~\ref{sec.2.1.2}, without loss of generality, we can consider $D\in\bigcup_{N\ge 1}\widetilde D_N$, as well as a positive sequence $(\epsilon_k)_{k\in\mathbb{N}}$, an increasing sequence $(N_k)_{k\in\mathbb{N}}$ and for each $k\in\mathbb{N}$ integers $j_k\in \widetilde{\mathcal J}^D_{N_k,\epsilon_k}$ such that  $\widetilde \Delta=\displaystyle \lim_{k\to +\infty} \frac{1}{N_k}\log \mathbb{E}(\#\{U\in \mathcal{U}^{D,j_k,s}_{N_k,\epsilon_k}:\, B_U\cap\Sigma_\omega\neq\emptyset\})$, and in addition, upon extracting a subsequence, we can also assume that $\boldsymbol{q}^{(j_k)}(N_k)$ converges to $\boldsymbol{q}=(q_1,\ldots,q_s)$ as $k\to+\infty$; then from $\boldsymbol{q}$ we can get $(\widetilde D, \boldsymbol{\widetilde q})\in\widetilde {\mathscr C}$ in the same way as in the paragraph we refer to; using the same notation, for $1\le r'\le s'$, we recall that $r(r')= \min \{1\le r\le s:A_r\subset \widetilde A_{r'}\}$ and define $\widetilde r(r')= \max\{1\le r\le s:A_r\subset \widetilde A_{r'}\}$. We note that $\mathcal I^{\widetilde D}_{r'}=\mathcal I^D_{r(r')}$. 

Fix $\epsilon\in (0,1)$. For $k\in\mathbb{N}_+$,  set 
$$
\bar g_{r'}^{(j_k)}(N_k)= g_{\widetilde r(r')}^{(j_k)}(N_k)-g_{ r(r')}^{(j_k)}(N_k).
$$ 
For any $U=(U_1,\ldots,U_s)\in \mathcal{U}^{D,j_k,s}_{N_k,\epsilon_k}$, define $\mathrm{Cov}(U)$ as the set of those $\overline U=(\overline U_1,\ldots,\overline U_{s'})\in\prod_{r'=1}^{s'} (\mathcal I^{\widetilde D}_{r'})^{g_{\widetilde r(r')}^{(j_k)}(N_k)-g_{\widetilde r(r'-1)}^{(j_k)}(N_k)}$ such that for all $1\le r'\le s'$ and $r$ such that $A_r\subset \widetilde A_{r'}$, one has 
$$
U_r=\Pi^{D}_{r(r'), r} (\overline U_{r',g^{(j_k)}_{r-1}(N_k)+1}\cdots  \overline U_{r',g^{(j_k)}_{r}(N_k)}).
$$ 
By construction, one has $\bigcup_{\overline U\in \mathrm{Cov}(U)}B_{\overline U}= B_U$ and by the property of $\boldsymbol{q}^{(j_k)}(N_k)$ to converge to $\boldsymbol{q}$, one has $\bar g_{r'}^{(j_k)}(N_k)=o(N_k)$. This implies that for $k$ large enough,  for each $U\in {\mathcal{U}}^{D,j_k,s}_{N_k,\epsilon_k}$ and $\overline U\in \mathrm{Cov}(U)$ the sides lengths of $Q_{\overline U}$ and $Q_{U}$ are comparable, and more specifically they belong to $[e^{-N_k(1+\epsilon)},e^{-N_k(1-\epsilon)}]$.  Let 
\begin{align*}
\overline{\mathcal{U}}_1^{\widetilde D}(k)&=\{\overline U: \overline{U}\in \mathrm{Cov}(U),\, U\in \mathcal{U}^{D,j_k,s}_{N_k,\epsilon_k},\, B_{\overline U}\cap \Sigma_\omega\neq\emptyset \}\\
&\subset \overline{\mathcal{U}}_2^{\widetilde D}(k)=\{\overline U\in  \prod_{r'=1}^{s'} (\mathcal I^{\widetilde D}_{r'})^{g_{\widetilde r(r')}^{(j_k)}(N_k)-g_{\widetilde r(r'-1)}^{(j_k)}(N_k)}: \, B_{\overline U}\cap \Sigma_\omega\neq\emptyset\}.
\end{align*}
One has $\#{\mathcal{U}}^{D,j_k,s}_{N_k,\epsilon_k}\le \#\overline{\mathcal{U}}_1^{\widetilde D}(k)\le \#\overline{\mathcal{U}}_2^{\widetilde D}(k)$, and $\mathbb{E}(\#\overline{\mathcal{U}}_2^{\widetilde D}(k))$ can be estimated by using the same approach as that used for $\mathbb{E} ( \#{\mathcal{U}}^{D,j,s}_{N,\epsilon})$ in the previous Section~\ref{sec1.2.1}, but working with the elements of $\Gamma_{\widetilde D}$. Indeed, the important point is that the sides lengths of the rectangles $Q_{\overline U}$  belong to $[e^{-N_k(1+\epsilon)},e^{-N_k(1-\epsilon)}]$ in order to get an estimate of the form $\mathbb{E}(\#\overline{\mathcal{U}}_2^{\widetilde D}(k))\le e^{O(N_k \epsilon)} e^{N_k\sum_{r'=1}^{s'}\delta_{r'}(\theta,\gamma)}$ for all $(\theta,\gamma)\in \Gamma_{\widetilde D}$. This yields 
$
\widetilde\Delta\le \overline\Delta(\widetilde D)+O(\epsilon)$ for all $\epsilon>0$, hence the desired conclusion.

 \section{Proof of Theorem~\ref{main theorem}$(1)(i)$ (lower bound for $\underline \dim_B K_\omega$)} 
 
 \subsection{Estimating from below at a given scale, the minimal number of cubes which essentially support an inhomogeneous Mandelbrot measure}
 We fix an integer $s\ge 1$ as well as $D=(D_1,\ldots , D_s)\in \mathscr D^s$ such that  $\{1,\ldots,d\}=D_1\supset \cdots\supset D_s\neq\emptyset$ and the $D_r$ are pairwise distinct. Also, we set $D_{s+1}=\emptyset$ and for  $1\le r\le s$, $A_r=D_{r}\setminus D_{r+1}$.
 
 For each $1\le r\le s$, let $W_r= (W_{r,i})_{i\in\mathcal I}$ be a random non-negative vector such that $\mathbb{E}(\sum_{i\in\mathcal I}W_{r,i})=1$, and $\{W_{r,i}>0\}=\{c_i=1\}$ for all $i\in\mathcal I$.  
 
 For all $1\le r\le s$ and  $\beta\in\mathbb{R}_+$, set 
\begin{align}
\nonumber q_r&=\Pi^D_r(\mathbb{E}(W_r))\\
 \label{TWr}T_{W_r}(\beta)&=-\log \mathbb{E}(\sum_{i\in\mathcal I}\mathbf{1}_{\{W_{r,i}>0\}}W_{r,i}^\beta)\\
 \nonumber \tau^{D}_{q_r}(\beta)&=-\log \mathbb{E}(\sum_{i\in\mathcal I^D_r} q_{r,i}^\beta).
\end{align} 
Then, define
\begin{equation}\label{H(W)}
 H(W_r)=T_{W_r}'(1^-)=-\mathbb{E}\sum_{i\in\mathcal I}W_{r,i}\log(W_{r,i}).
\end{equation}

For $N\in\mathbb{N}^+$, let $g_1(N)<\cdots< g_s(N)$ be integers such that $\frac{g_s(N)}{N}$ is bounded and $\liminf_{N\to\infty}\frac{g_r(N)-g_{r-1}(N)}{N}>0$ for all $1\le r\le s$. Also, suppose that  for each $w\in \bigcup_{n=g_{r-1}(N)}^{g_r(N)-1}\mathcal{I}^{n}$ we are given a copy $W^{(N)}(w)$ of $W_r$ such that $(\mathbf{1}_{\{W^{(N)}_i(w)>0\}})_{i\in\mathcal I}=c(w)$, and such that the vectors $(W^{(N)}(w),c(w))$, $w\in \bigcup_{n=0}^{g_r(N)-1}\mathcal{I}^{n}$, are independent. 
 
 Then, for $\beta \ge 0$, $1\le r\le s$ and $N\in\mathbb{N}^+$, set 
\begin{align*}
S_{r,N}(\beta)&=\sum_{r'=1}^r (g_{r'}(N)-g_{r'-1}(N))T_{W_r}(\beta)+\sum_{r'=r+1}^{s} (g_{r'}(N)-g_{r'-1}(N))\tau^{D}_{q_r}(\beta)
\end{align*}
and 
\begin{align}
\label{dN}d_{N}=d_N\big ((W_r)_{r=1}^s\big)&=N^{-1}\min_{1\le r\le s}S'_{r,N}(1)\\
\nonumber&=N^{-1}\min_{1\le r\le s}\sum_{r'=1}^r (g_{r'}(N)-g_{r'-1}(N)) H({W_r})\\
&\quad\quad\quad\quad\quad\quad\quad\quad\quad\quad+\sum_{r'=r+1}^{s} (g_{r'}(N)-g_{r'-1}(N))h({q_r}).
\end{align}

For $1\le r\le s$, denote by $\nu_{g_r(N)}$ the random measure on $\Sigma$ obtained by distributing uniformly, on each  on the cylinder $[w]$ of the $g_r(N)$-th generation, the mass $\prod_{k=1}^{g_r(N)} W^{(N)}_k(w_{|k-1})$. 

Also,  set
 \begin{align}
 \label{ZrN} Z_{r,N}&=\|\nu_{g_r(N)}\|=\sum_{w\in\mathcal{I}^{g_r(N)}} \prod_{k=1}^{g_r(N)} W^{(N)}_{w_k}(w_{|k-1})\\
 \label{hrN}h(r,N)&=\sum_{r'=1}^r (g_r(N)-g_{r-1}(N))H(W_r)\\
\label{prN}p_{r,N}(q_1,\ldots,q_r)&=\sum_{r'=1}^r (g_{r'}(N)- g_{r'-1}(N))\Pi^D_{r}q_{r'}.
 \end{align}

The aim of this section is to establish the following proposition.

\begin{proposition}\label{estimnumberofballs} Suppose that for some $\epsilon>0$ one has 
\begin{enumerate}
\item[$(i)$] $h(r,N)\ge N\epsilon$ for all $1\le r\le s$ and $N$ large enough; 

\item [$(ii)$]  $T_{W_r}(1+\epsilon)>-\infty$ for all $1\le r\le s$; 

\item [$(iii)$] $T_{W_r}(-\epsilon)>-\infty$ for all $1\le r\le s$ such that $H(W_r)>0$.
\end{enumerate}
Suppose also that there exists $\theta>0$ such that  for $N$ large enough, for all $1\le r\le s$ and $k\in A_r$ one has $N(1-\theta)\le  \chi_k(p_{r,N}(q_1,\ldots,q_r))\le N(1+\theta)$. 

Let $\theta_s$, $C$ and $C_1$ be respectively as in Lemmas~\ref{estimmass}, \ref{lem-2.3} and~\ref{lem-2.4} below.

With probability 1, for all $\eta>0$ small enough, for $N$ large enough, there is a subset $E_N$ of $\Sigma_\omega$ such that $\nu_{g_s(N)}(E_N)\ge e^{-3N\theta_s\eta}$ and $\pi(E)$ meets at least  $e^{N(d_N-3\theta_s(1+C^{-1})\eta)}$ rectangles $Q$ ($=Q_U$ with $U=(U_1,\ldots,U_s)\in  \prod_{r=1}^s (\mathcal{I}^D_{r}(N))^{g_r(N)-g_{r-1}(N)}$)  whose sides lengths have logarithms belonging to the interval $[-N(1+\theta+3\theta_sC_1^{-1}\eta),-N(1-(\theta+3\theta_sC_1^{-1}\eta))]$, and meets at most $N^{1+\eta} e^{N(d_N+3\theta_sC^{-1}\eta)}$ such rectangles.
\end{proposition}
Note that under assumption $(i)$ of the proposition one has $d_N\ge \epsilon$ for $N$ large enough.

We will need three lemmas. 
\begin{lemma}\label{estimmass}Suppose that for some $\epsilon>0$ one has $h(r,N)\ge N\epsilon$ for all $1\le r\le s$ and $N$ large enough, $T_{W_r}(1+\epsilon)>-\infty$ for all $1\le r\le s$, as well as $T_{W_r}(-\epsilon)>-\infty$ for all $1\le r\le s$ such that $H(W_r)>0$. 

For all $1\le r\le s$, there are constants $\theta_r$ and  $\tilde \theta_r$ such for all $\eta>0$ small enough, for $N$ large enough, setting 
$$
\mathscr W_r(N)=\Big \{w\in \mathcal{I}^{g_r(N)}:\, [w]\cap\Sigma_\omega\neq\emptyset,\,  \prod_{k=1}^{g_r(N)} W^{(N)}_{w_k}(w_{|k-1})\ge  e^{-h(r,N)-N\theta_r\eta} \Big \}, 
$$
one has 
 $$
\mathbb{P}\Big (\#\mathscr W_r(N)\ge e^{h(r,N)-N\theta_r\eta}\Big |\Sigma_{\omega}\neq\emptyset\Big )\ge 1- e^{-N\tilde\theta_r \eta}.
 $$
In particular, for $\eta>0$ small enough, with probability 1, conditional on $ \Sigma_\omega\neq\emptyset$, for $N$ large enough, one has $Z_{r,N} \ge e^{- 2N\theta_r\eta}$. 
\end{lemma}

For $N\in\mathbb{N}^+$, let 
$$
\mathcal F^D_N(g)=\Big \{B_U: \, U=(U_1,\ldots, U_s)\in \prod_{r=1}^s (\mathcal{I}^D_{r}(N))^{g_r(N)-g_{r-1}(N)}\Big \}.
$$
It is a partition of $\Sigma=\mathcal{I}^{\mathbb{N}^+}$. 

The estimates used to control some partition functions associated to inhomogeneous Mandelbrot measures in \cite{BB25} (specifically \cite[Propositions 4.2 and 4.3]{BB25}) make it possible, under suitable moments assumptions,  to control the expectation of the partition function $\sum_{B\in \mathcal F^D_N(g)} \nu_{g_s(N)}(B)^\beta$ around $\beta=1$. 

\begin{lemma}\label{lem-2.3}$\ $

\begin{enumerate}
\item Let $N\in\mathbb{N}^+$.
\begin{itemize}
\item[$(i)$] For all $\beta\in(1,2]$ such that $T_{W_r}(\beta)>-\infty$ for all $1\le r\le s$, one has 
\begin{align*}
\mathbb{E}\Big (\sum_{B\in \mathcal F^{D}_N(g)}\nu_{g_s(N)} (B)^\beta\Big )\leq M_{\beta}\sum_{r=1}^{s}  e^{-S_{r,N}(\beta)},
\end{align*}
where $M_\beta$ depends only on $\beta$ and the probability distribution of $(W_r)_{r=1}^s$, and it is bounded independently on $\beta$ on any small enough neighborhood of $1$.  

\item[$(ii)$] For all $\beta\in (0,1]$,  one has 
\begin{align*}
\mathbb{E}\Big (\sum_{B\in \mathcal F_N^{D}(g)}\nu_{g_s(N)} (B)^\beta\Big )\leq \min_{1\le r\le s}e^{-S_{r,N}(\beta)}.
\end{align*}
\end{itemize}

\item Suppose that for $\beta$ in a neighborhood of $1^+$ one has $T_{W_r}(\beta)>-\infty$ for all $1\le r\le s$. There are constants $C,C'>0$ depending only on the probability distribution of $(W_r)_{r=1}^s$ such that for all $\gamma>0$ small enough, for all $N\ge 1$, 
$$
\mathbb{E}\Big (\sum_{B\in \mathcal F^{D}_N(g)}\nu_{g_s(N)}(B)\mathbf{1}_{\Big|\frac{\log\nu_{g_s(N)}(B)}{-N}-d_N\Big |>\gamma}\Big)\le C'e^{-C\gamma N}.
$$
\end{enumerate}
\end{lemma}

\begin{lemma}\label{lem-2.4} If $N\in\mathbb{N}^+$ and $U=(U_1,\ldots,U_s)\in  \prod_{r=1}^s (\mathcal{I}^D_{r}(N))^{g_r(N)-g_{r-1}(N)}$, for $1\le r\le s$ define 
$$
p_r(U)=\Big(\sum_{r'=1}^r\#\left\{1\le n\le g_{r'}(N)- g_{r'-1}(N):\, \Pi^D_r((U_{r'})_n)=i\right \}\Big )_{i\in\mathcal I^D_r}.
$$
Recall the definition~\eqref{prN} of $p_{r,N}(q_1,\ldots,q_r))$. There exists $C_1>0$ depending on $(q_1,\ldots,q_s)$ and $(f_i)_{i\in\mathcal I}$ only such that, for all $\gamma_1>0$ small enough, for all $N\ge 1$, 
$$
\mathbb{E}\Big (\sum_{B_U\in \mathcal F^{D}_N(g)}\nu_{g_s(N)}(B_U)\mathbf{1}_{\{|\chi_k(p_r(U))-\chi_k(p_{r,N}(q_1,\ldots,q_r))|> N\gamma_1\}}\Big)\le 2 e^{-C_1\gamma_1 N}.
$$
\end{lemma}

\begin{proof}[Proof of Lemma~\ref{estimmass}] For each $1\le r\le s$, denote by $(Y_{r,n})_{n\in\mathbb{N^+}}$ the Mandelbrot martingale obtained by considering a family $(W_r(w))_{w\in \mathcal I^*}$ of independent copies of $W_r$, that is 
$$
Y_{r,n}=\sum_{w\in\mathcal{I}^{n}} \prod_{k=1}^{n} W_{r,w_k}(w_{|k-1})
$$

\noindent
\textbf{First step: }Suppose that $H(W_r)>0$. By \cite{KP76,DL83} the martingale $(Y_{r,n})_{n\in\mathbb{N^+}}$ converges almost surely to a  limit $Y_r$ such that $\mathbb{P}(\{Y_r>0\}\Delta \{\Sigma_\omega\neq\emptyset\})=0$.  Moreover, due to the assumption $T_{W_r}(-\epsilon)>-\infty$, by \cite[Theorem 2.4]{liu01} there exists $a>0$ such that 
$\mathbb{E}(Y_r^{-a}|\Sigma_\omega\neq\emptyset)<\infty$. Consequently, for each such $a>0$ one has  $\sup_{n\in\mathbb{N}^+}\mathbb{E}(Y_{r,n}^{-a}|\Sigma_\omega\neq\emptyset)\le \mathbb{E}(Y_r^{-a}|\Sigma_\omega\neq\emptyset)$. In particular, $\mathbb{P}(Y_{r,n}\le e^{-n\eta}|\Sigma_\omega\neq\emptyset)\le e^{ -n\eta a} \mathbb{E}(Y_r^{-a}|\Sigma_\omega\neq\emptyset)$ for all $n\in\mathbb{N}^+$.

In addition, if $\nu_{r,n}$ is the random measure which assigns uniformly  to  each cylinder $[w]$ ($w\in\mathcal I^n$) the mass $\prod_{k=1}^{n} W_{r,w_k}(w_{|k-1})$, then for all $\eta_1>0$, $\gamma>0$ and $n\ge 1$,
\begin{align*}
m_{r,n}(\eta_1):&=\nu_{r,n}\Big (t\in\Sigma: \, \nu_{r,n}([t_{|n}])< e^{-n (H(W_r)+\eta_1)} \Big \}\Big )\\
&\quad\quad+\nu_{r,n}\Big (t\in\Sigma: \, \nu_{r,n}([t_{|n}])> e^{-n (H(W_r)-\eta_1)} \Big \}\Big )\\
&\le \sum_{w\in\mathcal I^n} \nu_{r,n}([w])^{1-\gamma} e^{-n \gamma(H(W_r)+\eta_1)}+\nu_{r,n}([w])^{1+\gamma}e^{n \gamma(H(W_r)-\eta_1)}. 
\end{align*}
Taking the expectation yields 
$$
\mathbb{E}(m_{r,n}(\eta_1))\le e^{n(-T_{W_r}(1-\gamma)-\gamma(H(W_r)+\eta_1))}+e^{n(-T_{W_r}(1+\gamma)+\gamma(H(W_r)+\eta_1))}.
$$
So  for $\gamma$ small enough, $\mathbb{E}(m_{r,n}(\eta_1))\le 2e^{-n\gamma\eta_1/2}$, uniformly in $\eta_1$ and $n$. We fix such a $\gamma=\gamma_r$ and get  $\mathbb{P}(m_{r,n}(\eta_1)\ge e^{-n\gamma_r\eta_1/4})\le 2e^{-n\gamma_r\eta_1/4}$. Consequently,  for all $\eta_1>0$ and $n\ge 1$, $\mathbb{P}(m_{r,n}(\eta_1)\ge e^{-n\gamma_r\eta_1/4}|\Sigma_\omega\neq\emptyset)\le 2e^{-n\gamma_r\eta_1/4}/\mathbb{P}(\Sigma_\omega\neq\emptyset)$. 

Moreover, 
\begin{align*}
Y_{r,n}=\|\nu_{r,n}\|&=m_{r,n}(\eta_1)+\nu_{r,n}\Big (\Big \{t\in\Sigma: \, e^{-n (H(W_r)+\eta_1)}\le \nu_{r,n}([t_{|n}]) \le  e^{-n (H(W_r)-\eta_1)}\Big \}\Big )\\
&\le m_{r,n}(\eta_1)+ e^{-n (H(W_r)-\eta_1)} \cdot \#\Big \{w\in\Sigma_n: \, \prod_{k=1}^{n} W_{r,w_k}(w_{|k-1})\ge  e^{-n (H(W_r)+\eta_1)}\Big\}
\end{align*}

If we choose $\eta_1$ so that $\gamma_r\eta_1/4>2\eta$, then for all $n\ge \log(2)/\eta$, with a conditional probability given $\{\Sigma_\omega\neq\emptyset\}$ larger than $1- e^{ -n\eta a} \mathbb{E}(Y_r^{-a}|\Sigma_\omega\neq\emptyset)-2e^{-2n\eta}/\mathbb{P}(\Sigma_\omega\neq\emptyset)$, one has 
\begin{align*}
\#\Big \{w\in\Sigma_n: \, \prod_{k=1}^{n} W_{r,w_k}(w_{|k-1})\ge  e^{-n (H(W_r)+\eta_1)}\Big\}&\ge (e^{-n\eta}-e^{-2n\eta})e^{n (H(W_r)-\eta_1)} \\
&\ge e^{n (H(W_r)-\eta_1-2\eta)}.
\end{align*}
To summarize, there are constants $\rho_{r}$ and  $\tilde\rho_{r}$  depending on the probability distribution of $W_r$ such that for all $\eta>0$ and $n\ge 1$, 
$$
\mathbb{P}\Big (\#\Big \{w\in\Sigma_n: \, \prod_{k=1}^{n} W_{r,w_k}(w_{|k-1})\ge  e^{-n (H(W_r)+\rho_r\eta)}\Big\}
\ge e^{n (H(W_r)-\rho_r\eta)}\Big|\Sigma_\omega\neq\emptyset \Big)\ge 1- e^{-n \tilde\rho_r \eta}.
$$
\smallskip

\noindent
\textbf{Step 2:} Suppose that $H(W_r)\le 0$.  At first, note  that the assumption implies that $T_{W_r}$ is strictly concave over its domain. Also, since $T_{W_r}(0)=-\log\mathbb{E}(\#\mathcal I_\omega)<0$, there is a unique $\beta^*\in (0,1]$ such that $T_{W_r}^*(T_{W_r}'(\beta^* ))=0$, with $H(W_r)=T'_{W_r}(\beta^*)$ if and only if $\beta=1$, that is $H(W_r)=0$.  It also follows that  the mapping $H\mapsto T_{W_r}^*(H)=\inf\{\beta H-T_{W_r}(\beta):\, \beta\in \mathbb{R}\}$ is increasing over $[T_{W_r}'(1+\epsilon),T_{W_r}'(\beta^* )]$, and vanishes at $T_{W_r}'(\beta^* )$. 

For each $u\in \mathcal I^*$ such that $[u]\cap\Sigma_\omega\neq\emptyset$, define $V_u=  \sum_{k=1}^{|u|} \log (W_{r,u_k}(u_{|k-1}))$. Conditional on $\Sigma_\omega\neq\emptyset$, the family $(V_u)_{\substack{u\in \mathcal I^*\\ [u]\cap\Sigma_\omega\neq\emptyset}}$ defines a branching random walk. Denoting by $\psi$ the log-Laplace transform of its reproduction law,  one has $\psi=-T_{W_r}$. According to the result on upper deviations of branching random walk obtained in \cite[Proposition 1.1]{Luo25}, for all $H<T'_{W_r}(\beta^*)$, one has 
\begin{align}\label{LDP}
\lim_{n\to\infty}\frac{1}{n}\log\mathbb{P}\Big (\min_{\substack{u\in\mathcal I^n\\ [u]\cap\Sigma_\omega\neq\emptyset}} \frac{\log (\prod_{k=1}^{n} W_{r,u_k}(u_{|k-1}))}{-n}\le H\Big|\Sigma_\omega\neq\emptyset \Big)=T_{W_r}^*(H).
\end{align}

For all $\eta>0$ one has $H(W_r)-\eta<T_{W_r}'(\beta^* )$ and if, moreover,  $\eta$ is small enough, $H(W_r)-\eta=T_{W_r}'(\beta)$ for some $\beta\in (1,1+\epsilon)$. Specifically, there is a constant $C_r$ depending on $T_{W_r}$ and $\epsilon$ only such that this is the case for $\eta\in(0,C_r\epsilon)$.  Consequently, we deduce from \eqref{LDP} that if $\eta\in (0,C_r\epsilon/2)$, for $H=H(W_r)-\eta$, due to the fact that $T_{W_r}^*(H)>T_{W_r}^*(H-\eta)$, one has 
\begin{align}
\lim_{n\to\infty}\frac{1}{n}\log\mathbb{P}\Big (H-\eta<\min_{\substack{u\in\mathcal I^n\\ [u]\cap\Sigma_\omega\neq\emptyset}} \frac{\log (\prod_{k=1}^{n} W_{r,u_k}(u_{|k-1}))}{-n}\le H\Big|\Sigma_\omega\neq\emptyset \Big)=T_{W_r}^*(H).
\end{align}
Moreover, $T_{W_r}^*(H)<T_{W_r}^*(T_{W_r}'(\beta^* ))=0$. Finally, for $\eta\in (0,C_r\epsilon/2)$, for $n$ large enough, one has 
\begin{align*}
\mathbb{P}\Big (\exists u\in\mathcal I^n:\,  [u]\cap\Sigma_\omega\neq\emptyset, \,  \prod_{k=1}^{n} W_{r,u_k}(u_{|k-1})\ge e^{-n (H(W_r)-\eta)}\Big|\Sigma_\omega\neq\emptyset \Big)&\ge e^{n(T_{W_r}^*(H(W_r)-\eta)-\eta)}\\
&\ge e^{n(H(W_r)-2\eta)},
\end{align*}
where for the last inequality we used the concavity of $T_{W_r}^*$, the fact that $T_{W_r}^*(H(W_r))=H(W_r)$, and $(T_{W_r}^*)'(H(W_r))=(T_{W_r}^*)'(T_{W_r}'(1))=1$; thus one also has
\begin{align*}
\mathbb{P}\Big (\exists u\in\mathcal I^n:\,  [u]\cap\Sigma_\omega\neq\emptyset, \,  \prod_{k=1}^{n} W_{r,u_k}(u_{|k-1})\ge e^{-n (H(W_r)+\eta)}\Big|\Sigma_\omega\neq\emptyset \Big)\ge e^{n(H(W_r)-2\eta)}.
\end{align*}
\smallskip

\noindent
\textbf{Step 3} We prove the claim of the lemma by induction. The case $r=1$ follows from Step 1 when $r=1$ and $n=g_1(N)$. Now suppose that $1\le r\le s-1$ and the result holds for $r$. 

\noindent
\textbf{Case 1:} Suppose that $H(W_{r+1})>0$. Recall that given $M$ independent Bernoulli variables $X_1,\ldots,X_M$ of parameter $p\in (0,1)$, one has $\mathbb{P}(X_1+\cdots +X_M\le pM-t)\le e^{-t^2/2Mp}$ for all $t\ge 0$.  Hence $\mathbb{P}(X_1+\cdots +X_M\le pM/2)\le e^{-Mp/8}$. 

Recall also the end of Step 1 where $(\rho_{r+1},\widetilde\rho_{r+1})$ is defined.

Conditional on $\Big\{\#\mathscr W_r(N)\ge e^{h(r,N)-N\theta_r\eta)}\Big\}\cap\{\Sigma_\omega\neq\emptyset\}$, for each $w\in \mathscr W_r(N)$, denote by $\mathscr U_N(w)=\Big \{u\in \mathcal{I}^{g_{r+1}(N)-g_r(N)}: \, [u]\cap\Sigma^{(w)}_\omega\neq\emptyset,\,  \prod_{k=1}^{g_{r+1}(N)-g_r(N)} W^{(N)}_{u_k}(w\cdot u_{|k-1})\ge  e^{-(g_{r+1}(N)-g_r(N)) (H(W_{r+1})+ \rho_{r+1}\eta)}\Big\}$. The random variables 
$$
X(w)=\mathbf{1}_{\{\#\mathscr U_N(w)\ge e^{-(g_{r+1}(N)-g_r(N))  (H(W_{r+1})+\rho_{r+1}\eta)}\}}, \quad w\in \mathscr W_r(N),
$$ are i.i.d Bernoulli variables of parameter, independent of $w$, 
$$
p_r(N)=\mathbb{P}(\{\#\mathscr U_N(w)\ge e^{(g_{r+1}(N)-g_r(N)) (H(W_{r+1})-\rho_{r+1}\eta)}\}|\Sigma^{(w)}_\omega\neq\emptyset).
$$ 
Hence, setting 
$$
M_r(N)=\# \mathscr W_r(N),
$$ 
one has 
\begin{align*}
&\widetilde p_r(N)\\&:=\mathbb{P}\Big (\# \{w\in \mathscr W_r(N): \, X(w)=1\}\le \frac{1}{2} M_r(N)p_r(N)|\{M_r(N)\ge e^{h(r,N)-N\theta_r\eta}\}\cap\{\Sigma_\omega\neq\emptyset\}\Big)\\
&\le e^{-M_r(N)p_r(N)/8}.
\end{align*}
By step 1, one has $p_r(N)\ge 1- e^{ - (g_{r+1}(N)-g_r(N))\tilde\rho_{r+1} \eta}$. Consequently, for $N$ large enough, the condition $M_r(N)\ge e^{h(r,N)-N\theta_r\eta}$ implies that  
$$
\frac{1}{2}M_r(N)p_r(N)\ge \frac{1}{2}e^{h(r,N)-N\theta_r\eta}(1- e^{ - (g_{r+1}(N)-g_r(N))\tilde\rho_{r+1} \eta})\ge e^{h(r,N)-2N\theta_r\eta}
$$
and $\widetilde p_r(N)\le \exp (-e^{h(r,N)-2N\theta_r\eta}/4)$. This yields
\begin{align*}
&\mathbb{P}\Big (\# \{w\in \mathscr W_r(N): \, X(w)=1\}\ge e^{h(r,N)-2N\theta_r\eta}|\{\Sigma_\omega\neq\emptyset\}\Big )\\
&\ge (1-\widetilde p_r(N))\mathbb{P}( M_r(N)\ge e^{h(r,N)-N\theta_r\eta}|\Sigma_\omega\neq\emptyset)\\
&\ge (1-\widetilde p_r(N)) (1-e^{-N\widetilde\theta_r\eta})\quad (\text{by the induction assumption})\\
&\ge 1-\exp(-e^{h(r,N)-2N\theta_r\eta)}/4)-e^{-N\widetilde\theta_r\eta}\ge 1-e^{-N\widetilde\theta_r\eta/2}
\end{align*}
for $\eta$ small enough. Set $\widetilde\theta_{r+1}= \widetilde\theta_{r}/2$. For each $w\in  \mathscr W_r(N)$ such that $X(w)=1$ and $u\in \mathscr U_N(w)$, setting $w'=w\cdot u$, one has $[w']\cap\Sigma_\omega\neq\emptyset$ and 
\begin{align*}
Q(w'):=\prod_{k=1}^{g_{r+1}(N)} W^{(N)}_{w'_k}(w'_{|k-1})&=\prod_{k=1}^{g_{r}(N)} W^{(N)}_{w_k}(w_{|k-1})\cdot \prod_{k=1}^{g_{r+1}(N)-g_r(N)} W^{(N)}_{u_k}(w\cdot u_{|k-1})\\
&\ge e^{-h(r,N)-N\theta_r\eta}\cdot e^{-(g_{r+1}(N)-g_r(N)) (H(W_{r+1})+ \rho_{r+1}\eta)}\\&=e^{-h(r+1,N)}\cdot e^{-N\theta_r\eta}\cdot e^{-(g_{r+1}(N)-g_r(N))  \rho_{r+1}\eta)}\\&\ge 
e^{-h(r+1,N)}e^{-N\theta_{r+1}\eta},
\end{align*}
where $\theta_{r+1}=\theta_r+ \sup_{N\ge 1}\frac{g_{r+1}(N)-g(N)}{N}\rho_{r+1}$. 

Taking into account the definition of $X(w)$ and the fact that by definition of $h(r+1,N)$ and $\theta_{r+1}$ one has $e^{h(r,N)-N\theta_r\eta}\cdot e^{(g_{r+1}(N)-g_r(N)) (H(W_{r+1})-\rho_{r+1}\eta)}\ge e^{h(r+1,N)-N\theta_{r+1}\eta}$, conditional on $\Sigma_\omega\neq\emptyset$, one has \begin{align*}
& \left\{\# \{w\in \mathscr W_r(N): \, X(w)=1\}\ge e^{h(r,N)-2N\theta_r\eta}\right\}\\
&\subset\left\{\#\Big \{w'\in \mathcal{I}^{g_{r+1}(N)}:\, [w']\cap\Sigma_\omega\neq\emptyset,\, Q(w')\ge e^{-(h(r+1,N)+N\theta_{r+1}\eta)}\Big\}\ge e^{h(r+1,N)-N\theta_{r+1}\eta}\right\}\\
&=\{\# \mathscr W_{r+1}(N)\ge e^{h(r+1,N)-N\theta_{r+1}\eta}\}.
\end{align*}
Finally, we precisely get 
$$
\mathbb{P}(\# \mathscr W_{r+1}(N)\ge e^{h(r+1,N)-N\theta_{r+1}\eta}| \Sigma_\omega\neq\emptyset)\ge 1-e^{-N\widetilde\theta_{r+1}}.
$$ 

\smallskip

\noindent
\textbf{Case 2:} Suppose that $H(W_{r+1})\le 0$. 

Conditional on $\Big\{\#\mathscr W_r(N)\ge e^{h(r,N)-N\theta_r\eta)}\Big\}$ and $\{\Sigma_\omega\neq\emptyset\}$, for each $w\in \mathscr W_r(N)$, denote by $\mathscr U'_N(w)=\Big \{u\in \mathcal{I}^{g_{r+1}(N)-g_r(N)}: \, [u]\cap\Sigma^{(w)}_\omega\neq\emptyset,\,  \prod_{k=1}^{g_{r+1}(N)-g_r(N)} W^{(N)}_{u_k}(w\cdot u_{|k-1})\ge  e^{-(g_{r+1}(N)-g_r(N)) (H(W_{r+1})-\eta)}\Big\}$. The random variables 
$$
X'(w)=\mathbf{1}_{\{\mathscr U'_N(w)\neq\emptyset \}},
$$ $w\in \mathscr W_r(N)$, are i.i.d Bernoulli variables of parameter, independent of $w$, 
$$
p'_r(N)=\mathbb{P}(\{\mathscr U'_N(w)\neq\emptyset\}|\Sigma^{(w)}_\omega\neq\emptyset).
$$ 
Hence, setting $M_r(N)=\# \mathscr W_r(N)$, 
\begin{align*}
&\widetilde {p'_r}(N)\\:=&\mathbb{P}\Big (\# \{w\in \mathscr W_r(N): \, X'(w)=1\}\le \frac{1}{2} M_r(N)p'_r(N)|\{M_r(N)\ge e^{h(r,N)-N\theta_r\eta}\}\cap\{\Sigma_\omega\neq\emptyset\}\Big)\\
&\le e^{-M_r(N)p'_r(N)/8}.
\end{align*}
By step 2, one has $p'_r(N)\ge e^{(g_{r+1}(N)-g_r(N))(H(W_{r+1})-2\eta)}$. Consequently, for $N$ large enough,
$$
\frac{1}{2}M_r(N)p'_r(N)\ge \frac{1}{2}e^{h(r,N)-N\theta_r\eta}e^{ (g_{r+1}(N)-g_r(N))(H(W_r)-2\eta)}\ge e^{h(r+1,N)-N\theta_{r+1}\eta},
$$
where $\theta_{r+1}=\theta_r+2\sup_{N\ge 1} \frac{g_{r+1}(N)-g_r(N)}{N}$. This implies that 
\begin{align*}
&\mathbb{P}\Big (\# \{w\in \mathscr W_r(N): \, X'(w)=1\}\ge e^{h(r+1,N)-N\theta'_{r+1}\eta}|\{\Sigma_\omega\neq\emptyset\}\Big )\\
&\ge (1-\widetilde {p'_r}(N))\mathbb{P}( M_r(N)\ge e^{h(r,N)-N\theta_r\eta}|\Sigma_\omega\neq\emptyset)\\
&\ge (1-\widetilde {p'_r}(N)) (1-e^{-N\widetilde\theta_r\eta})\\
&\ge 1-\exp(- e^{h(r+1,N)-N\theta_{r+1}\eta)}/4)-e^{-N\widetilde\theta_r\eta}\ge 1-e^{-N\widetilde\theta_r\eta/2}
\end{align*}
for $\eta$ small enough. Set $\widetilde\theta_{r+1}= \widetilde\theta_{r}/2$. For each $w\in  \mathscr W_r(N)$ such that $X(w)=1$ and $u\in  \mathcal{I}^{g_{r+1}(N)-g_r(N)}$ such that $[u]\cap\Sigma^{(w)}_\omega\neq\emptyset$ and  $\prod_{k=1}^{g_{r+1}(N)-g_r(N)} W^{(N)}_{u_k}(w\cdot u_{|k-1})\ge  e^{-(g_{r+1}(N)-g_r(N)) (H(W_r)-\eta)}$,  setting $w'=w\cdot u$ one has $[w']\cap\Sigma_\omega\neq\emptyset$ and this time 
\begin{align*}
Q(w'):=\prod_{k=1}^{g_{r+1}(N)} W^{(N)}_{w'_k}(w'_{|k-1})&=\prod_{k=1}^{g_{r}(N)} W^{(N)}_{w_k}(w_{|k-1})\cdot \prod_{k=1}^{g_{r+1}(N)-g_r(N)} W^{(N)}_{u_k}(w\cdot u_{|k-1})\\
&\ge e^{-h(r,N)-N\theta_r\eta}\cdot e^{-(g_{r+1}(N)-g_r(N)) (H(W_r)-\eta)}\\&=e^{-h(r+1,N)}\cdot e^{-N\theta_r\eta}\cdot e^{(g_{r+1}(N)-g_r(N)) \eta)}\\&\ge 
e^{-h(r+1,N)-N\theta_{r+1}\eta}.
\end{align*}
It follows that conditional on $\Sigma_\omega\neq\emptyset$, one has \begin{align*}
& \left\{\# \{w\in \mathscr W_r(N): \, X'(w)=1\}\ge e^{h(r+1,N)-N\theta_{r+1}\eta}\right\}\\
&\subset\left\{\#\Big \{w'\in \mathcal{I}^{g_{r+1}(N)}:\, [w']\cap\Sigma_\omega\neq\emptyset,\, Q(w')\ge e^{-(h(r+1,N)+N\theta_{r+1}\eta)}\Big\}\ge e^{h(r+1,N)-N\theta_{r+1}\eta}\right\}\\
&=\{\# \mathscr W_{r+1}(N)\ge e^{h(r+1,N)-N\theta_{r+1}\eta}\}.
\end{align*}
Finally, we precisely get 
$$
\mathbb{P}(\# \mathscr W_{r+1}(N)\ge e^{h(r+1,N)-N\theta_{r+1}\eta}| \Sigma_\omega\neq\emptyset)\ge 1-e^{-N\widetilde\theta_{r+1}}.
$$ 
\end{proof}

\begin{proof}[Proof of Lemma~\ref{lem-2.3}]Parts (1)$(i)$ and (1)$(ii)$ are obtained as~\cite[Propositions 4.2 and 4.3 ]{BB25} (the only difference is that  the random variables $Y^{(g_s(N))}$ involved in these propositions must be replaced by the constant 1, which makes the situation slightly less complicated).   

We now prove part (2). Fix $\gamma>0$. To get part (2), for $\delta\in (0,1)$, for all $N\in\mathbb{N}^+$ and $B\in \mathcal F_N^{D}(g)$, conditional on $\nu_{g_s(N)}(B)>0$, write
$$
\mathbf{1}_{\Big|\frac{\log\nu_{g_s(N)}(B)}{-N}-d_N\Big |>\gamma}\le \nu_{g_s(N)}(B)^{\delta} e^{N\delta(d_N-\gamma)}+ \nu_{g_s(N)}(B)^{-\delta} e^{-N\delta(d_N+\gamma)}.
$$
Taking $\delta$ small enough ensures that $T_{W_r}(1+\delta)>-\infty$ for all $1\le r\le s$, hence applying Parts (1)$(i)$ and (1)$(ii)$ yields 
\begin{align}
\nonumber&\mathbb{E}\Big (\sum_{B\in \mathcal F^{D}_N(g)}\nu_{g_s(N)}(B)\mathbf{1}_{\Big|\frac{\log\nu_{g_s(N)}(B)}{-N}-d_N\Big |>\gamma}\Big )\\
\label{rrrr}&\le M_{1+\delta} e^{N\delta(d_N-\gamma)}\sum_{r=1}^{s}  e^{-S_{r,N}(1+\delta)}+  e^{-N\delta(d_N+\gamma)} \min_{1\le r\le s}e^{-S_{r,N}(1-\delta)}.
\end{align}
Due to the definition of $d_N$, using the Taylor expansion of order 2 at $1$ of each $T_{W_r}$ and $\tau^{D}_{q_r}$ yields that for $\delta$ small enough, both  $\sum_{r=1}^{s}  e^{-S_{r,N}(1+\delta)}\le s M_{1+\delta} e^{-N\delta d_N} e^{cN \delta^2}$ and $\min_{1\le r\le s}e^{-S_{r,N}(1-\delta)}\le e^{N\delta d_N} e^{cN \delta^2}$ hold, where $c$ depends only on the $T_{W_r}$ and the $\tau^{D}_{q_r}$, $1\le r\le s$. Inserting these last estimates in \eqref{rrrr} with $\delta=\gamma^2$ yields the desired conclusion. 
\end{proof}

\begin{proof}[Proof of Lemma~\ref{lem-2.4}] At first, a standard calculation using the branching property associated with the construction of $\nu_{g_s(N)}$ yields, for all $1\le r\le s$, $k\in A_r$ and $\beta\in \mathbb{R}_+^*$:
\begin{equation*}
\mathbb{E}\Big (\sum_{B_U\in \mathcal F^{D}_N(g)}\nu_{g_s(N)}(B_U)e^{\beta\chi_k(p_r(U))}\Big )=\prod_{r'=1}^r\Big (\underbrace{\sum_{i\in \mathcal I^D_{r'}}(\Pi^D_rq_{r'})_i |a_{i,k}|^{-\beta}}_{e^{\psi_{r,k}(\beta)}}\Big )^{g_{r'}(N)- g_{r'-1}(N)}.
\end{equation*}
Moreover, for all $\beta\in\mathbb{R}_+$ and $U\in \mathcal F^{D}_N(g)$, 
\begin{align*}
&\mathbf{1}_{\{|\chi_k(p_r(U))-\chi_k(p_{r,N}(q_1,\ldots,q_r))|> N\gamma_1\}}\\
&\le e^{-\beta(\chi_k(p_{r,N}(q_1,\ldots,q_r))+N\gamma_1)}e^{\beta \chi_k(p_r(U))}+e^{\beta(\chi_k(p_{r,N}(q_1,\ldots,q_r))-N\gamma_1)}e^{-\beta \chi_k(p_r(U))},
\end{align*}
and 
$$
\chi_k(p_{r,N}(q_1,\ldots,q_r))=\sum_{r'=1}^r(g_{r'}(N)- g_{r'-1}(N)) \chi_k(\Pi^D_rq_{r'})=\sum_{r'=1}^r(g_{r'}(N)- g_{r'-1}(N)) \psi_{r,k}'(0).
$$
Putting the previous information together yields, for $\beta>0$, 
\begin{align*}
&\mathbb{E}\Big (\sum_{B_U\in \mathcal F^{D}_N(g)}\nu_{g_s(N)}(B_U)\mathbf{1}_{\{|\chi_k(p_r(U))-\chi_k(p_{r,N}(q_1,\ldots,q_r))|> N\gamma_1\}}\Big)\\
&\le \exp\Big( \sum_{r'=1}^r(g_{r'}(N)- g_{r'-1}(N))(\psi_{r,k}(\beta)-\beta\psi_{r,k}'(0)-\gamma_1)\Big )\\
&\quad +\exp\Big( \sum_{r'=1}^r(g_{r'}(N)- g_{r'-1}(N))(\psi_{r,k}(-\beta)+\beta\psi_{r,k}'(0)-\gamma_1)\Big )\\
& \le 2 e^{-C_1\gamma_1 N}
\end{align*}
for some $C_1>0$ depending on $(q_1,\ldots,q_s)$ and $(f_i)_{i\in\mathcal I}$ only.

Using concentration inequalities similar to those used in the proof of Lemma~\ref{lem-2.3} yields the conclusion.
 \end{proof}

\begin{proof}[Proof of Proposition~\ref{estimnumberofballs}]Take $\eta>0$ small enough so that the conclusions of Lemma~\ref{estimmass} hold, as well as those of Lemmas~\ref{lem-2.3}(2) and~\ref{lem-2.4} with  $\gamma=\frac{3\theta_s}{C}\eta$ and $\gamma_1=\frac{3\theta_s}{C_1}\eta$ respectively. 

Recall that for $U=(U_1,\ldots,U_s)\in  \prod_{r=1}^s (\mathcal{I}^D_{r}(N))^{g_r(N)-g_{r-1}(N)}$, $p_r(U)$ is defined in Lemma~\ref{lem-2.4}. Set 
$$
E_N=\bigcup_{\substack{B_U\in \mathcal F^{D}_N(g): \, \Big|\frac{\log\nu_{g_s(N)}(B_U)}{-N}-d_N\Big |\le \gamma\\ |\chi_k(p_r(U))-\chi_k(p_{r,N}(q_1,\ldots,q_r))|\le N\gamma_1}}B_U
$$
and observe that 
\begin{align*}
&\nu_{g_s(N)}(E_N)\\&=\sum_{B_U\in \mathcal F^{D}_N(g)}\nu_{g_s(N)}(B_U)\mathbf{1}_{\Big\{\displaystyle \Big|\frac{\log\nu_{g_s(N)}(B)}{-N}-d_N\Big |\le \gamma\Big\}}\mathbf{1}_{\{|\chi_k(p_r(U))-\chi_k(p_{r,N}(q_1,\ldots,q_r))|\le  N\gamma_1\}}\\
&\le e^{-N(d_N-\gamma)}\#\left\{B_U\in \mathcal F^{D}_N(g): \, \begin{cases}\Big|\frac{\log\nu_{g_s(N)}(B_U)}{-N}-d_N\Big |\le \gamma\\ |\chi_k(p_r(U))-\chi_k(p_{r,N}(q_1,\ldots,q_r))|\le  N\gamma_1
\end{cases}\right \}
\end{align*}
and 
\begin{align*}
&e^{-N(d_N+\gamma)}\#\left \{B_U\in \mathcal F^{D}_N(g): \, \begin{cases}\Big|\frac{\log\nu_{g_s(N)}(B_U)}{-N}-d_N\Big |\le \gamma\\ |\chi_k(p_r(U))-\chi_k(p_{r,N}(q_1,\ldots,q_r))|\le  N\gamma_1
\end{cases}
\right\}\\
&\le \sum_{B_U\in \mathcal F^{D}_N(g)}\nu_{g_s(N)}(B_U)\mathbf{1}_{\Big|\frac{\log\nu_{g_s(N)}(B_U)}{-N}-d_N\Big |\le \gamma}\mathbf{1}_{\{|\chi_k(p_r(U))-\chi_k(p_{r,N}(q_1,\ldots,q_r))|\le  N\gamma_1\}}\\
&= \nu_{g_s(N)}(E_N)\le\|\nu_{g_s(N)}\|.
\end{align*}
Using the Borel-Cantelli Lemma three times, with the estimates provided by Lemmas~\ref{estimmass}-\ref{lem-2.4}  we get that with probability 1, conditional on $\Sigma_\omega\neq\emptyset$, for $N$ large enough, 
$$
\begin{cases}
\|\nu_{g_s(N)}\|\ge e^{-2N\theta_s\eta}\\
\sum_{B_U\in \mathcal F^{D}_N(g)}\nu_{g_s(N)}(B_U)\mathbf{1}_{\Big|\frac{\log\nu_{g_s(N)}(B_U)}{-N}-d_N\Big |>\gamma}\le e^{-\frac{C}{2}\gamma N}=e^{-4N\theta_s\eta},\\
\sum_{B_U\in \mathcal F^{D}_N(g)}\nu_{g_s(N)}(B_U)\mathbf{1}_{\{|\chi_k(p_r(U))-\chi_k(p_{r,N}(q_1,\ldots,q_r))|> N\gamma_1\}}\le e^{-\frac{C_1}{2}\gamma_1 N}=e^{-4N\theta_s\eta},
\end{cases}
$$
hence for $N$ large enough,
\begin{align*}
\nu_{g_s(N)}(E_N)&=\sum_{B_U\in \mathcal F^{D}_N(g)}\nu_{g_s(N)}(B_U)\mathbf{1}_{\Big|\frac{\log\nu_{g_s(N)}(B_U)}{-N}-d_N\Big |\le \gamma}\mathbf{1}_{\{|\chi_k(p_r(U))-\chi_k(p_{r,N}(q_1,\ldots,q_r))|\le  N\gamma_1\}}\\
&\ge e^{-2N\theta_s\eta}-2e^{-4N\theta_s\eta}
\ge e^{-3N\theta_s\eta}.
\end{align*}

Moreover, since $\mathbb{E}(\|\nu_{g_s(N)}\|)=1$, the Borel-Cantelli lemma again yields that with probability 1, conditional on $\Sigma_\omega\neq\emptyset$, for $N$ large enough
$$
\|\nu_{g_s(N)}\|\le N^{1+\eta}.
$$ 
Since the previous facts hold for all small enough rational $\eta>0$ almost surely, they hold almost surely simultaneously for all $\eta>0$ small enough. The conclusion then comes from the definition of the sets $Q_U$, whose sides length are given by the numbers $e^{-\chi_k(p_r(U))}$, $1\le r\le s$, $k\in A_r$ (so that when $|\chi_k(p_r(U))-\chi_k(p_{r,N}(q_1,\ldots,q_r))|\le  N\gamma_1$ and $N(1-\theta)\le  \chi_k(p_{r,N}(q_1,\ldots,q_r))\le N(1+\theta)$, the logarithms of these lengths  are located as desired in the statement). 
\end{proof}

\subsection{Proof of Theorem~\ref{main theorem}(1)$(i)$ (lower bound for $\underline\dim_B K_\omega$)}\label{LB} Take an element $(D,\boldsymbol{q})$ of $\widetilde{\mathscr C}$ at which $\min_{1\le r\le s} \Delta(D,\boldsymbol{q},r)$ is maximal and denote this value by $\delta$. For any $N\in\mathbb{N}^+$, set $g_1(N)=\lfloor N\alpha_1(q_1)\rfloor$ and $g_r(N)=g_{r-1}(N)+\lfloor N\alpha_r(q_1,\ldots,q_r)\rfloor$ for $2\le r\le s$. Fix $\epsilon>0$ and define $\boldsymbol{q}(\epsilon)=(q_1(\epsilon),\ldots, q_s(\epsilon))$, with $q_r(\epsilon)=\frac{1}{1+\epsilon}(q_r+\epsilon q_{r,\mathrm{unif}})$, where $q_{r,\mathrm{unif}}=(\frac{1}{\#\mathcal I^D_r})_{i\in \mathcal I^D_r}$. Then, for $w\in\mathcal I^*$ define 
$$
W_r(w)=W_r(\epsilon,w))=(W_{r,i}(\epsilon,w)))_{i\in\mathcal I}, \text{ where } W_{r,i}(\epsilon,w)=\frac{\mathbf{1}_{\{c_i(w)=1\}}}{\mathbb{E}(N^D_{r,\Pi^D_r(i)})}q_{\Pi^D_r(i)}(\epsilon),
$$
and for $1\le r\le s$, $N\in\mathbb{N}^+$ ,  $g_{r-1}(N)+1\le n\le g_r(N)$ and $w\in \mathcal I^w$ set 
$$
W^{(N)}(w)= W_r(\epsilon,w)).
$$
Also, set $W_r=W_r(\boldsymbol{\epsilon})$ and note that the mappings $T_{W_r}$ (recall their definition in \eqref{TWr}) are finite over $\mathbb {R}$ and $\Pi^D_r\mathbb{E}(W_r)= {q}_r(\epsilon)$ (not $q_r$). Thus, assumptions $(ii)$ and $(iii)$ of Proposition~\ref{estimnumberofballs} are fulfilled (pay attention to the fact that the $\epsilon$ involved in this statement is not especially the one we have fixed, but the required conditions are satisfied in particular with that $\epsilon$).  

We denote by $d_N(\epsilon)$, $Z_{r,N}(\epsilon)$ and $h(r,N,\epsilon)$ the quantities $d_N$, $Z_{r,N}$ and $h(r,N)$ associated with $(W_r=W_{r,\epsilon})_{r=1}^s$ as in \eqref{dN}, \eqref{ZrN} and~\eqref{hrN} respectively. 

Since $(D,\boldsymbol{q})\in \widetilde{\mathscr C}$ implies $\sum_{r'=1}^r \alpha_{r'}(q_1,\ldots,q_{r'})\widetilde h^D_{r'}(q_{r'})\ge0$ for all $1\le r\le s$, it follows from the concavity of the entropy that the perturbation introduced to get the $q_r(\epsilon)$ from the $q_r$  implies that for $N$ large enough, one has $h(r,N,\epsilon)\ge N\kappa \epsilon $, where $\kappa$ depends on $\boldsymbol{q}$ and the probability distribution of $c$. Thus, assumptions $(i)$ of Proposition~\ref{estimnumberofballs} is fulfilled as well.

Moreover, by definition of $(g_r(N))_{r=1}^s$, there exists a constant $C_2>0$ such that for all $1\le r\le s$ and $k\in A_r$,  one has  (recall \eqref{prN}) $N^{-1}\chi_k(p_{r,N}(q_1(\epsilon),\ldots,q_r(\epsilon))=\sum_{r'=1}^r \alpha_{r'}(q_1,\ldots,q_{r'}) \chi_k(q_r)+O(\epsilon)$, where $|O(\epsilon)|\le C_2\epsilon$. Also, $\sum_{r'=1}^r \alpha_{r'}(q_1,\ldots,q_{r'}) \chi_k(q_r)=1$ by Remark~\ref{equivform}. 

The previous observations show that the last assumption of Proposition~\ref{estimnumberofballs} is fulfilled with $\theta=C_2\epsilon$. 

Moreover, the fact that $x\ge 0\mapsto x\log x$ is uniformly continuous over $[0,1]$  implies that 
$$
d_N(\epsilon)=\delta+ R(N,\epsilon),
$$
where  $R(\epsilon)=\sup_{N\in\mathbb{N}^+}|R(N,\epsilon)|=o(1)$ as $\epsilon\to 0$.

Finally,  with probability 1, conditional on $\Sigma_\omega\neq\emptyset$, one can find~$\eta$ small enough so that  $K_\omega$ meets at least  $e^{N(d_N(\epsilon)-\epsilon)}$ rectangles  $Q_U$, $U\in \prod_{r=1}^s (\mathcal{I}^D_{r}(N))^{g_r(N)-g_{r-1}(N)}$, whose sides lengths  belong to $\left[e^{-N(1+2C_2\epsilon)},e^{-N(1-2C_2\epsilon)}\right]$. Denote by $\mathscr Q$ the previous collection of rectangles and let $M_N$ be the unique integer such that $2^{-M_N}\le e^{-N(1+2C_2\epsilon)}<2^{-M_N+1}$. For each $Q_U\in \mathscr Q$, choose a dyadic cube $D_U$ of generation $M_N$ which intersects $Q_U\cap K_\omega$. Note that $D_U$ can intersect at most $2^d$ elements of $\mathscr Q$. Consequently, $2^d\#\{D_U:U\in \mathscr Q\}\ge  \# \mathscr Q$. Since $N\ge \frac{M_N-1}{1+2C_2\epsilon}\log(2)$, we obtain 
$$
\#\{D_U:U\in \mathscr Q\}\ge 2^{-(d+1)} 2^{(M_N-1)\frac{d_N(\epsilon)-\epsilon}{1+2C_2\epsilon}}.
$$
This implies that $\underline \dim_B K_\omega\ge \liminf_{N\to\infty} \frac{d_N(\epsilon)-\epsilon}{1+2C_2\epsilon}\ge \frac{\delta}{1+2C_2\epsilon}-\frac{R(\epsilon)+\epsilon}{1+2C_2\epsilon}$. Letting $\epsilon$ tend to $0$ yields $\underline \dim_B K_\omega\ge \delta$. 

\section{Proof of Theorem~\ref{main theorem}(1)$(ii)$}\label{MT(1)(ii)} Let $(D,\boldsymbol{q})=((D_1,\ldots,D_s),(q_1,\ldots,q_s))\in  \widetilde{\mathscr{C}}$ for which $\min_{1\le r\le s} \Delta(D,\boldsymbol{q},r)$ is maximum,  with $q_r\in{P}_{\mathcal I^D_r}$ for all $1\le r\le s$. Let $1\le r_0\le s$ and suppose, by contradiction, that $q_{r_0,i_0}=0$ for some $i_0\in \mathcal I^D_{r_0}$. We are going to prove that $\min_{1\le r\le s} \Delta(D,\boldsymbol{q},r)$ is not maximal. 

\subsection{A perturbation of  \texorpdfstring{$(D, \boldsymbol{q})$}{(D, q)}}\label{qepsion} For $\epsilon\in (0,1)$, let $q_{r_0}(\epsilon)= (1-\epsilon)q_{r_0}+\epsilon (\frac{1}{\#\mathcal  I^D_{r_0}})_{i\in \mathcal  I^D_{r_0}}$. Below we construct a new element of $\widetilde{\mathscr{C}}$. We use the definitions and notation of Remark~\ref{equivform}.

\smallskip

\noindent
\textbf{Step 1:} For all $k\in A_{r_0}$, consider the solution $\chi_{r_0}(\epsilon,k)$ of the equation    
$$
1=\left(\frac{1}{\chi_r(\epsilon,k)}-\frac{1}{\widetilde\chi_{r_0-1}(p_{r_0-1})}\right) \chi_k(q_{r_0}(\epsilon))+\sum_{r=1}^{r_0-1}  \left(\frac{1}{\widetilde\chi_{r}(p_{r})}-\frac{1}{\widetilde\chi_{r-1}(p_{r-1})}\right )\chi_k(\Pi^D_{r,r_0}q_{r}). 
$$
If $\epsilon$ is taken close to $0^+$, then $\chi_{r_0}(\epsilon,k)$ is close to $\widetilde\chi_{r_0}(p_{r_0})$, and smaller than  $\widetilde\chi_{r_0-1}(p_{r_0-1})$. Denote by $\widetilde\chi_{r_0}(\epsilon)$ the maximum of $\{\chi_{r_0}(\epsilon,k):\, k\in A_{r_0}\}$ and  define $A_{r_0}(\epsilon)=\{k\in A_{r_0}:\, \chi_{r_0}(\epsilon,k)=\widetilde\chi_{r_0}(\epsilon)\}$, as well as $D_{r_0+1}(\epsilon)=D_{r_0}\setminus A_{r_0}(\epsilon)$. Then, set 
$$
p_{r_0}(\epsilon)=\left(\frac{1}{\widetilde\chi_{r_0}(\epsilon)}-\frac{1}{\widetilde\chi_{r_0-1}(p_{r_0-1})}\right )\widetilde\chi_{r_0}(\epsilon) \cdot q_{r_0}(\epsilon)+\sum_{r=1}^{r_0-1}  \left(\frac{1}{\widetilde\chi_{r}(p_{r})}-\frac{1}{\widetilde\chi_{r-1}(p_{r-1})}\right) \widetilde\chi_{r_0}(\epsilon) \cdot  \Pi^D_{r,r_0}q_{r}.
$$
Note that by construction, one has $\chi_k(p_{r_0}(\epsilon))=\widetilde\chi_{r_0}(\epsilon)$ for all $k\in A_{r_0}(\epsilon)$, and $D_{r_0+1}(\epsilon)\in\mathscr D$ (recall that $\mathscr D$ is defined in Definition~\ref{coding}). We denote by $\widetilde \chi_{r_0}(p_{r_0}(\epsilon))=\widetilde\chi_{r_0}(\epsilon)$. Also, $\widetilde \chi_{r_0}(p_{r_0}(\epsilon))-\widetilde \chi_{r_0}(p_{r_0})=O(\epsilon)$, where $O$ depends only on $\{f_i\}_{i\in\mathcal I}$. In order to uniformize the notation, for all $1\le r\le r_0-1$ we also denote by $A_{r}(\epsilon)=A_{r}$, $D_{r}(\epsilon)=D_{r}$, and $q_{r}(\epsilon)=q_{r}$.

\noindent
\textbf{Step 2:} We continue the construction as follows. If $A_{r_0}\cap D_{r_0+1}(\epsilon)\neq\emptyset$, then we set $q_{r_0+1}(\epsilon)=\Pi^{D(\epsilon)}_{r_0,r_0+1}q_{r_0}(\epsilon)$ and for all $k\in A_{r_0}\cap D_{r_0+1}(\epsilon)$ we consider the solution $\chi_{r_0+1}(\epsilon,k)$ of the equation    
\begin{align*}
1=\left(\frac{1}{\chi_{r_0+1}(\epsilon,k)}-\frac{1}{\widetilde\chi_{r_0}(p_{r_0}(\epsilon))}\right) &\chi_k(q_{r_0+1}(\epsilon))\\
&+\sum_{r=1}^{r_0}  \left(\frac{1}{\widetilde\chi_{r}(p_{r}(\epsilon))}-\frac{1}{\widetilde\chi_{r-1}(p_{r-1}(\epsilon))}\right )\chi_k(\Pi^{D(\epsilon)}_{r,r_0+1}q_{r}(\epsilon)). 
\end{align*}
By construction,  one has $\chi_{r_0+1}(\epsilon,k)<\widetilde\chi_{r_0}(p_{r_0}(\epsilon))$,  and as $\epsilon$ tends to 0, the distance between these exponents tends to 0. So, if $r_0<s$, starting initially with $\epsilon$ small enough, one has $\chi_{r_0+1}(\epsilon,k)>\widetilde\chi_{r_0+1}(p_{r_0+1})$. We proceed as in step 1 by taking the maximum $\widetilde\chi_{r_0+1}(\epsilon)$ of  $\{\chi_{r_0+1}(\epsilon,k):\, k\in A_{r_0}\cap D_{r_0+1}(\epsilon)\}$ to get $A_{r_0+1}(\epsilon)$, $p_{r_0+1}(\epsilon)$,  $\widetilde\chi_{r_0+1}(p_{r_0+1}(\epsilon))=\widetilde\chi_{r_0+1}(\epsilon)$, and iterate this procedure finitely many times until we have exhausted $A_{r_0}$. This yields $(A_{r}(\epsilon))_{r=r_0+1}^{R_{r_0}(\epsilon)}$, $(D_{r}(\epsilon))_{r=r_0+1}^{R_{r_0}(\epsilon)}$ with $D_{r+1}(\epsilon)=D_{r}(\epsilon)\setminus A_{r}(\epsilon)$, $\big (q_{r}(\epsilon)=\Pi^{D(\epsilon)}_{r_0,r'}q_{r_0}(\epsilon)\big)_{r=r_0+1}^{R_{r_0}(\epsilon)}$, $(p_{r}(\epsilon))_{r=r_0+1}^{R_{r_0}(\epsilon)}$, $(\widetilde\chi_{r}(p_{r}(\epsilon)))_{r=r_0+1}^{R_{r_0}(\epsilon)}$, with $A_{r_0}=\bigsqcup_{r=r_0}^{R_{r_0}(\epsilon)}A_{r}(\epsilon)$. Also,  if $r_0<s$, for small $\epsilon$, $\widetilde\chi_{r}(p_{r}(\epsilon))>\widetilde\chi_{r_0+1}(p_{r_0+1})$ for all $r_0\le r\le R_{r_0}(\epsilon)$, and $D_{R_{r_0}(\epsilon)}(\epsilon)=A_{R_{r_0}(\epsilon)}(\epsilon)\sqcup D_{r_0+1}$. Moreover, $\widetilde\chi_{r}(p_{r}(\epsilon))-\widetilde\chi_{r_0}(p_{r_0})=O(\epsilon)$ as $\epsilon\to 0$.  

The situation where $A_{r_0}\cap D_{r_0+1}(\epsilon)=\emptyset$ corresponds to $R_{r_0}(\epsilon)=r_0$.

\noindent
\textbf{Step 3:} If $r_0=s$, we are done. Otherwise, we have to deal with the directions $k\in D_{r_0+1}=\bigsqcup_{r=r_0+1}^sA_{r}=D_{R_{r_0}(\epsilon)}(\epsilon)\setminus A_{R_{r_0}(\epsilon)}(\epsilon)$. We set $q_{R_{r_0}(\epsilon)+1}(\epsilon)=q_{r_0+1}$, and for $\epsilon$ small  we apply the same procedure as in steps 1 and 2 until we have exhausted $A_{r_0+1}$. 

This yields $(A_{r}(\epsilon))_{r=R_{r_0}(\epsilon)+1}^{R_{r_0+1}(\epsilon)}$, $(D_{r}(\epsilon))_{r=R_{r_0}(\epsilon)+1}^{R_{r_0+1}(\epsilon)}$ with $D_{r+1}(\epsilon)=D_{r}(\epsilon)\setminus A_{r}(\epsilon)$, $\Big (q_{r}(\epsilon)=\Pi^{D(\epsilon)}_{r_0+1,r}q_{r_0+1}(\epsilon)\Big )_{r=R_{r_0}(\epsilon)+1}^{R_{r_0+1}(\epsilon)}$, $\big (p_{r}(\epsilon)\big )_{r=R_{r_0}(\epsilon)+1}^{R_{r_0+1}(\epsilon)}$, $(\widetilde\chi_{r}(p_{r}(\epsilon)))_{r=R_{r_0}(\epsilon)+1}^{R_{r_0+1}(\epsilon)}$, with the decomposition $A_{r_0+1}=\bigsqcup_{r=R_{r_0}(\epsilon)+1}^{R_{r_0+1}(\epsilon)}A_{r}(\epsilon)$. Moreover, if $r_0+1<s$, then $\widetilde\chi_{r}(p_{r}(\epsilon))>\widetilde\chi_{r_0+2}(p_{r_0+2})$ for all $R_{r_0}(\epsilon)+1\le r\le R_{r_0+1}(\epsilon)$, and $D_{R_{r_0+1}(\epsilon)}(\epsilon)=A_{R_{r_0+1}(\epsilon)}(\epsilon)\sqcup D_{r_0+2}$. Also, by construction, $\widetilde\chi_{r}(p_{r}(\epsilon))-\widetilde\chi_{r_0+1}(p_{r_0+1})=O(\epsilon)$ as $\epsilon\to 0$. 

We continue until we have decomposed $A_s$. 

The previous construction yields, for all small enough $\epsilon>0$, $(D(\epsilon),\boldsymbol{q}(\epsilon))\in\widetilde{\mathscr{C}}$, with $D(\epsilon)=(D_1(\epsilon),\ldots, D_{R_s(\epsilon)})$, $\boldsymbol{q}(\epsilon)=(q_1(\epsilon),\ldots, q_{R_s(\epsilon)})$, and the property that $(i)$ for all $1\le r\le r_0-1$, $\widetilde \chi_{r}(p_{r}(\epsilon))=\widetilde \chi_{r}(p_{r})$ and $q_{r}(\epsilon)=q_{r}$; $(ii)$ setting $R_{r_0-1}(\epsilon)=r_0-1$, for all $r_0\le r\le s$, for all $R_{r-1}(\epsilon)+1\le r'\le R_{r}(\epsilon)$, $\widetilde \chi_{r'}(p_{r'}(\epsilon))-\widetilde\chi_r(p_r)=O(\epsilon)$; $(iii)$   for all $r_0<r\le s$, $q_{R_{r-1}(\epsilon)+1}(\epsilon)=q_{r}$; $(iv)$ for all $r_0\le r\le s$, $D_{R_{r-1}(\epsilon)+1}(\epsilon)=D_r$. 

\subsection{Proof of the contradiction} For $\epsilon>0$ small, fix $1\le r\le R_s(\epsilon)$, and for $1\le r'\le R_s(\epsilon)$ set $\bar{h}^ {D(\epsilon)}_{r'}(\cdot)=h(\cdot)$ if $r'\ge r+1$ and $\bar{h}^ {D(\epsilon)}_{r'}(\cdot)= \widetilde{h}^{D(\epsilon)}_{r'}(\cdot)$ otherwise. Then, by definition (recall~\eqref{SigmaDqr}) one can write  $\Delta(D(\epsilon),\boldsymbol{q}(\epsilon),r)$ as follows:
\begin{align*}
&\Delta(D(\epsilon),\boldsymbol{q}(\epsilon),r)\\&=\sum_{r'=1}^{r_0-1}  \left(\frac{1}{\widetilde\chi_{r'}(p_{r'}(\epsilon))}-\frac{1}{\widetilde\chi_{r'-1}(p_{r'-1}(\epsilon))}\right ) \bar{h}^ {D(\epsilon)}_{r'}(q_{r'}(\epsilon))\\
&+ \sum_{r'=r_0}^s  \left(\frac{1}{\widetilde\chi_{R_{r'-1}(\epsilon)+1}(p_{R_{r'-1}(\epsilon)+1}(\epsilon))}-\frac{1}{\widetilde\chi_{R_{r'-1}(\epsilon)}(p_{R_{r'-1}(\epsilon)})}\right ) \bar{h}^ {D(\epsilon)}_{R_{r'-1}(\epsilon)+1}(q_{R_{r'-1}(\epsilon)+1}(\epsilon))\\
&+\sum_{r'=r_0}^s\sum_{r''=R_{r'-1}(\epsilon)+2}^{R_{r'}(\epsilon)} \left(\frac{1}{\widetilde\chi_{r''}(p_{r''}(\epsilon))}-\frac{1}{\widetilde\chi_{r''-1}(p_{r''-1}(\epsilon))}\right ) \bar{h}^ {D(\epsilon)}_{r''}(q_{r''}(\epsilon)).
\end{align*}

Properties $(i)$ to $(iii)$ listed at the end of the previous section combined with the above equality imply that 
\begin{align*}
&\Delta(D(\epsilon),\boldsymbol{q}(\epsilon),r)\\&=\sum_{r'=1}^{r_0-1}  \left(\frac{1}{\widetilde\chi_{r'}(p_{r'})}-\frac{1}{\widetilde\chi_{r'-1}(p_{r'-1})}\right ) \bar{h}^ {D(\epsilon)}_{r'}(q_{r'})\\
&+ \left(\frac{1}{\widetilde\chi_{r_0}(p_{r_0}(\epsilon))}-\frac{1}{\widetilde\chi_{r_0-1}(p_{r_0-1})}+O(\epsilon)\right ) \bar{h}^ {D(\epsilon)}_{R_{r_0-1}(\epsilon)+1}(q_{r_0}(\epsilon))\\
&+ \sum_{r'=r_0+1}^s   \left(\frac{1}{\widetilde\chi_{r'}(p_{r'})}-\frac{1}{\widetilde\chi_{r'-1}(p_{r'-1})}+O(\epsilon)\right ) \bar{h}^ {D(\epsilon)}_{R_{r'-1}(\epsilon)+1}(q_{r'})\\
&+O(\epsilon).
\end{align*}
In addition, for $r_0\le r'\le s$, if $r'\le r$ then property $(iv)$ yields $\bar{h}^ {D(\epsilon)}_{R_{r'-1}(\epsilon)+1}(\cdot )=\widetilde h^{D}_{r'}(\cdot)$. Let 
$$
\widetilde r=
\begin{cases}
\max\{1\le r'\le s:\, r\ge r'\}&\text{if }r\le r_0-1,\\
\max\{1\le r'\le s:\, r\ge R_{r'-1}(\epsilon)+1\}&\text{if }r\ge r_0
\end{cases}
$$
(note that in the first case one has $\widetilde r=r$). Since  $\widetilde h^D_{r_0}(q_{r_0}(\epsilon))- \widetilde h^D_{r_0}(q_{r_0})=h(q_{r_0}(\epsilon))-h(q_{r_0})+O(\epsilon)$, remembering that $D_{r'}(\epsilon)=D_{r'}$ for $1\le r'\le r_0-1$,  we can conclude that whatever be the position of $r_0$ with respect to $r$, one has 
$$
\Delta(D(\epsilon),\boldsymbol{q}(\epsilon),r)-\Delta(D,\boldsymbol{q},\widetilde r)= \left(\frac{1}{\widetilde\chi_{r_0}(p_{r_0}(\epsilon))}-\frac{1}{\widetilde\chi_{r_0-1}(p_{r_0-1})}\right)(h(p_{r_0}(\epsilon))-h(p_{r_0}))+O(\epsilon).
$$
However, $h(p_{r_0}(\epsilon))-h(p_{r_0})= \frac{\#\{i\in\mathcal{I}^D_{r_0}:\, p_{r_0,i}=0\}}{\#\mathcal{I}^D_{r_0}}(-\epsilon\log(\epsilon))+ O(\epsilon)$ as $\epsilon \to 0$. Consequently, $\Delta(D(\epsilon),\boldsymbol{q}(\epsilon),r)>\Delta(D,\boldsymbol{q},\widetilde r)\ge \min_{1\le r\le s}\Delta(D,\boldsymbol{q},r)$ for $\epsilon$ small enough. Since this holds for all $1\le r\le R_{s}(\epsilon)$, we get the desired contradiction: $\min_{1\le r\le s}\Delta(D(\epsilon),\boldsymbol{q}(\epsilon),r)>\min_{1\le r\le s}\Delta(D,\boldsymbol{q},r)$ for $\epsilon$ small enough.

\section{Proof of Theorem~\ref{main theorem}(2)}\label{MT(2)} We need to recall the result obtained in~\cite{BB25} for the Hausdorff dimension of $K_\omega$ (Section~\ref{varprHD}). This requires to consider some  inhomogeneous Mandelbrot measures supported on $K_\omega$ defined in Section~\ref{IMM}. Then Section~\ref{obs} gathers some preliminary observations,  and the proof of Theorem~\ref{main theorem}(2) is given in~Section~\ref{theproof}.

\subsection{A class of inhomogeneous Mandelbrot measures supported on $K_\omega$} \label{IMM}

If $\boldsymbol{p}=(p^{(n)})_{n\in\mathbb{N}^+}\in P_{\mathcal I}^{\mathbb{N}^+}$, for each $n\in\mathbb{N}^+$ and $v\in\mathcal I^{n-1}$, set 
$$
W(v)=\left(p^{(n)}_i\frac{\mathbf{1}_{\{c_i(v)=1\}}}{\mathbb{P}(c_i=1)}\right )_{i\in\mathcal I}.
$$
Given $n\in\mathbb{N}^+$, the random vectors $W(v)$, $v\in \mathcal I^{n-1}$, are identically distributed and we denote by $W^{p^{(n)}}$ one of these vectors.  Moreover, the family $\{W(v)\}_{v\in\mathcal I^*}$ inherits from $\{c(v)\}_{w\in\mathcal I^*}$ that its elements are independent. 

Now we define the inhomogenehous Mandelbrot measure associated with $(W(v))_{v\in \Sigma^*}$. For $v \in \mathcal I^*$, $n \geq 0$ and $w=i_1\cdots i_n \in \mathcal{I}^n$, define $Q^{v}(w)=1$ if $n=0$ and 
\begin{equation}\label{Qvw}
Q^{v}(w)=W_{i_1}(v)W_{i_2}(v\cdot i_1) \cdots W_{i_n}(v\cdot i_1 \cdots i_{n-1})
\end{equation}
otherwise. We simply denote $Q^{\boldsymbol{\epsilon}}(w)$ by $Q(w)$, and set 
$$
Y_n(v) = \sum_{w\in \mathcal{I}^n} Q^{v}(w). 
$$

\noindent The sequence  $(Y_n(v),\sigma(W_{i}(v w) : i \in \mathcal{I}, \ w \in \bigcup_{k=0}^{n-1}\mathcal{I}^{k}))_{n \geq 0}$ is a non negative  martingale. Denote by  $Y(v)$ its almost sure limit. Since $\mathcal{I}^*$ is countable, the random variables $Y(v)$, $v\in \mathcal I^*$, are almost surely defined simultaneously. Moreover, they obey the recursion relation $Y(v)=\sum_{i\in\mathcal I}W_i(v)Y(vi)$, so that one can define almost surely over the cylinders of $\Sigma$ the mapping 
$$
\nu_{\boldsymbol p}: [v]\mapsto Q(v)Y(v),
$$
which extends uniquely to a measure on $(\Sigma,\mathcal{B}(\Sigma))$, still denoted by $\nu_{\boldsymbol p}$. This measure is almost surely the weak limit  of the sequence $(\nu_{\boldsymbol{p},n})_{n \geq 0}$ defined by uniformly distributing the mass $Q(w)$ over each cylinder $\left[w\right]$, $w \in \mathcal{I}^n$.  We denote by $\mu_{\boldsymbol{p}}=\pi_*\nu_{\boldsymbol{p}}$. It is the inhomogeneous Mandelbrot measure associated with $\boldsymbol{p}$. If the sequence $\boldsymbol{p}$ is constant,  $\mu_{\boldsymbol{p}}$ is simply called a (homogeneous) Mandelbrot measure. By construction, the topological support of $\mu_{\boldsymbol{p}}$ is almost surely included in $K_\omega$. 

For each $n\in\mathbb{N}^+$, denoting $W^{p^{(n)}}$ by $W^{(n)}$, one has (recall~\ref{H(W)})
$$
H(W^{(n)})=-\mathbb{E}\big (\sum_{i\in\mathcal I}W^{(n)}_i\log(W^{(n)}_i)\big ),
$$
and this rewrites
$$
H(W^{(n)})=h(p^{(n)})+\sum_{i\in\mathcal{I}}p^{(n)}_i\log\mathbb{P}(c_i=1)=\widetilde h_1(p^{(n)}).
$$ 
As a corollary of \cite[Theorem 1.5]{BB25}, one has the following sufficient condition for $\mu_{\boldsymbol p}$ to be non degenerate, that is so that $\mathbb{P}(\mu_{\boldsymbol p}\neq 0)>0$ (the homogeneous case is established in \cite{KP76,Biggins77} (see also~\cite{DL83}) :
\begin{proposition}\label{sufcond}
If $
\liminf_{N\to +\infty} \frac{1}{N}\sum_{n=1}^N H(W^{(n)})>0$,
then $\mathbb{E}(\|\nu_{\boldsymbol{p}}\|)=1$.   Moreover, if all the $p^{(n)}$ have positive components, with probability 1, conditional on $\Sigma_\omega\neq\emptyset$, $\supp(\mu_\omega)=K_\omega$. 
\end{proposition}

\subsection{Recall on a variational principle associated to $\dim_HK_\omega$}\label{varprHD} Without loss of generality we assume the following geometric property: for all $1\le k\le d$ and $s\in\{0,1\}$, 
\begin{equation}\label{murs}
\mathcal I(k,s)=\big \{i\in \mathcal{I}:\, d(f_{i}([0,1]^d), \{(z_1,\ldots,z_d)\in [0,1]^d: \, z_{k}=s\})=0\big \}\varsubsetneq \mathcal I.
\end{equation}
Otherwise the set $K_\omega$ is almost surely contained in one of the faces of $[0,1]^d$ and we are back to the dimension $d-1$, and if $d=1$ $K_\omega$ is a singleton. 

We need a new definition. It uses Definition~\ref{objects}.
\begin{definition}\label{HN}
For $\boldsymbol{p}\in {P}_{\mathcal I}^{\mathbb{N}^+}$, $N\ge 1$ and $1\le r\le s(N)$, writing $\Pi_r$ for $\Pi^{D(N)}_r$, $s$ for $s(N)$, and $\widetilde h_1$ for $\widetilde h^{D(N)}_1$, set 
\begin{align*}
H_{N,k}(\boldsymbol{p})=\sum_{n=1}^k \widetilde h_1(p^{(n)})+\sum_{n=k+1}^{g_s(N)} h(\Pi_{r_n}p^{(n)})\quad (0\le k\le g_s(N)),
\end{align*}
where $r_n$ is the index $r$ such that $g_{r-1}(N)+1\le n\le g_{r}(N)$ and we recall that the entropy of a finite dimentional probability vector $q=(q_j)_{j\in\mathcal J}$ is defined as $h(q)=-\sum_{j\in\mathcal J}q_j\log(q_j)$. Also, set
$$
\delta_N(\boldsymbol{p})=\frac{1}{N}\min_{g_1(N)\le k\le  g_s(N)} H_{N,k}(\boldsymbol{p}).
$$
\end{definition}
As a corollary of \cite[Theorem 2.4(1) and (4)]{BB25} one has the following result.

\begin{proposition}\label{dimmup} Let $\boldsymbol{p}\in {P}_{\mathcal I}^{\mathbb{N}^+}$. 
Suppose that $\liminf_{N\to +\infty} \frac{1}{N}\sum_{n=1}^N H(W^{(n)})>0$ and, moreover, that the components of the vectors $p^{(n)}$, $n\in\mathbb{N}^+$, are bounded away from 0 independently of $n$. With probability 1, conditional on $\{K_\omega\neq \emptyset\}$, one has $\dim_H(\mu_{\boldsymbol{p}})=\liminf_{N\to\infty}\delta_N(\boldsymbol{p})$. 
\end{proposition}
Here, $\dim_H(\mu_{\boldsymbol{p}})=\inf\left\{\dim_H B:\, B\in\mathcal B(\mathbb R^d),\ \mu_{\boldsymbol{p}}(\mathbb{R}^d\setminus B)=0\right \}$. 

We denote by $\mathscr{P}$ the set of those elements of ${P}_{\mathcal I}^{\mathbb{N}^+}$ which satsify the assumptions of Proposition~\ref{dimmup}. The following variational principle is established in \cite{BB25} (in fact in \cite{BB25} it is established that one can base the variational principle over a smaller class of non degenerate inhomogeneous measures, by requiring that the sequences $\boldsymbol{p}$ to be piecewise constant according to some rule; see \cite[Theorem 1.6 and Section 5.2]{BB25}). 

\begin{theorem}\label{VP}With probability~1, conditional on $\{K_\cdot\neq \emptyset\}$,  one has 
\begin{equation*}
\dim_H K_\omega=\sup\left\{\dim_H(\mu_{\boldsymbol{p}}): \, \boldsymbol{p}\in \mathscr{P}\right\}.
\end{equation*}
\end{theorem}

\subsection{\textbf{Some observations}}\label{obs}

Fix $\boldsymbol{p}\in\mathscr{P}$.  We make four observations.

\smallskip

\noindent
(1) For $r\in \{1,\ldots,s(N)\}$, replace all the vectors $p^{(n)}$, $g_{r-1}(N)+1\le n\le g_{r}(N)$, by 
$$
\widetilde p^{(n)}=p(r):=\frac{1}{g_r(N)-g_{r-1}(N)}\sum_{n=g_{r-1}(N)+1}^{g_r(N)}p^{(n)}.
$$ 
This yields a new sequence $\widetilde {\boldsymbol{p}}$ with same associated objects $s(N), D(N), g_1(N),\ldots, g_s(N)$. 

Recall Definition~\ref{HN}. Let $k$ at which $\min_{g_1(N)\le k'\le  g_s(N)} H_{N,k'}(\widetilde {\boldsymbol{p}})$ is attained. One can take $k=g_{r_k}(N)$ or $g_{r_{k-1}}(N)+1$ according to whether $\widetilde h(p(r_k))\le h(\Pi_{r_k}p(r_k))$ or not (and any $g_{r_k-1}(N)+1\le k'\le g_{r_k}(N)$ in case of equality). 
Also,  since by construction one has
$$
\sum_{n=g_{r-1}(N)+1}^{g_r(N)}\sum_{i\in\mathcal I} p^{(n)}_i\log\mathbb{P}(c_i=1)=\sum_{n=g_{r-1}(N)+1}^{g_r(N)}\sum_{i\in\mathcal I} \widetilde p^{(n)}_i\log\mathbb{P}(c_i=1)$$
for all $1\le r\le s(N)$, and $h$ is concave we can get that $H_{N,k}(\widetilde {\boldsymbol{p}})\ge H_{N,k}(\boldsymbol{p})$.  Consequently, 
\begin{equation}\label{ineqmean}
\min_{g_1(N)\le k'\le  g_s(N)} H_{N,k'}(\widetilde{\boldsymbol{p}})\ge \min_{g_1(N)\le k'\le  g_s(N)} H_{N,k'}(\boldsymbol{p}).
\end{equation} 

\noindent
(2) Recall that for each $N\in\mathbb{N}^+$, we defined $\boldsymbol{p}_N=\sum_{n=1}^N p^{(n)}$ and $\widehat{\boldsymbol{p}}_N=\frac{1}{N} \boldsymbol{p}_N$. Noting that the Hessian matrix of the concave function $\widetilde h_1$ at any vector of $(0,+\infty)^{\mathcal I}$ is diagonal with entries smaller than $-1$,  using Taylor-Lagrange's formula we can get 
$$
\sum_{n=1}^{g_1(N)} \widetilde h_1(p^{(n)})\le g_1(N)  \widetilde h_1(\widehat{\boldsymbol{p}}_{g_1(N)}) - \frac{1}{2}\sum_{n=1}^{g_1(N)} \sum_{i\in\mathcal I} \big(p^{(n)}_i-\widehat{\boldsymbol{p}}_{g_1(N),i}\big )^2. 
$$
Consequently, we can strengthen \eqref{ineqmean} with
$$
\min_{g_1(N)\le k\le  g_s(N)} H_{N,k}(\boldsymbol{p})\le \min_{g_1(N)\le k\le  g_s(N)} H_{N,k}(\widetilde{\boldsymbol{p}})-\frac{1}{2}\sum_{n=1}^{g_1(N)} \|p^{(n)}_i-\widehat{\boldsymbol{p}}_{g_1(N)}\|_2^2. 
$$

\noindent
(3) $(a)$ \textit{Preliminary fact.} Suppose that, as in Definition~\ref{coding},  we are given $s\in\mathbb{N}^+$ and $D=(D_r)_{1\le r\le s}\in \mathscr{D}^s$ such that  $D_1\supset \cdots\supset D_s\neq\emptyset$ and the $D_r$ are pairwise distinct. 
If $p\in P_{\mathcal I}$, define $W=\left(p_i\frac{\mathbf{1}_{\{c_i=1\}}}{\mathbb{P}(c_i=1)}\right )_{i\in\mathcal I}$. Then, for all $1\le r\le s$,  setting $q_r=\Pi^{D}_rp$,  we claim that  $H(W)\le \widetilde h^D_r(q_r)$, where $\widetilde h^D_r(q_r)$ is defined as in Definition~\ref{hrq}. 

Indeed, for $i\in \mathcal {I}$, denoting $\Pi^{D}_r(i)$ by $j$, one has 
$W_i= q_{r,j} V_{j,i}$, where $V_{j,i}=\frac{p_i}{q_{r,j}}\frac{\mathbf{1}_{\{c_i=1\}}}{\mathbb{P}(c_i=1)}$, so 
$$
H(W)=h(q_r)+\sum_{j\in \mathcal I^{D}_r}q_{r,j} \Big (-\mathbb{E}\big (\sum_{i\in(\Pi^{D}_r)^{-1}(\{j\})} V_{j,i}\log(V_{j,i})\big)\Big).
$$ 
Let 
$$
T_V:\beta\in\mathbb{R}_+\mapsto -\sum_{j\in \mathcal I^{D}_r}q_{r,j} \log \mathbb{E}\Big (\sum_{i\in(\Pi^{\widehat D}_r)^{-1}(\{j\})} V_{j,i}^\beta\Big).
$$ 
One has $H(W)=h(q_r)+T_V'(1)$ and the mapping $T_V$ is concave, so $T_V'(1)\le T_V(1)-T_V(0)=\sum_{j\in \mathcal I^{D}_r}q_{r,j} \log \mathbb{E}(N_{r,j}^{D})$. This yields $H(W)\le \widetilde h^{D}_r(q_r)$.

\noindent
(3) $(b)$ Recall the definitions of $(q_r(N))_{1\le r\le s}$ and $\alpha_r(q_1(N),\ldots,q_r(N))$ in \eqref{qrN} and \eqref{alpharq} and note that theses objects coincide for $\boldsymbol{p}$ and $\widetilde{\boldsymbol{p}}$, and that $q_r(N)=\Pi_{r}p(r)$. We now use \eqref{ineqmean} as well as the inequality  $H\big (W^{\widetilde p^{(n)}}= W^{p(r)}\big )\le \widetilde h^{D(N)}_r(\Pi_{r}p(r))=\widetilde h^{D(N)}_r(q_r(N))$  (cf. fact (3)$(a)$ above) and Definition~\ref{DeltaDN} to deduce that 
$$
\delta_N(\boldsymbol{p})\le N^{-1}\min_{g_1(N)\le k\le  g_s(N)} H_{N,k}(\widetilde{\boldsymbol{p}})\le  \min_{1\le r\le s(N)} \Delta(D(N),(q_1(N),\ldots,q_r(N)),r).
$$ 

\subsection{Proof of Theorem~\ref{main theorem}(2)}\label{theproof} We suppose that, with probability 1, conditional on $\{K_\omega\neq\emptyset\}$ one has $\dim_H K_\omega=\dim_B K_\omega$, and  we establish the fact that   $\dim_H K_\omega$ is also the Hausdorff dimension of a Mandelbrot measure fully supported on $K_\omega$ and defined from copies of a random vector $W$ as described in the statement. The reciprocal assertion is immediate.

Let $(\boldsymbol{p}(\ell))_{\ell\in\mathbb{N}}\in\mathscr{P}^{\mathbb{N}}$ such that $\epsilon_\ell=\sup\left\{\dim_H(\mu_{\boldsymbol{p}}): \, \boldsymbol{p}\in \mathscr{P}\right\}-\dim_H(\mu_{\boldsymbol{p}(\ell)})$ tends to 0 as $\ell\to+\infty$.  We claim that for each $\ell\in\mathbb{N}$, for $N$ large enough, one has 
\begin{equation}\label{controll2norm}
\#\left \{1\le n\le g^{(\ell)}_1(N):\, \|p(\ell)^{(n)}-\widehat{\boldsymbol{p}(\ell)}_{g^{(\ell)}_1(N)}\|^2_2>\sqrt{\epsilon_\ell}\right\}< 4\sqrt{\epsilon_\ell} N.
\end{equation}
Indeed, by the second observation made in the previous section, we have 
\begin{align*}
&\delta_N(\boldsymbol{p}(\ell))\\
&\le \min_{1\le r\le s^{(\ell)}(N)} \Delta(D^{(\ell)}(N),(q^{(\ell)}_1(N),\ldots,q^{(\ell)}_r(N)),r)-\frac{1}{2N}\sum_{n=1}^{g^{(\ell)}_1(N)} \|p(\ell)^{(n)}-\widehat{\boldsymbol{p}(\ell)}_{g^{(\ell)}_1(N)}\|_2^2. 
\end{align*}
So if \eqref{controll2norm} fails along an increasing sequence of integers, proceeding like at the end of Section~\ref{UB}, upon extracting a new subsequence of integers $(N_j)_{j\in\mathbb{N}}$ we can get $(\widetilde D, \boldsymbol{\widetilde q})\in\widetilde {\mathscr C}$ such that 
\begin{align*}
\dim_H(\mu_{\boldsymbol{p}(\ell)})&=\liminf_{N\to\infty} \delta_N(\boldsymbol{p}(\ell))\\
&\le \liminf_{j\to\infty} \delta_{N_j}(\boldsymbol{p}(\ell))\\
&\le \min_{1\le r\le \tilde s} \Delta(\widetilde D,\boldsymbol{\widetilde q},r)-\liminf_{j\to\infty}\frac{1}{2N_j}\sum_{n=1}^{g^{(\ell)}_1(N_j)} \|p(\ell)^{(n)}-\widehat{\boldsymbol{p}(\ell)}_{g^{(\ell)}_1(N_j)}\|_2^2\\
&\le \dim_BK_\omega-\liminf_{j\to\infty}\frac{1}{2N_j}(4\sqrt{\epsilon_\ell} N_j \cdot \sqrt{\epsilon_\ell}) = \dim_BK_\omega-2\epsilon_\ell,
\end{align*}
which is a contradiction.

We now observe that for some constant $C>0$ depending on the linear parts of the $f_i$, $i\in\mathcal I$, only, for all $N\in\mathbb{N}^+$,  there exists $N'\in \mathbb{N}^+$, with $C^{-1}N\le N'\le CN$ such that $N\le g_1(N')$.  Then, the fact that \eqref{controll2norm} holds for $N$ large enough implies that for $N$ large enough, there exists $\widehat p(\ell,N)\in P_{\mathcal I}$ such that 
\begin{equation}\label{controll2norm2}
\#\left \{1\le n\le N:\, \|p(\ell)^{(n)}-\widehat p(\ell,N)\|^2_2>\sqrt{\epsilon_\ell}\right\}< 4C\sqrt{\epsilon_\ell}N.
\end{equation}
Now we can pick $N_0$ large enough such that $\delta_{N_0}(\boldsymbol{p}(0))\ge \dim_H(\mu_{\boldsymbol{p}(0)})-\epsilon_0= \dim_BK_\omega-2\epsilon_0$ and  \eqref{controll2norm2} holds for $\ell=0$ and $N=g_{s(N_0)}(N_0)$, and construct recursively an increasing sequence of integers $(N_\ell)_{\ell\ge 0}$ such that for all $\ell\in\mathbb{N}$, $\delta_{N_\ell}(\boldsymbol{p}(\ell))\ge \dim_BK_\omega-2\epsilon_\ell$ and  \eqref{controll2norm2} holds with  $N=g_{s(N_\ell)}(N_\ell)$; we denote $\widehat {p}(\ell,g_{s(N_\ell)}(N_\ell))$ by $\widehat p(\ell)$. Upon extracting subsequences, we may assume that $D(N_\ell)$ is independent of $\ell$, and we denote it by $(D_1,\ldots,D_s)$,  and that $\widehat p(\ell)$ converges to an element $\widehat p$ of $P_{\mathcal I}$ as $\ell\to+\infty$. It is then easily checked that due to the validity of \eqref{controll2norm2} for $N=g_{s(N_\ell)}(N_\ell))$ and the fact that $\lim_{\ell\to+\infty}\epsilon_\ell=0$, for all $1\le r\le s$ and $k\in A_r$, one has $\lim_{\ell\to+\infty}\chi_k(\widehat p(\ell))=\chi_k(\widehat p)$, which is independent of $k$ (in $A_r$) and denoted $\widetilde \chi(r)$, and $\lim_{\ell\to+\infty} \delta_{N_\ell}(\boldsymbol{p}(\ell))=\sum_{r=1}^s \Big (\frac{1}{\widetilde\chi_r(\widehat p)}-\frac{1}{\widetilde\chi_{r-1}(\widehat p)}\Big)\min \big ((H(\widehat W),h(\Pi^D_r\widehat p)\big )$, where $\widehat W=\left(\widehat p_i\frac{\mathbf{1}_{\{c_i=1\}}}{\mathbb{P}(c_i=1)}\right )_{i\in\mathcal I}$, and with the convention $\frac{1}{\widetilde\chi_0(\widehat p)}=0$. 

Consequently, $\dim_BK_\omega=\sum_{r=1}^s \Big (\frac{1}{\widetilde\chi_r(\widehat p)}-\frac{1}{\widetilde\chi_{r-1}(\widehat p)}\Big)\min \big ((H(\widehat W),h(\Pi^D_r\widehat p)\big )$.

Denote by $\beta_1, \ldots, \beta_{\hat s}$ the elements of $\{\widetilde \chi_r(\widehat p):\, 1\le r\le s\}$ written in decreasing order. Then for $1\le r'\le \hat s$ set $\widehat A_{r'}=\bigcup_{r: \widetilde \chi_r(\widehat p)=\beta_{r'}}A_r$, $\widehat D_{r'}=\bigcup_{r=r'}^{\hat s} \widehat A_r$, and  finally set $\widehat D=(\widehat D_1,\ldots, \widehat D_{\hat s})$. Defining $\boldsymbol{\widehat{p}}=(\widehat p)_{N\in\mathbb{N}^+}$, for $N$ large enough, the associated  $D(N)$ equals $\widehat D$.  Defining  also for $1\le r\le\hat s$ the exponent $\widehat\chi_r (\widehat p)$ has the common value of $\chi_k(\widehat p)$ for $k\in \widehat A_r$, by construction we have 
\begin{equation}\label{dimBeqdimH}
\dim_BK_\omega=\sum_{r=1}^{\hat s} \Big (\frac{1}{\widehat\chi_r(\widehat p)}-\frac{1}{\widehat\chi_{r-1}(\widehat p)}\Big)\min \big ((H(\widehat W),h(\Pi^{\widehat D}_r\widehat p)\big ).
\end{equation}

Now, we notice that due observation to (3)$(a)$  made in Section~\ref{obs}, for all $1\le r\le \hat s$, one has $H(\widehat W)\le \widetilde h^{\widehat D}_r(\Pi^{\widehat D}_r\widehat p)$. 

Finally, defining $\widehat {\boldsymbol{q}}=(q_r=\Pi^{\widehat D}_r \widehat p)_{r=1}^{\hat s}$, one has $(\widehat D, \widehat {\boldsymbol{q}})\in\widetilde {\mathscr{C}}$ and the right hand side of  \eqref{dimBeqdimH} is smaller than or equal to $\min_{1\le r\le \hat s} \Delta(\widehat D, \widehat {\boldsymbol{q}},r)$, so there must be equality. In particular,  Theorem~\ref{main theorem}(1)$(ii)$ implies that the components of $\widehat p$ are positive. Then the right hand side of the above inequality is nothing but the dimension of the Mandelbrot measure constructed with the vectors $\widehat W(v)=\left(\widehat p_i\frac{\mathbf{1}_{\{c_i(v)=1\}}}{\mathbb{P}(c_i=1)}\right )_{i\in\mathcal I}$, $v\in\Sigma^*$, and  almost surely fully supported on $K_\omega$, conditional on $\{K_\omega\neq\emptyset\}$ (see \cite[Theorem 2.4(3)]{BB25}).

\section{Proof of Theorem~\ref{main2}}\label{proofmain2}

We start with a basic  optimization problem which already occurs in simpler  versions in a family of problems met in the study of the Hausdorff dimension of self-similar sets and conformal repellers, as well as in the study of the box dimension of self-affine sponges obeying the SPPC, or in the dimensional theory of random statistically self-affine Sierpi\'nski carpets and sponges and their projections.

\subsection{A basic optimization problem}

The following Lemma will be used in the proof of Theorem~\ref{Minkowski-piK} as well.

\begin{lemma}\label{lem1}
Let $\mathcal J$ be a finite set of cardinality at least 2, and $\varphi^{(1)}$,  $\varphi^{(2)}$ and $\psi$ three vectors in $\mathbb{R}^{\mathcal J}$. Assume that the components of $\psi$ are positive. For $\theta\in \mathbb{R}$, let $\delta(\theta)$ be  the unique solution $\delta$ of the equation
$$
\sum_{j\in\mathcal J} e^{-\delta\psi_j} e^{\varphi^{(1)}_j+\theta\varphi^{(2)}_j}=1.
$$
Also, for $q\in P_{\mathcal J}$, set 
$$
f(q)=\frac{h(q)+\langle q|\varphi^{(1)}\rangle}{\langle q|\psi\rangle}\text{ and }g(q)=\frac{h(q)+\langle q|\varphi^{(1)}+\varphi^{(2)}\rangle}{\langle q|\psi\rangle}.
$$
One has 
$$
\sup_{q\in P_{\mathcal J}} f(q)=\delta(0),\quad \sup_{q\in P_{\mathcal J}} g(q)=\delta(1)\quad \text{and}\quad \sup_{q\in P_{\mathcal J}} \min (f(q),g(q))=\inf_{\theta\in[0,1]} \delta(\theta).
$$
Also, each  supremum is uniquely attained.

Suppose, moreover, that $\varphi^{(2)}\neq 0$, that is $g\neq f$. Then, $\inf_{\theta\in[0,1]} \delta(\theta)$ is attained at $\theta=0$ if $\delta'(0)\ge 0$  and there is a unique $q_0\in P_{\mathcal J}$ such that $\delta(0)=f(0)$ (with $f(q_0)=g(q_0)$ if and only if $\delta'(0)= 0$), at $\theta=1$ if $\delta'(1)\le 0$ and there is a unique $q_1\in P_{\mathcal J}$ such that $\delta(1)=f(1)$(with $g(q_1)=f(q_1)$ if and only if $\delta'(1)= 0$), and at a point $\theta\in (0,1)$ such that there is a unique $q_\theta\in P_{\mathcal J}$ such that $\delta(\theta)=f(q_\theta)=g(q_\theta)$ otherwise; in this later case $\delta(\cdot)$ is strictly convex. 
\end{lemma}

\begin{proof}  The equalities $\sup_{q\in P_{\mathcal J}} f(q)=\delta(0)$ and $\sup_{q\in P_{\mathcal J}} g(q)=\delta(1)$ are standard and come from the following basic but essential observations in thermodynamic formalism theory:  if $\varphi\in\mathbb{R}^{\mathcal J}$, using the strict concavity of the logarithm, one first sees that $\sup_{q\in P_{\mathcal J}} h(q)+\langle q|\varphi\rangle$ is uniquely attained at $q=\left(\frac{e^{\varphi_j}}{\sum_{j'\in\mathcal J}e^{\varphi_{j'}}}\right)_{j\in\mathcal J}$ and it equals $\log( \sum_{j\in\mathcal J}e^{\varphi_{j}})$, from which it follows that $\sup_{q\in P_{\mathcal J}}\frac{h(q)+\langle q|\varphi\rangle}{\langle q|\psi\rangle}$ if the unique $\delta\in\mathbb{R}$ such that $\sup_{q\in P_{\mathcal J}} h(q)+\langle q|\varphi-\delta\psi\rangle=0$, that is the unique solution $\delta$ of $\log(\sum_{j\in{\mathcal J}} e^{\varphi_j-\delta\psi_j})=0$, and it is uniquely attained at $q^\psi_\varphi=\left(\frac{e^{\varphi_j-\delta\psi_j}}{\sum_{j'\in\mathcal J}e^{\varphi_{j'}-\delta\psi_{j'}}}\right)_{j\in\mathcal J}$. T

Assume  that $\varphi^{(2)}\neq 0$. Note that for all $\theta\in [0,1]$ one has 
\begin{equation}\label{deltaprime}
\delta'(\theta)=\displaystyle \frac{\langle q^\psi_{\varphi^{(1)}+\theta \varphi^{(2)}}|\varphi^{(2)}\rangle}{\langle q^\psi_{\varphi^{(1)}+\theta \varphi^{(2)}}|\psi\rangle}.
\end{equation}
 Also note, this is obvious, that $\sup_{q\in P_{\mathcal J}} \min (f(q),g(q))\le \min (\sup_{q\in P_{\mathcal J}} f(q),\sup_{q\in P_{\mathcal J}} g(q))=\min(\delta(0),\delta(1))$.

Moreover, we notice that for $\delta$ not to be strictly convex, it is necessary and sufficient that $\phi^{(2)}=\gamma\psi$ for some $\gamma\in\mathbb{R}^*$, so that  $g=f+\gamma$. Moreover, in this case, $\delta'(\theta)=\gamma$ for all~$\theta$. It follows easily that we are in one of the two first situations described in the statement regarding $\sup_{q\in P_{\mathcal J}}\min (f(q),g(q))$.

Assume now, in addition to $\varphi^{(2)}\neq 0$, and that $\varphi^{(2)}$ and $\psi$ are not proportional, that is $\delta$ is strictly convex. Suppose that  $\delta'(0)\ge 0$. By strict convexity of $\delta$, $0$ is the unique $\theta\in [0,1]$ at which $\delta(\cdot)$ attains its infimum. Also,  as $\delta'(0)= \displaystyle \frac{\langle q^\psi_{\varphi^{(1)}}|\varphi^{(2)}\rangle}{\langle q^\psi_{\varphi^{(1)}}|\psi\rangle}$, one has $\sup_{q\in P_{\mathcal J}} f(q)=f(q^\psi_{\varphi^{(1)}})=\delta(0)= g(q^\psi_{\varphi^{(1)}})-\delta'(0)\le g(q^\psi_{\varphi^{(1)}})$ with equality if and only if $\delta'(0)=0$. In particular $\delta(0)=\sup_{q\in P_{\mathcal J}} \min (f(q),g(q))$ and the supremum is uniquely attained at $q=q^\psi_{\varphi^{(1)}}$. 

Suppose now that $\delta'(1)\le 0$. By strict convexity of $\delta$, $1$ is the unique $\theta\in [0,1]$ at which $\delta(\cdot)$ attains its infimum. Also, as $\delta'(1)=\displaystyle \frac{\langle q^\psi_{\varphi^{(1)}+ \varphi^{(2)}}|\varphi^{(2)}\rangle}{\langle q^\psi_{\varphi^{(1)}+ \varphi^{(2)}}|\psi\rangle}\le 0$, one has  $\sup_{q\in P_{\mathcal J}} g(q)=g(q^\psi_{\varphi^{(1)}+ \varphi^{(2)}})=\delta(1)= f(q^\psi_{\varphi^{(1)}+ \varphi^{(2)}})+\delta'(1)\le f(q^\psi_{\varphi^{(1)}+ \varphi^{(2)}})$ with equality if and only if $\delta'(1)=0$. In particular $\delta(1)=\sup_{q\in P_{\mathcal J}} \min (f(q),g(q))$, and the supremum is uniquely attained at $q=q^\psi_{\varphi^{(1)}+ \varphi^{(2)}}$.

Finally, suppose that $\delta'(0)<0<\delta'(1)$. There is a unique $\theta\in (0,1)$ at which $\delta$ attains its infimum. Let $q\in P_{\mathcal J} $ at which the  continuous function $\min (f(\cdot),g(\cdot))$ attains its maximum. 

Suppose that $f(q)<g(q)$, that is $\langle q| \varphi^{(2)}\rangle >0$. Since we assumed that $\displaystyle \delta'(0)=\frac{\langle q^\psi_{\varphi^{(1)}}|\varphi^{(2)}\rangle}{\langle q^\psi_{\varphi^{(1)}}|\psi\rangle}<0$, that is $\langle q^\psi_{\varphi^{(1)}}|\varphi^{(2)}\rangle<0$, one has $q\neq q^\psi_{\varphi^{(1)}}$, and $f(q)<f( q^\psi_{\varphi^{(1)}})=\delta(0)$. Consider the unique $\lambda\in (0,1)$ such that $\langle \lambda q^\psi_{\varphi^{(1)}}+(1-\lambda)q|\varphi^{(2)}\rangle=0$ and set $q(\lambda)=\lambda q^\psi_{\varphi^{(1)}}+(1-\lambda)q$. The fact that $f(q)<f( q^\psi_{\varphi^{(1)}})$ implies that  
\begin{align*}
f(q)=\frac{h(q)+\langle q|\varphi^{(1)}\rangle}{\langle q|\psi\rangle}&<\frac{ \lambda \big [h(q^\psi_{\varphi^{(1)}})+\langle q^\psi_{\varphi^{(1)}}|\varphi^{(1)}\rangle\big ]+(1-\lambda) \big [h(q)+\langle q|\varphi^{(1)}\rangle\big] }{\lambda \langle q^\psi_{\varphi^{(1)}}|\psi\rangle+(1-\lambda)\langle q|\psi\rangle}\\
&<\frac{h(q(\lambda))+\langle q(\lambda)|\varphi^{(1)}\rangle}{\langle q(\lambda)|\psi\rangle}=f(q(\lambda)).
\end{align*}
Moreover, $f(q(\lambda))=g(q(\lambda))$ by our choice of $\lambda$. This contradicts that $\min (f(\cdot),g(\cdot))$ attains its maximum at $q$. 

If $f(q)>g(q)$, that is $\langle q| \varphi^{(2)}\rangle <0$, we have $q\neq  q^\psi_{\varphi^{(1)}+\varphi^{(1)}}$ since we assumed that $\delta'(1)=\displaystyle \frac{\langle q^\psi_{\varphi^{(1)}+\varphi^{(2)}}|\varphi^{(2)}\rangle}{\langle q^\psi_{\varphi^{(1)}+\varphi^{(2)}}|\psi\rangle}>0$, that is $\langle q^\psi_{\varphi^{(1)}+\varphi^{(2)}}|\varphi^{(2)}\rangle>0$. In particular $g(q)<g(q^\psi_{\varphi^{(1)}+\varphi^{(2)}})=\delta(1)$. Consider the unique $\lambda\in (0,1)$ such that $\langle \lambda q^\psi_{\varphi^{(1)}+\varphi^{(2)}}+(1-\lambda)q|\varphi^{(2)}\rangle=0$ and set $q(\lambda)= \lambda q^\psi_{\varphi^{(1)}+\varphi^{(2)}}+(1-\lambda)q$. One has 
\begin{align*}
g(q)&<\frac{ \lambda \big [h(q^\psi_{\varphi^{(1)}+\varphi^{(2)}})+\langle q^\psi_{\varphi^{(1)}+\varphi^{(2)}}|\varphi^{(1)}+\varphi^{(2)}\rangle \big]+(1-\lambda)\big[h(q)+\langle q|\varphi^{(1)}+\varphi^{(2)}\rangle\big ]}{\lambda \langle q^\psi_{\varphi^{(1)}+\varphi^{(2)}}|\psi\rangle+(1-\lambda)\langle q|\psi\rangle}\\
&<\frac{h(q(\lambda))+\langle q(\lambda)|\varphi^{(1)}+\varphi^{(2)}\rangle}{\langle q(\lambda)|\psi\rangle}=g(q(\lambda)),
\end{align*}
and $g(q(\lambda))=f(q(\lambda))$, providing a new contradiction.  

Thus, one has $f(q)=g(q)$, that is $\langle q| \varphi^{(2)}\rangle =0$, a constraint under which we have to optimize $f$ (or equivalently $g$). We note that the supremum of $f$ under the constraint $\langle q| \varphi^{(2)}\rangle =0$ cannot be attained at a point $q$ in the boundary of $P_{\mathcal J}$ for if it was the case, considering a perturbation $q(\epsilon)$ as in Section~\ref{qepsion} would increase $f(q)$ by a positive value of order of magnitude $\epsilon\log(1/\epsilon)$ coming from the Shannon entropy when $\epsilon>0$ is small enough. This observation  make it possible to apply the Lagrange multipliers  method and get that the maximal value $\delta$ is necessarily attained at $q$ such that for some $\theta\in\mathbb{R}$ one has $\log(q_j)=-\delta\psi_j+\varphi^{(1)}_j+\theta \varphi^{(2)}_j$ for all $j\in\mathcal J$, with the relation $\delta=\delta(\theta)$ due to the constraint $\sum_{j\in\mathcal J}q_j=1$. The constraint $\langle q| \varphi^{(2)}\rangle =0$ means that $\delta'(\theta)=0$, which holds only at the unique $\theta\in [0,1]$ at which $\delta(\cdot)$ attains its infimum. Hence $q=q^\psi_{\varphi^{(1)}+\theta \varphi^{(2)}}$. 
\end{proof}

\subsection{Proof of Theorem~\ref{main2}(1)} Without loss of generality we assume that $\#\mathcal I^{\mathcal{D}}_d\ge 2$, for otherwise we can assume that we work in dimension $d-1$.

Define $\varphi^{(1),d}=0$, $\varphi^{(2),d}=(\log\mathbb{E}(N^{\mathcal{D}}_{d,j}))_{j\in\mathcal I^{\mathcal{D}}_d}$, and recursively for $1\le r\le d-1$, $\varphi^{(1),r}=\sum_{r'=r+1}^d -\delta_{r'}\chi_{r'}$, and $\varphi^{(2),r}=(\log\mathbb{E}(N^{\mathcal{D}}_{r,j}))_{j\in\mathcal I^{\mathcal{D}}_r}$. By definition of the numbers $\delta_r$, $1\le r\le d$, using the notation of  Lemma~\ref{lem1}, for each $1\le r\le d$ one has  $\delta_r=\sup_{q\in P_{\mathcal I^{\mathcal{D}}_r}}\min (f(q),g(q))$ with $\varphi^{(1)}=\varphi^{(1),r}$, $\varphi^{(2)}=\varphi^{(2),r}$ and $\psi=\chi_r$, also denoted $\psi_r$. We set $(f_r,g_r)=(f,g)$. Also, we write $\widetilde h_r$ for $\widetilde h^{\mathcal D}_r$. 

\begin{lemma}\label{lem2}$\ $
\begin{itemize}
\item[$(i)$] $\delta_1=\delta_1(1)$, and $\delta'_1(1)\le  0$ with equality only if $K_\omega=K$ almost surely.
\item[$(ii)$] $\delta_d>0$ and  $\delta_{r'}\ge 0$ for all $1\le r\le d-1$.  Also, for $1\le r\le d$, if $\theta\in[0,1]$ is such that $\delta_r=\delta_r(\theta)$, then $\widetilde h_r(q^{\psi_r}_{\varphi^{(1),r}+\theta \varphi^{(2),r}})>0$. 
\item [$(iii)$] If $2\le r\le d$ and  $\delta_r=\delta_r(1)$,  then $\delta_{r'}=\delta_{r'}(1)=0$ for all $1\le r'\le r-1$. Moreover, with the above notation, for all $1\le r'\le r$, one has $\delta_{r'}=\sup_{q\in \mathcal I^{\mathcal{D}}_{r'}} \min (f_{r'}(q),g_{r'}(q))=g_{r'}(q^{\psi_{r'}}_{\varphi^{(1),r'}+\varphi^{(2),r'}})$, and $ \widetilde h_{r'}(q^{\psi_{r'}}_{\varphi^{(1),r'}+\varphi^{(2),r'}})\le h(q^{\psi_{r'}}_{\varphi^{(1),r'}+\varphi^{(2),r'}})$. 
\end{itemize}
\end{lemma}

\begin{proof} $(i)$ Since $\varphi^{(2),1}=(\log\mathbb{E}(N^{\mathcal{D}}_{1,j}))_{j\in\mathcal  I^{\mathcal{D}}_1}=(\log\mathbb{P}(c_i=1))_{i\in\mathcal I}$, the components of $\varphi^{(2)}=\varphi^{(2),1}$ are non positive, so in this case $\min (f_1,g_1)=g_1$ and $\delta_1=\delta_1(1)=\sup_{q\in P_{\mathcal I}} g_1(q)=g_1(q^{\psi_{1}}_{\varphi^{(1),1}+\varphi^{(2),1}})$. The properties of $\delta'(1)$ follow from \eqref{deltaprime}.

\noindent
$(ii)$ Fix $1\le r\le d$ and $\theta\in [0,1]$. If $r=d$, one has 
$$
\sum_{i\in \mathcal I^{\mathcal{D}}_{d}}\mathbb{E}(N^{\mathcal{D}}_{d,j})^\theta |a_{i,d}|^{\delta_{d}(\theta)}=1.
$$
Since the $|a_{i,d}|$ are smaller than 1, and by superadditivity of $x\ge 0\mapsto x^\theta$ one has 
$$
\sum_{i\in \mathcal I^{\mathcal{D}}_{d}}\mathbb{E}(N^{\mathcal{D}}_{d,j})^\theta
\begin{cases}
=\sum_{i\in \mathcal I^{\mathcal{D}}_{d}}\mathbb{E}(N^{\mathcal{D}}_{d,i})\Big )=\mathbb{E}(\#\mathcal I_\omega)>1&\text{if }\theta=1\\
>\Big (\sum_{i\in \mathcal I^{\mathcal{D}}_{d}}\mathbb{E}(N^{\mathcal{D}}_{d,i})\Big )^\theta=(\mathbb{E}(\#\mathcal I_\omega))^\theta\ge 1&\text{otherwise},
\end{cases}$$
it is necessary that $\delta_d(\theta)>0$. Hence $\delta_d=\min_{\theta'\in[0,1]} \delta_d(\theta')>0$. 

Now suppose that $1\le r\le d-1$. By definition,
\begin{equation}\label{defdeltar}
\sum_{j\in \mathcal I^{\mathcal{D}}_{r}}\mathbb{E}(N^{\mathcal{D}}_{r,j})^\theta |a_{j,r}|^{\delta_{r}(\theta)} \prod_{r'=r+1}^d|a_{j,r'}|^{\delta_{r'}}=1.
\end{equation}
Moreover, (recall Remark~\ref{rem1.8}) using that $|a_{j,r'}|=|a_{i,r'}|$ for all $i\in \mathcal I^{\mathcal{D}}_{r+1}$, $j\in \Pi_{r,r+1}^{-1}(\{i\})$ and $r'\ge r+1$, as well as the superadditivity of $x\ge 0\mapsto x^\theta$ again, we can get
\begin{align*}
\sum_{j\in \mathcal I^{\mathcal{D}}_{r}}\mathbb{E}(N^{\mathcal{D}}_{r,j})^\theta \prod_{r'=r+1}^d|a_{j,r'}|^{\delta_{r'}}&=\sum_{i\in \mathcal I^{\mathcal{D}}_{r+1}}\sum_{j\in\Pi_{r-1,r}^{-1}(\{i\})}\mathbb{E}(N^{\mathcal{D}}_{r,j})^\theta \prod_{r'=r+1}^d|a_{i,r'}|^{\delta_{r'}}\\
&\ge \sum_{i\in \mathcal I^{\mathcal{D}}_{r+1}}\Big (\sum_{j\in\Pi_{r,r+1}^{-1}(\{i\})}\mathbb{E}(N^{\mathcal{D}}_{r,j})\Big)^\theta \prod_{r'=r+1}^d|a_{i,r'}|^{\delta_{r'}}\\
&= \sum_{i\in \mathcal I^{\mathcal{D}}_{r}}\mathbb{E}(N^{\mathcal{D}}_{r,i})^\theta|a_{i,r+1}|^{\delta_{r+1}}\prod_{r'=r+2}^d|a_{i,r'}|^{\delta_{r'}}\\
&\ge \sum_{i\in \mathcal I^{\mathcal{D}}_{r}}\mathbb{E}(N^{\mathcal{D}}_{r+1,i})^\theta |a_{i,r+1}|^{\delta_{r+1}(\theta)}\prod_{r'=r+2}^d|a_{i,r'}|^{\delta_{r'}}=1,
\end{align*}
where in the last line we used that $\delta_{r+1}\le \delta_{r+1}(\theta)$ and the  $|a_{i,r+1}|$ are less than 1. It then follows from \eqref{defdeltar} that $\delta_{r}(\theta)\ge 0$; hence $\delta_r\ge 0$. 

Now fix $\theta_r\in[0,1]$ such that $\delta_r=\delta_r(\theta_r)$.  To see that $\widetilde h_r(q^{\psi_{r}}_{\varphi^{(1),r}+\theta_r \varphi^{(2),r}})>0$, first note that due to \eqref{deltaprime}, the sign of $\langle q^{\psi_{r}}_{\varphi^{(1),r}+\theta_r \varphi^{(2),r}}|\varphi^{(2),r}\rangle $ is given by that of $\delta_r'(\theta_r)$.  Moreover, by Lemma~\ref{lem1}, $\delta_r'(\theta_r)=0$ if $\theta_r\in (0,1)$,  $\delta_r'(\theta_r)\ge 0$ if $\theta_r= 0$, and $\delta_r'(\theta_r)\le 0$ if $\theta_r=1$. Consequently, if $\theta_r\in [0,1)$, one has $\widetilde h_r(q^{\psi_{r}}_{\varphi^{(1),r}+\theta_r \varphi^{(2),r}})= h_r(q^{\psi_{r}}_{\varphi^{(1),r}+\theta_r \varphi^{(2),r}})+ \langle q^{\psi_{r}}_{\varphi^{(1),r}+\theta_r \varphi^{(2),r}}|\varphi^{(2),r}\rangle \ge h_r(q^{\psi_{r}}_{\varphi^{(1),r}+\theta_r \varphi^{(2),r}})>0$. We only have to consider the case $\theta_r=1$. In this case,  we notice that 
\begin{align*}
\delta_r(1)&=\displaystyle \frac{h_r(q^{\psi_{r}}_{\varphi^{(1),r}+\varphi^{(2),r}})+  \langle q^{\psi_{r}}_{\varphi^{(1),r}+ \varphi^{(2),r}}|\varphi^{(1),r}+\varphi^{(2),r}\rangle}{ \langle q^{\psi_{r}}_{\varphi^{(1),r}+ \varphi^{(2),r}}|\psi_r\rangle}\\
&= \frac{\widetilde h_r(q^{\psi_{r}}_{\varphi^{(1),r}+\varphi^{(2),r}})+ \langle q^{\psi_{r}}_{\varphi^{(1),r}+ \varphi^{(2),r}}|\varphi^{(1),r}\rangle}{ \langle q^{\psi_{r}}_{\varphi^{(1),r}+ \varphi^{(2),r}}|\psi_r\rangle}.
\end{align*}
Moreover, $\langle q^{\psi_{r}}_{\varphi^{(1),r}+ \varphi^{(2),r}}|\varphi^{(1),r}\rangle=-\sum_{r'=r+1}^d\delta_{r'}\langle q^{\psi_{r}}_{\varphi^{(1),r}+ \varphi^{(2),r}}|\psi_{r'}\rangle$. This number, which equals 0 when $r=d$, is negative for all $1\le r\le d-1$, since $\delta_d>0$. Since $\delta_r\ge 0$ for $1\le r\le d-1$, we deduce from what precedes that for all $1\le r\le d$, if $\theta_r=1$, then 
$$
\widetilde h_r(q^{\psi_{r}}_{\varphi^{(1),r}+\varphi^{(2),r}})= \delta_r \langle q^{\psi_{r}}_{\varphi^{(1),r}+ \varphi^{(2),r}}|\psi_r\rangle+\sum_{r'=r+1}^d\delta_{r'}\langle q^{\psi_{r}}_{\varphi^{(1),r}+ \varphi^{(2),r}}|\psi_{r'}\rangle>0.
$$

\noindent
$(iii)$ Suppose that $2\le r\le d$ and  $\delta_r=\delta_r(1)$. According to Lemma~\ref{lem1}, this means that $\delta'_r(1)\le 0$.  Recall that 
$$
\sum_{i\in \mathcal I^{\mathcal{D}}_r}\mathbb{E}(N^{\mathcal{D}}_{r,i}) |a_{i,r}|^{\delta_r(1)}\prod_{r'=r+1}^d|a_{i,r'}|^{\delta_{r'}}=1.
$$
and since $\delta_r=\delta_r(1)$, for all $\theta\in[0,1]$ one has
$$
\sum_{j\in \mathcal I^{\mathcal{D}}_{r-1}}\mathbb{E}(N^{\mathcal{D}}_{r-1,j})^\theta |a_{j,r-1}|^{\delta_{r-1}(\theta)} |a_{j,r}|^{\delta_r(1)}\prod_{r'=r+1}^d|a_{j,r'}|^{\delta_{r'}}=1.
$$
Using again that for all $i\in  \mathcal I^{\mathcal{D}}_{r}$ one has $\mathbb{E}(N^{\mathcal{D}}_{r,i})=\sum_{j\in \Pi_{r-1,r}^{-1}(\{i\})}\mathbb{E}(N^{\mathcal{D}}_{r-1,j})$, and $|a_{j,r'}|=|a_{i,r'}|$ for all $j\in \Pi_{r-1,r}^{-1}(\{i\})$ and $r'\ge r$, we can get that $\delta_{r-1}(1)=0$. Moreover, $\delta_{r-1}'(1)$ is of the sign of $\sum_{j\in \mathcal I^{\mathcal{D}}_{r-1}}\mathbb{E}(N^{\mathcal{D}}_{r-1,j}) \log(\mathbb{E}(N^{\mathcal{D}}_{r-1,j})) \cdot |a_{j,r-1}|^{\delta_{r-1}(1)} |a_{j,r}|^{\delta_r(1)}\prod_{r'=r+1}^d|a_{j,r'}|^{\delta_{r'}}$, due to \eqref{deltaprime} and the fact that $\langle q_{\varphi^{(1),r}+ \varphi^{(2),r}}|\psi_r\rangle >0$. Using the superadditivity of the logarithm, we get  that for all $i\in  \mathcal I^{\mathcal{D}}_{r}$, $\mathbb{E}(N^{\mathcal{D}}_{r,i})\log (\mathbb{E}(N^{\mathcal{D}}_{r,i}))\ge \sum_{j\in \Pi_{r-1,r}^{-1}(\{i\})}\mathbb{E}(N^{\mathcal{D}}_{r-1,j})\log(\mathbb{E}(N^{\mathcal{D}}_{r-1,j}))$. Hence, using  that $|a_{j,r'}|=|a_{i,r'}|$ for all $j\in \Pi_{r-1,r}^{-1}(\{i\})$ and $r'\ge r$ again, as well as  the fact that $\delta_r'(1)\le 0$ and $\delta_r'(1)$ is of the same sign as  $\sum_{i\in \mathcal I^{\mathcal{D}}_{r}}\mathbb{E}(N^{\mathcal{D}}_{r,i}) \log(\mathbb{E}(N^{\mathcal{D}}_{r,i})) \times |a_{i,r}|^{\delta_r(1)}\prod_{r'=r+1}^d|a_{i,r'}|^{\delta_{r'}}$ we obtain that $\delta_{r-1}'(1)\le 0$. Consequently $0=\delta_{r-1}=\delta_{r-1}(1)=g_{r-1}(q_{\varphi^{(1),r-1}+\varphi^{(2),r-1}})$.  A descending recursion, together with the definition of $\widetilde h_{r'}$ then yields the desired conclusion. 
\end{proof}

For $(q_r)_{r=1}^d\in \prod_{r=1}^d P_{\mathcal I^{\mathcal{D}}_r}$ and $1\le r\le d$ we denote $\Delta(\mathcal{D},(q_1,\ldots,q_d),r)$ by $\Delta_d ((q_1,\ldots,q_d),r)$, and more generally, for all $1\le r\le d$ and $1\le r\le r'$,  we set  
$$
\Delta_r((q_1,\ldots,q_r),r')=\sum_{r''=1}^{r'} \alpha_{r''}(q_1,\ldots,q_{r''})\widetilde h^{\mathcal{D}_{r''}}(q_{r''})+ \sum_{r''=r'+1}^{r} \alpha_{r''}(q_1,\ldots,q_{r''})h(q_{r''}).
$$

Due to Therorem~\ref{main theorem}, it is enough to establish the following claim. 

\noindent
\textbf{Claim:} $\sum_{r=1}^d\delta_r= M:=\sup_{(q_1,\ldots,q_d)\in \prod_{r=1}^d P_{\mathcal I^{\mathcal{D}}_r}}\min_{1\le r\le d} \Delta_d((q_1,\ldots,q_d),r)$, and the supremum is attained at a point $(q_1,\ldots,q_d)$ for which $\widetilde h^{\mathcal{D}}_{r}(q_{r})>0$ for all $1\le r\le d$. Specifically, setting  $\delta_{d+1}=0$ and $r_0=\max\{1\le r\le d:\, \delta_r=\delta_r(1)\}$ (recall that $\delta_1=\delta_1(1)$ by Lemma~\ref{lem1}$(i)$), then either $r_0=d$ and $M=\delta_d$, or $r_0\le d-1$ and for all $r_0\le r\le d-1$, one has 
\begin{align}\label{MAX}
M=\sum_{r'=r+1}^d\delta_{r'}+ &\sup_{\boldsymbol{q}_{r}\in \prod_{r'=1}^r P_{\mathcal I^{\mathcal{D}}_{r'}}}&\min_{1\le r'\le r}\Delta_{r}(\boldsymbol{q}_{r},r')+\sum_{r'=1}^{r}\alpha_{r'}(\boldsymbol{q}_{r'})\varphi^{(1),r}(q_{r'}),
\end{align}
as well as $M=\sum_{r=1}^d\delta_r$, with $\delta_r=0$ for all $1\le r\le r_0-1$. 

Let us establish the previous facts. 

\noindent
\textbf{Case  $r_0=d$.} For all $\boldsymbol{q}_d=(q_1,\ldots,q_d)\in \prod_{r=1}^d P_{\mathcal I^{\mathcal{D}}_{r}}$ we can write 
\begin{align*}
\Delta_d (\boldsymbol{q}_d,d)&=\sum_{r=1}^{d} \alpha_{r}(\boldsymbol{q}_r)\widetilde h^{\mathcal{D}_{r}}(q_{r})\\
&=\sum_{r=1}^{d} \alpha_{r}(\boldsymbol{q}_r)(h(q_{r})+\varphi^{(2),r}(q_r))\\
&=\Delta_{d-1} (\boldsymbol{q}_{d-1},d-1) + \alpha_{d}(\boldsymbol{q}_d)\psi_d(q_d)\frac{h(q_{d})+(\varphi^{(1),d}+\varphi^{(2),d})(q_d)}{\psi_d(q_d)}
\end{align*}
(recall that $\varphi^{(1),d}=0$). Moreover, 
$$
\alpha_{d}(\boldsymbol{q}_d)\psi_d(q_d)=1-\sum_{r=1}^{d-1} \alpha_r(\boldsymbol{q}_r)\psi_d(q_r). 
$$
Consequently, our assumption $\delta_d=\delta_d(1)$ meaning  that $\delta_d=\sup_{q_d\in P_{\mathcal I^{\mathcal D}_d}} \frac{h(q_{d})+(\varphi^{(1),d}+\varphi^{(2),d})(q_d)}{\psi_d(q_d)}$, with the supremum attained at $q^{\psi_d}_{\varphi^{(1),d}+\varphi^{(2),d}}$, one has 
$$
\sup_{\boldsymbol{q}_d\in \prod_{r=1}^d P_{\mathcal I^{\mathcal{D}}_{r}}}\Delta_d (\boldsymbol{q}_d,d)=\delta_d+\sup_{\boldsymbol{q}_{d-1}\in \prod_{r=1}^{d-1} P_{\mathcal I^{\mathcal{D}}_{r}}}\Delta_{d-1} (\boldsymbol{q}_{d-1},d-1)-\sum_{r=1}^{d-1} \alpha_r(q_1,\ldots,q_{r}) \delta_d \psi_d(q_r).
$$

Writing (with the convention $\Delta_{0} (\boldsymbol{q}_{0},0)=0$)
$$
\Delta_{d-1} (\boldsymbol{q}_{d-1},d-1)=\Delta_{d-2} (\boldsymbol{q}_{d-2},d-2)+\alpha_{d-1}(\boldsymbol{q}_{d-1})\psi_{d-1}(q_{d-1})\frac{h(q_{d-1})+\varphi^{(2),d-1}(q_{d-1})}{\psi_{d-1}(q_{d-1})},
$$
and remembering that $\varphi^{(1),d-1}(q_{d-1})=-\delta_d\psi^{d}(q_{d-1})$, we get 
\begin{align*}
&\Delta_{d-1} (\boldsymbol{q}_{d-1},d-1)-\sum_{r=1}^{d-1} \alpha_r(\boldsymbol{q}_{r}) \delta_d \psi_d(q_r)\\
&=\Delta_{d-2} (\boldsymbol{q}_{d-2},d-2)-\sum_{r=1}^{d-2} \alpha_r(\boldsymbol{q}_{r}) \delta_d \psi_d(q_r)\\
&\quad\quad\quad\quad\quad\quad\quad\quad\quad\quad+\alpha_{d-1}(\boldsymbol{q}_{d-1})\psi_{d-1}(q_{d-1})\frac{h(q_{d-1})+(\varphi^{(1),d-1}+\varphi^{(2),d-1})(q_{d-1})}{\psi_{d-1}(q_{d-1})}\\
&=\Delta_{d-2} (\boldsymbol{q}_{d-2},d-2)-\sum_{r=1}^{d-2} \alpha_r(\boldsymbol{q}_{r}) \delta_d \psi_d(q_r)\\
&\quad\quad\quad\quad\quad\quad\quad\quad\quad\quad+\Big (1-\sum_{r=1}^{d-2} \alpha_r(\boldsymbol{q}_{r}) \psi_{d-1}(q_r)\Big) \frac{h(q_{d-1})+(\varphi^{(1),d-1}+\varphi^{(2),d-1})(q_{d-1})}{\psi_{d-1}(q_{d-1})}.
\end{align*}
By Lemma~\ref{lem2}$(iii)$, $\delta_{d-1}=\sup_{q_{d-1}\in P_{\mathcal I_{d-1}}}\frac{h(q_{d-1})+(\varphi^{(1),d-1}+\varphi^{(2),d-1})(q_{d-1})}{\psi_{d-1}(q_{d-1})}=0$ and it is attained at $q^{\psi_{d-1}}_{\varphi^{(1),d-1}+\varphi^{(2),d-1}}$. It thus follows from a recursion and  Lemma~\ref{lem2}$(iii)$ that 
$$
\sup_{\boldsymbol{q}_{d}\in \prod_{r=1}^d P_{\mathcal I^{\mathcal{D}}_{r}}}\Delta_d (\boldsymbol{q}_{d},d)=  \Delta_d \big ((q^{\psi_r}_{\varphi^{(1),r}+\varphi^{(2),r}})_{r=1}^d,d\big ),
$$
as well as $\delta_r=\delta_r(1)$ and $\widetilde h^{\mathcal{D}}_r(q^{\psi_r}_{\varphi^{(1),r}+\varphi^{(2),r}})\le h(q^{\psi_r}_{\varphi^{(1),r}+\varphi^{(2),r}})$ for all $1\le r\le d$, with $\delta_r=0$ for all $1\le r\le d-1$, while Lemma~\ref{lem2}$(ii)$ implies that $\widetilde h^{\mathcal{D}}_r(q^{\psi_r}_{\varphi^{(1),r}+\varphi^{(2),r}})>0$ for all $1\le r\le d$. The fact that $\widetilde h^{\mathcal{D}}_r(q^{\psi_r}_{\varphi^{(1),r}+\varphi^{(2),r}})\le h(q^{\psi_r}_{\varphi^{(1),r}+\varphi^{(2),r}})$ for all $1\le r\le d$ implies that $ \Delta_d \big ((q^{\psi_r}_{\varphi^{(1),r}+\varphi^{(2),r}})_{r=1}^d,d\big )=\min_{1\le r\le d}  \Delta_d \big ((q^{\psi_r}_{\varphi^{(1),r}+\varphi^{(2),r}})_{r=1}^d,r\big )$.  Consequently, $M=\Delta_d \big ((q^{\psi_r}_{\varphi^{(1),r}+\varphi^{(2),r}})_{r=1}^d,d\big )$.

\smallskip

\noindent
\textbf{Case $r_0\le d-1$.} In this case $\delta_d=\sup_{q_d\in P_{\mathcal I_d}}\frac{\min \big (h(q_{d})+\varphi^{(1),d}(q_d), h(q_{d})+(\varphi^{(1),d}+\varphi^{(2),d})(q_d)\big )}{\psi_d(q_d)}=\delta_d(\theta_d)$ with $\theta_d\in[0,1)$, and $\delta_d$ is attained at $q^{\psi_d}_{\varphi^{(1),d}+\theta_d \varphi^{(2),d}}$ at which $\varphi^{(2),d}$ is non negative.  Also, note that for all $\boldsymbol{q}_d=(q_1,\ldots,q_d)\in \prod_{r=1}^d P_{\mathcal I^{\mathcal{D}}_{r}}$ and $1\le r\le d-1$, one has
\begin{align*}
\Delta_d(\boldsymbol{q}_d,r)&=\Delta_{d-1}(\boldsymbol{q}_{d-1},r) + \alpha_{d}(\boldsymbol{q}_d)\psi_d(q_d)\frac{h(q_{d})+\varphi^{(1),d}(q_d)}{\psi_d(q_d)}\\
&=\Delta_{d-1}(\boldsymbol{q}_{d-1},r) + \Big (1-\sum_{r=1}^{d-1} \alpha_r(\boldsymbol{q}_r)\psi_d(q_r)\Big)\frac{h(q_{d})+\varphi^{(1),d}(q_d)}{\psi_d(q_d)}
\end{align*}
and recall that 
$$
\Delta_d(\boldsymbol{q}_d,d)=\Delta_{d-1}(\boldsymbol{q}_{d-1},d-1)+ \Big (1-\sum_{r=1}^{d-1} \alpha_r(\boldsymbol{q}_r)\psi_d(q_r)\Big)\frac{h(q_{d})+(\varphi^{(1),d}+\varphi^{(2),d})(q_d)}{\psi_d(q_d)}.
$$
It follows that 
$$
\min_{1\le r\le d} \Delta_d(\boldsymbol{q}_d,r)\le \min_{1\le r\le d-1} \Delta_{d-1}(\boldsymbol{q}_{d-1},r)  +\Big (1-\sum_{r=1}^{d-1} \alpha_r(\boldsymbol{q}_r)\psi_d(q_r)\Big) \delta_d,
$$
with equality if $q_d=q^{\psi_d}_{\varphi^{(1),d}+\theta_d \varphi^{(2),d}}$. Consequently,
\begin{align*}
M&=\sup_{\boldsymbol{q}_{d-1}\in \prod_{r=1}^{d-1} P_{\mathcal I^{\mathcal{D}}_{r}}}\min_{1\le r\le d-1} \Delta_{d-1}(\boldsymbol{q}_{d-1},r) + \Big (1-\sum_{r=1}^{d-1} \alpha_r(\boldsymbol{q}_r)\psi_d(q_r)\Big) \delta_d\\
&=\delta_d+\sup_{\boldsymbol{q}_{d-1}\in \prod_{r=1}^{d-1} P_{\mathcal I^{\mathcal{D}}_{r}}}\min_{1\le r\le d-1} \Delta_{d-1}(\boldsymbol{q}_{d-1},r) -\sum_{r=1}^{d-1} \alpha_r(\boldsymbol{q}_r)\delta_d\psi_d(q_r)\\
&=\delta_d+\sup_{\boldsymbol{q}_{d-1}\in \prod_{r=1}^{d-1} P_{\mathcal I^{\mathcal{D}}_{r}}}\min_{1\le r\le d-1} \Delta_{d-1}(\boldsymbol{q}_{d-1},r) +\sum_{r=1}^{d-1} \alpha_r(\boldsymbol{q}_r)\varphi^{(1),d-1}(q_r).
\end{align*}
This proves \eqref{MAX} for $r=d-1$. 

Suppose that it has been proven for some $r_0<r\le d-1$. We can reproduce the previous argument. Since $r>r_0$, one has $\delta_{r}=\sup_{q_r\in P_{\mathcal I_d}}\frac{\min \big (h(q_{r})+\varphi^{(1),r}(q_r), h(q_{r})+(\varphi^{(1),r}+\varphi^{(2),r})(q_r)\big )}{\psi_d(q_r)}=\delta_r(\theta_r)$ with $\theta_r\in[0,1)$, and $\delta_r$ is attained at $q^{\psi_r}_{\varphi^{(1),d}+\theta_r \varphi^{(2),r}}$ at which $\varphi^{(2),r}$ is non negative (that is $\widetilde h_r(q^{\psi_r}_{\varphi^{(1),d}+\theta_r \varphi^{(2),r}})\ge h(q^{\psi_r}_{\varphi^{(1),d}+\theta_r \varphi^{(2),r}})>0$).  Then, the same calculations and observation as above, as well as the fact that 
$\varphi^{(1),r-1}=\varphi^{(1),r}-\delta_r\psi_r$, yield that
\begin{align*}
&\sup_{\boldsymbol{q}_{r}\in \prod_{r'=1}^r P_{\mathcal I^{\mathcal{D}}_{r'}}}\min_{1\le r'\le r}\Delta_{r}(\boldsymbol{q}_{r},r')+\sum_{r'=1}^{r}\alpha_{r'}(\boldsymbol{q}_{r'})\varphi^{(1),r}(q_{r'})\\
&=\sup_{\boldsymbol{q}_{r-1}\in \prod_{r'=1}^{r-1} P_{\mathcal I^{\mathcal{D}}_{r'}}}\min_{1\le r'\le r-1} \Delta_{r-1}(\boldsymbol{q}_{r-1},r') +\sum_{r'=1}^{r-1}\alpha_{r'}(\boldsymbol{q}_{r'})\varphi^{(1),r}(q_{r'})+\Big (1-\sum_{r'=1}^{r-1} \alpha_{r'}(\boldsymbol{q}_{r'})\psi_r(q_{r'})\Big)\delta_r\\
&=\delta_r+\sup_{\boldsymbol{q}_{r-1}\in \prod_{r'=1}^{r-1} P_{\mathcal I^{\mathcal{D}}_{r'}}}\min_{1\le r'\le r-1} \Delta_{r-1}(\boldsymbol{q}_{r-1},r') +\sum_{r'=1}^{r-1}\alpha_{r'}(\boldsymbol{q}_{r'})\varphi^{(1),r-1}(q_{r'}).
\end{align*}
This implies that \eqref{MAX} holds for $r-1$. Hence \eqref{MAX} holds for all $r_0\le r\le d-1$.  

Finally, the term $\sup_{\boldsymbol{q}_{r_0}\in \prod_{r=1}^{r_0} P_{\mathcal I^{\mathcal{D}}_{r}}}\min_{1\le r\le r_0} \Delta_{r_0}(\boldsymbol{q}_{r_0},r) +\sum_{r=1}^{r_0}\alpha_{r}(\boldsymbol{q}_{r})\varphi^{(1),r_0}(q_{r})$  can be treated as the case $r_0=d$ to get thanks to Lemma~\ref{lem2}$(iii)$ that this supremum equals $\delta_{r_0}$, while $\delta_{r}=0$ for $1\le r\le r_0-1$ (note that this condition on $r$ may be empty), and $M=\sum_{r=r_0}^d\delta_r$. Also, due to Lemma~\ref{lem2}$(ii)$,  $M$ is attained at a unique point $(q^{\psi_r}_{\varphi^{(1),r}+\theta_r \varphi^{(2),r}})_{r=1}^d$ at which all the terms $\widetilde h_r(q^{\psi_r}_{\varphi^{(1),r}+\theta_r \varphi^{(2),r}})$ are positive. 

\subsection{Proof of Theorem~\ref{main2}(2)} This directly follows from Theorem~\ref{main theorem}(2) and the form taken by the $d$-uplet of vectors $\boldsymbol{q}=(q_1,\ldots,q_d)$ determined in the previous section, at which $\sup_{\boldsymbol{q'}}\min_{1\le r\le d}\Delta(\mathcal{D}, \boldsymbol{q'},r)$ is attained.

\section{Proof of Theorem~\ref{Minkowski-piK}}\label{dim2}
Here $K$ is a Bara\'nski carpet. We first cease to restrict the class of Mandelbrot measures to that considered in Section~\ref{IMM}. We recall the definition of Mandelbrot measures on $K_\omega$ in general, and provide estimates on their dimensions.   

\subsection{General Mandelbrot measures on $K_\omega$ and a variational principle for the lower bound for $\dim_H \pi^{\{1\}}(K_\omega)$} \label{dim2.1} Consider, simultaneously with $C=(c_i)_{i\in\mathcal I}$,  a random vector $W = (W_{i})_{i \in \mathcal{I}}$ taking values in  $\mathbb{R}_+^\mathcal{I}$ and satisfying the following properties: 
\begin{align*}
\mathbb{E} \Big (\sum_{i \in \mathcal{I}} W_{i}\Big )= 1,\ \mathbb{P} \Big(\sum\limits_{i \neq i'} W_{i} W_{i'} = 0\Big ) < 1,\ 
\left\{W_{i} > 0\right\} \subset \left\{c_{i} = 1\right\} \text{ a.s. }\forall \, i \in \mathcal{I}.
\end{align*}
The first property guaranties a mass conservation  in the mean in the process to follow, the second one ensures that the limit measure to be constructed is not a Dirac mass, while the third one ensures that its topological support is included in $\Sigma_\omega$. 

Let  $(C(v),W(v))_{v\in \mathcal{I}^*}$ be a sequence of independent copies of $(C,W)$ and  $(\Omega,\mathcal F,\mathbb P)$ the probability space over which these random variables are defined, and simply denote $(C(\boldsymbol{\epsilon}),W(\boldsymbol{\epsilon}))$ by $(C,W)$. In particular, almost surely, for all $v\in  \mathcal{I}^*$ and $i \in \mathcal{I}$, one has 
$
\left\{W_{i}(v) > 0 \right\} \subset \left\{c_{i}(v) = 1 \right\}.
$
The Mandelbrot measure $\nu$ associated with $(W(v))_{v\in \Sigma^*}$ is then formally defined as $\nu_{\boldsymbol{p}}$ was in Section~\ref{IMM} starting from \eqref{Qvw}. It is supported on $K_\omega$. Set
\[
H(W)=-\mathbb{E}\big (\sum_{i\in\mathcal I}W_i\log(W_i)\big ).
\]
It follows from \cite{KP76,Biggins77} that $\mathbb{P}(\mu\neq0)>0$ if and only if $H(W)>0$.  

Without loss of generality,  we continue to assume \eqref{murs} (where the set $\mathcal I(0,s)$ and $\mathcal I(1,s)$ are defined), with $d=2$. 
\begin{proposition}Suppose that $H(W)>0$.  Let $\mu=\pi_*\nu$ and $p=\pi_1\mathbb{E}(W)$. 

If $s\in \{0,1\}$ and $\sum_{i\in\mathcal I(1,s)} \mathbb{E}(W_{i})=1$ then, with probability 1, conditional on  $\{\nu\neq0\}$, ${\pi^{\{1\}}}_*\mu$ is concentrated on $\{s\}$. In particular, $\dim_H({\pi^{\{1\}}}_*\mu)=0$. 

If $\sum_{i\in\mathcal I(1,s)} \mathbb{E}(W_{i})<1$ for $s=0$ or $s=1$, then, with probability 1, conditional on $\{\nu\neq0\}$, for $\nu$-almost every $\boldsymbol{i}$, $\pi^{\{1\}}\circ\pi(\boldsymbol{i})$ is an interior point of the interval $\pi^{\{1\}}(f_{\boldsymbol{i}_{|n}}([0,1]^2))$ that we denote by $I_n(\pi^{\{1\}}\circ\pi(\boldsymbol{i}))$, and  
\[
\limsup_{n\to+\infty}\frac{\log({\pi^{\{1\}}}_*\mu(I_n(\pi^{\{1\}}\circ\pi(\boldsymbol{i})))}{\log(|I_n(\pi^{\{1\}}\circ\pi(\boldsymbol{i}))|)}\le \frac{\min (H(W),h(p))}{\sum_{j\in\mathcal I_1}p_j|\log(a_j)|};
\]
if, moreover, $\mathbb{E}(\sum_{i\in\mathcal I}W_i^q)<\infty$ for some $q>1$, then 
 \[
\liminf_{n\to+\infty}\frac{\log({\pi^{\{1\}}}_*\mu(I_n(\pi^{\{1\}}\circ\pi(\boldsymbol{i})))}{\log(|I_n(\pi^{\{1\}}\circ\pi(\boldsymbol{i}))|)}\ge \frac{\min (H(W),h(p))}{\sum_{j\in\mathcal I_1}p_j|\log(a_j)|},\]
where $a_j$ is defined as the common value of $a_i$ for $i\in \pi_1^{-1}(\{j\})$. Thus 
$$
\dim_H({\pi^{\{1\}}}_*\mu)\le \frac{\min (H(W),h(p))}{\sum_{j\in\mathcal I_1}p_j|\log(a_j)|},$$ 
with equality if $\mathbb{E}(\sum_{i\in\mathcal I}W_i^q)<\infty$ for some $q>1$.
\end{proposition}
\begin{proof} If $\sum_{i\in\mathcal I(1,s)} \mathbb{E}(W_{i})=1$ for some $s\in\{0,1\}$, it is easily seen that $\mu$ is supported on $\{s\}\times[0,1]$, hence ${\pi^{\{1\}}}_*\mu$ is supported on $\{s\}$. 

We now suppose that for $s\in\{0,1\}$ one has $\sum_{i\in\mathcal I(1,s)} \mathbb{E}(W_{i})<1$.  For each $n\in\mathbb{N}^+$, each point of $K\setminus \{1\}$ belongs to a unique semi-open to the right interval of the form $\pi^{\{1\}}(f_{\boldsymbol{i}_{|n}}([0,1)^2))$, where  $\boldsymbol{i}\in\mathcal {I}^{\mathbb{N}^+}$. We denote this interval by $I_n(x)$ and note also that $|I_n(x)|=a_{{i}_1}\cdots a_{{i}_n}$. 

It follows from \cite[Proposition 2.2]{BB25} and its proof that since for $s=0$ and $s=1$ one has $\sum_{i\in\mathcal I(1,s)} \mathbb{E}(W_{i})<1$,  for all $\boldsymbol{i}\in\mathcal {I}^{\mathbb{N}^+}$ and $n\in\mathbb{N}^+$,  ${\pi^{\{1\}}}_*\mu$ assigns 0 mass to the endpoints of $\pi^{\{1\}}(f_{\boldsymbol{i}_{|n}}([0,1]^2))$, and ${\pi^{\{1\}}}_*\mu(\pi^{\{1\}}(f_{\boldsymbol{i}_{|n}}([0,1)^2)))={\pi_1}_*\nu(\pi_1([\boldsymbol{i}_{|n}]))$ (here $\pi_1$ stands for the unique extension of $\pi_1$ as a 1-block factor map from $\mathcal I^n$ to $\mathcal I_1^n$ for all $n\in \mathbb N$ and from $\mathcal I^{\mathbb{N}^*}$ to  $(\mathcal I_1)^{\mathbb{N}^*}$). In particular, for $\nu$-almost every $\boldsymbol{i}$, one has 
$$
\frac{\log({\pi^{\{1\}}}_*\mu(I_n(\pi^{\{1\}}\circ\pi(\boldsymbol{i})))}{\log(|I_n(\pi^{\{1\}}\circ\pi(\boldsymbol{i})|)}=\frac{\log{\pi_1}_*\nu(\pi_1([\boldsymbol{i}_{|n}]))}{\log(a_{{i}_1}\cdots a_{{i}_n})}.
$$ 

The conclusion follows from the following facts. On one hand, \cite[Theorem 3.3]{ref2} and its proof yield that  with probability 1, conditional on  $\{\nu\neq0\}$, $\nu$-almost every $\boldsymbol{i}$, $\limsup_{n\to+\infty}\frac{\log{\pi_1}_*\nu(\pi_1([\boldsymbol{i}_{|n}]))}{-n}\le \min (H(W),h(p))$ and if, moreover, $\mathbb{E}(\sum_{i\in\mathcal I}W_i^q)<\infty$ for some $q>1$, then $\liminf_{n\to+\infty}\frac{\log{\pi_1}_*\nu(\pi_1([\boldsymbol{i}_{|n}]))}{-n}\ge \min (H(W),h(p))$. On the other hand, an application of the strong law of large numbers to the sequence of i.i.d. random variables $(X_k(\omega,\boldsymbol{i})=a_{\boldsymbol{i}_k})_{k\ge 1}$ with respect to the Peyri\`ere measure associated with $\nu$, namely the measure $\nu_\omega(\mathrm{d}\boldsymbol{i})\mathbb{P} (\mathrm{d}\omega)$ yields that with probability 1, conditional on  $\{\nu\neq0\}$, for $\nu$-almost every $\boldsymbol{i}$, $\lim_{n\to\infty} \frac{\log(a_{{i}_1}\cdots a_{{i}_n})}{-n}=\sum_{j\in\mathcal I_1}p_j|\log(a_j)|$. Moreover, the above controls of the upper and lower local dimensions of ${\pi^{\{1\}}}_*\mu$ imply the claims about the Hausdorff dimension of $\pi^{\{1\}}_*\mu$ (as shows a simple adaptation of~\cite[Section 4.3]{Pey}). 
\end{proof}

Now, note that given the probability vector $p=\pi_1\mathbb{E}(W)$, $H(W)$ is maximal for $W=W(p)=(p_{\pi_1(i)}\frac{\mathbf{1}_{\{c_i=1\}}}{\mathbb{E}(N^{(1)}_{\pi_1(i)})})_{i\in\mathcal{I}}$, and then $H(W(p))=h(p)+\sum_{j\in\mathcal{I}_1} p_j\log\mathbb{E}(N^{(1)}_j)$.  To see this we first use an observation similar to (3)$(a)$ in Section~\ref{obs}: the mapping
$$
\psi: q\in [0,1] \mapsto -\sum_{j\in\mathcal{I}_1}p_j\log \mathbb{E}\sum_{i\in\pi_1^{-1}(j)} \Big(\frac{W_i}{p_j}\Big )^q.
$$
is concave and satisfies $H(W)-h(p)=\psi'(1)\le \psi(1)-\psi(0)= \sum_{j\in\mathcal I_1} p_j\log \mathbb{E}(N_j^{(1)})$. Then, the inequality is not strict if and only if $q$ is affine, which yields $W=W(p)$ after writing that $\psi''$ must vanish and using Cauchy-Schwarz inequality. 

Moreover, $\sum_{i\in\mathcal I}\mathbb{E}(W_i(p)^q)<+\infty$ for all $q>1$. It follows from these facts and the previous proposition that 
\begin{align*}
&\sup\{{\pi^{\{1\}}}_*\mu: \, \mu \text{ is a non degenerate MM supported on $K_\omega$}\}\\
&=\sup\left\{\frac{\min(h(p)+\sum_{j\in\mathcal{I}_1} p_j\log\mathbb{E}(N^{(1)}_j),h(p))}{\sum_{j\in\mathcal I_1}p_j|\log(a_j)|}:\, p\in P_{\mathcal I_1}, \, h(p)+\sum_{j\in\mathcal{I}_1} p_j\log\mathbb{E}(N^{(1)}_j)>0\right\}.
\end{align*}

Moreover, this supremum is positive, as shows the choice of the branching measure for $\nu$, that is $W=\left(\frac{\mathbf{1}_{\{c_i=1\}}}{\mathbb{E}(\#\mathcal I_\omega)}\right)_{i\in\mathcal{I}}=W(p)$, where $p=\left (\frac{\mathbb{E}(N_j^{(1)})}{\mathbb{E}(\#\mathcal I_\omega)}\right)_{j\in\mathcal I_1}$, for which $h(p)+\sum_{j\in\mathcal{I}_1} p_j\log\mathbb{E}(N^{(1)}_j=\log \mathbb{E}(\#\mathcal I_\omega)>0$. Then, setting for all $j\in\mathcal I_1$, $\varphi^{(1)}_j=0$, $\varphi^{(2)}_j= \log(\mathbb{E}(N_j^{(1)})$ and $\psi_j=|\log(a_j)|$, Lemma~\ref{lem1} shows that the above supremum is the maximum of $\min f(p),g(p))$, and it equals $\min_{\theta\in[0,1]} \delta(\theta)$ with $\delta(\cdot)=t_1(\cdot)$ over $[0,1]$. If $\min_{\theta\in[0,1]} \delta(\theta)$ is attained at $\theta=1$, then $W$ must be equal to $\left(\frac{\mathbf{1}_{\{c_i(\omega)=1\}}}{\mathbb{E}(\#\mathcal I_\omega)}\right)_{i\in\mathcal{I}}$. If $\min_{\theta\in[0,1]} \delta(\theta)$ is attained at some $\theta\in [0,1]$ at which $\delta'(\theta)=0$, this corresponds to a unique $p$ for which $f(p)=g(p)$ so any choice of $W$ different from $W(p)$ yields a MM, which if non degenerate, projects on the $x$-axis to a measure with smaller Hausdorff dimension. Since $\delta$ is convex, the only case left is when  $\min_{\theta\in[0,1]} \delta(\theta)$ is attained at $\theta=0$ with $\delta'(\theta)>0$, which corresponds to $W(p)$ with $f(p)<g(p)$ and $\min_{\theta\in[0,1]} \delta(\theta)=f(p)$. In this case, set $W_\beta=\left(p_{\pi_{1}(i)}\frac{\mathbf{1}_{\{c_i=1\}}W_i^{(\beta)}}{\mathbb{E}(N^{(1)}_{\pi_{1}(i)})}\right)_{i\in\mathcal{I}}$, where for $\beta\neq 0$ the  $W_i^{(\beta)}$ are i.i.d and uniformly distributed over $[1-\beta,1+\beta]$. It is easily seen that if $\beta$ is close enough to 0, this yields another couple $(C,W^{(\beta)})$ for which the non degenerate associated MM $\mu_\beta$ fully supported on $K_\omega$, and such that $\dim_H {\pi^{\{1\}}}_*\mu_\beta=f(p)$.

\subsection{Upper bound for $\overline\dim_B \pi^{\{1\}}(K_\omega)$} Here we extend the argument provided for instance in~\cite{Fal} in the case that $a_i=\frac{1}{m}$ for some integer $m\ge 2$ (recall that a more elaborate calculation inspired by that argument as been developed in the proof of Lemma~\ref{second estimate}). 
For $\delta\in (0,1)$, let 
$$
E_\delta=\{\pi_1(\boldsymbol{i}_1\cdots\boldsymbol{i}_n): \, \boldsymbol{i}\in \mathcal{I}^{\mathbb{N}^+}, \, a_{\boldsymbol{i}_1}\cdots a_{\boldsymbol{i}_{n+1}}<\delta\le a_{\boldsymbol{i}_1}\cdots a_{\boldsymbol{i}_{n}} \};
$$ 
By definition, $\{[\boldsymbol{j}]\}_{\boldsymbol{j}\in E_\delta}$ is a partition of $\{\mathcal I_1\}^{\mathbb{N}^*}$ and one has almost surely 
\begin{equation}\label{covpiK}
\pi^{\{1\}}(K_\omega)\subset \bigcup_{\substack{\boldsymbol{j}\in E_\delta\\\exists \,\boldsymbol{i}\in \mathcal{I}^{\mathbb{N}^+}: \, \boldsymbol{j}=\pi_1(\boldsymbol{i}),\, [\boldsymbol{i}]\cap \Sigma_\omega\neq\emptyset}}  \pi^{\{1\}}(f_{\boldsymbol{i}}([0,1]^2));
\end{equation}
here we use the fact that given ${\boldsymbol{j}}\in \mathcal{I}_1^*$, if ${\boldsymbol{i}}$ and ${\boldsymbol{i}}'$ in $\mathcal{I}^*$ (necessarily of the same generation as ${\boldsymbol{j}}$ are such that $\pi_1({\boldsymbol{i}})=\boldsymbol{j}=\pi_1({\boldsymbol{i}}')$, then the intervals $\pi^{\{1\}}(f_{\boldsymbol{i}}([0,1]^2))$ and $\pi^{\{1\}}(f_{{\boldsymbol{i}}'}([0,1]^2))$ coincide. Note that by construction, for each such interval involved in the above union, one has $|\pi^{\{1\}}(f_{\boldsymbol{i}}([0,1]^2))|=a_{\boldsymbol{i}_1}\cdots a_{\boldsymbol{i}_{|\boldsymbol{i}|}}\le \delta/\min_{i\in\mathcal I} a_i$. 

Denote by $n_\delta$ the number of elements in the  union at the right hand side of \eqref{covpiK}. Suppose that we have proven that with probability 1, conditional on $\{K_\omega\neq\emptyset\}$, one has $n_{2^{-p}}\le p^2 2^{p\min\{t_1(\theta):\, \theta\in[0,1]\}}$ for all integers $p$ large enough. Then, it is easily checked that for some constant $C>0$, for all $\delta>0$ small enough, $K_\omega$ is covered by less than $C\delta^{-\min\{t_1(\theta):\, \theta\in[0,1]\}}\log^2(\delta)$ intervals of length $\delta$, which implies the desired upper bound $\overline \dim_B K_\omega\le\min\{t_1(\theta):\, \theta\in[0,1]\}$.

Let us estimate $\mathbb{E}(n_\delta)$. Since $n_\delta=\sum_{\boldsymbol{j}\in E_\delta} \mathbf{1}_{\{\exists \,{\boldsymbol{i}}\in \mathcal{I}^{\mathbb{N}^+}: \, {\boldsymbol{j}}=\pi_1({\boldsymbol{i}}),\, [{\boldsymbol{i}}]\cap \Sigma_\omega\neq\emptyset\}}$ and for all $\theta\in [0,1]$ and ${\boldsymbol{j}}\in E_\delta$  one has 
\[
\mathbf{1}_{\{\exists \,{\boldsymbol{i}}\in \mathcal{I}^{\mathbb{N}^+}: \, {\boldsymbol{j}}=\pi_1({\boldsymbol{i}}),\, [{\boldsymbol{i}}]\cap \Sigma_\omega\neq\emptyset\}}\le \Big(\#\{{\boldsymbol{i}}\in \mathcal{I}^{\mathbb{N}^+}: \, {\boldsymbol{j}}=\pi_1({\boldsymbol{i}}),\, [{\boldsymbol{i}}]\cap \Sigma_\omega\neq\emptyset\}\Big )^\theta,
\]
it follows that 
\begin{align*}
\mathbb{E}(n_\delta)&\le \sum_{{\boldsymbol{j}}\in E_\delta}\mathbb{E}\Big (\Big (\#\{{\boldsymbol{i}}\in \mathcal{I}^{\mathbb{N}^+}: \, {\boldsymbol{j}}=\pi_1({\boldsymbol{i}}),\, [{\boldsymbol{i}}]\cap \Sigma_\omega\neq\emptyset\}\Big )^\theta\Big)
\\ &\le\sum_{{\boldsymbol{j}}\in E_\delta}\Big(\mathbb{E} \Big (\#\{{\boldsymbol{i}}\in \mathcal{I}^{\mathbb{N}^+}: \, {\boldsymbol{j}}=\pi_1({\boldsymbol{i}}),\, [{\boldsymbol{i}}]\cap \Sigma_\omega\neq\emptyset\}\Big )\Big)^\theta,
\end{align*}
where we used Jensen's inequality. Using that $\{[{\boldsymbol{i}}]\cap \Sigma_\omega\neq\emptyset\}\subset \bigcap_{k=1}^{|{\boldsymbol{i}}|} \{c_{{\boldsymbol{i}}_k}({\boldsymbol{i}}_{|k-1})=1\}$, we get, using the branching property and the fact that the $(c(w))_{w\in\mathcal{I}^*}$ are i.i.d,
\[
\mathbb{E}(n_\delta)\le \sum_{{\boldsymbol{j}}\in E_\delta}\Big(\mathbb{E} \Big (\sum_{{\boldsymbol{i}}\in P^{-1}({\boldsymbol{j}})}\prod_{k=1}^{|{\boldsymbol{i}}|} \mathbf{1}_{\{c_{{\boldsymbol{i}}_k}({\boldsymbol{i}}_{|k-1})=1\}} \Big )\Big)^\theta=\sum_{{\boldsymbol{j}}\in E_\delta}\prod_{k=1}^{|{\boldsymbol{j}}|}\mathbb{E}(N_{\boldsymbol{j}_k}^{(1)})^\theta.
\]
Consequently, for all $t\ge 0$ one has (recall that for $j\in\mathcal I_1$ we defined $a_j$ as the common value of $a_i$ for $i\in \pi_1^{-1}(j)$) 
\[
\delta^t\mathbb{E}(n_\delta)\le \sum_{{\boldsymbol{j}}\in E_\delta}(a_{\boldsymbol{j}_1}\cdots a_{\boldsymbol{j}_{|\boldsymbol{j}|}})^t\prod_{k=1}^{|{\boldsymbol{j}}|}\mathbb{E}(N_{\boldsymbol{j}_k}^{(1)})^\theta.
\]
Take $t=t_1(\theta)$. Using that $\{[\boldsymbol{j}]\}_{\boldsymbol{j}\in E_\delta}$ is a partition of $\{\mathcal I_1\}^{\mathbb{N}^*}$ and $p_\theta=(\mathbb{E}(N^{(1)}_j)^\theta a_j^{t_1(\theta)})_{j\in\mathcal I_1}$ is a probability vector, and denoting by $\nu_{p_\theta}$ the Bernoulli product measure generated by $p_\theta$ on $\{\mathcal I_1\}^{\mathbb{N}^*}$, we finally obtain
\[
 \mathbb{E}(n_\delta)\le \delta^{-t_1(\theta)}\sum_{{\boldsymbol{j}}\in E_\delta}\nu_{p_\theta}([\boldsymbol{j}])=\delta^{-t_1(\theta)},
 \]
hence $ \mathbb{E}(n_\delta)\le\delta^{-\min\{t_1(\theta):\, \theta\in[0,1]\}}$. This implies that $\mathbb{E} \sum_{p\ge 1} p^{-2}2^{-p\min\{t_1(\theta):\, \theta\in[0,1]\}} n_{2^{-p}}<+\infty$. Thus, with probability 1, conditional on $\{K_\omega\neq\emptyset\}$, one has $n_{2^{-p}}\le p^2 2^{p\min\{t_1(\theta):\, \theta\in[0,1]\}}$ for all integers $p$ large enough, as desired.

\section{Proof of Theorem~\ref{Minkowski-K}}\label{dim2'} Note that $a_{i,1}=a_i$ and $a_{i,2}=b_i$ for all $i\in\mathcal I$.

\subsection{Upper bound for $\overline \dim_B K_\omega$}\label{6.1} We recall Remark~\ref{remgammaD} and Proposition~\ref{propupperbound}, and we note  that for a Bara\'nski carpet one has $\bigcup_{N\ge 1}\mathcal D_N\subset\{(\{1,2\},\{1\}), (\{1,2\},\{2\}), \{1,2\}\}$.

If $D= (\{1,2\})$, then  $s(D)=1$, $A_1=\{1,2\}$, and given  $(\theta_1,(\gamma_{1,1},\gamma_{1,2}))\in \Gamma_{D}$, since for all $i\in\mathcal I=\mathcal I^D_1$ one has $\mathbb{E}(N^D_{1,i})=\mathbb{P}(c_i=1)\le 1$, the solution $\delta=\delta^D_1(\theta_1,(\gamma_{1,1},\gamma_{1,2}))$ of $\sum_{i\in\mathcal I_1}\mathbb{P}(c_i=1)^{\theta_1} a_{i,1}^{\gamma_{1,1}}a_{i,2}^{\gamma_{1,2}}=1$ is minimal for $\theta_1\in[0,1]$ when $\theta_1=1$. Thus $\overline \Delta (\{1,2\})=\inf\{\delta(1,(\gamma_{1,1},\gamma_{1,2})):\, (1,(\gamma_{1,1},\gamma_{1,2}))\in \Gamma_{\{1,2\}}\}$.  

If $D=(\{1,2\},\{1\})$, $s(D)=2$, $A_1=\{2\}$, $A_2=\{1\}$, $\mathcal I^D_1=\mathcal I$, $\mathcal I^D_2=\mathcal I_1$, and for $i\in  \mathcal I^D_2$, $N^{(1)}_i=N^D_{2,i}$. Proposition~\ref{propupperbound} suggests to  minimize $\gamma_{1,2}+\gamma_{2,1}$ given that $\theta_1,\theta_2\in[0,1]$ and both $\sum_{i\in \mathcal I_1} \mathbb{P}(c_i=1)^{\theta_1} a_{i,2}^{\gamma_{1,2}}a_{i,1}^{\gamma_{2,1}}=1 $ and $\sum_{i\in \mathcal I_2} \mathbb{E}(N^D_{2,i})^{\theta_2}a_{i,1}^{\gamma_{2,1}}=1$ hold. If we impose that $\gamma_{2,1}$ is minimal, then we face the minimization problem we met to determine the Hausdorff dimension $t_1=t_1(\theta_D)$ of $\pi^{\{1\}}(K_\omega)$ conditional on $K_\omega\neq\emptyset$ (previous section and Theorem~\ref{Minkowski-piK}), where $\theta_D\in[0,1]$. This yields $  \gamma_{2,1}=t_1$. Then, again the choice $\theta_1=1$ will be optimal, which yields $\gamma_{1,2}$ as the solution of $\sum_{i\in\mathcal I} \mathbb{P}(c_i=1) a_{i,2}^{\gamma_{1,2}} a_{i,1}^{t_1}=1$, that is $\gamma_{1,2}=T_1-t_1$. Thus we obtained $\big (\theta=(1,\theta_D), \gamma=((\gamma_{1,2}=T_1-t_1),(\gamma_{2,1}=t_1))\big)$ such that $\delta (\theta,\gamma)=T_1$. 

Similarly, when $D=(\{1,2\},\{2\})$, taking $\theta_D \in[0,1]$ such that $t_2(\theta_D)$ is minimal (where $t_2$ is defined as in the statement of Theorem~\ref{Minkowski-piK}), and considering $\theta=(1,\theta_D)$ and $\gamma=((\gamma_{1,1}=T_2-t_2(\theta_D)), (\gamma_{2,2}=t_2(\theta_D)))$ we get an element of $\Gamma_D$ such that  $\delta(\theta,\gamma)=T_2$.

It follows from Proposition~\ref{propupperbound} that $\dim_BK_\omega\le \max (\overline \Delta (\{1,2\}),T_1,T_2)$. However, when $D= (\{1,2\})$, taking $(\gamma_{1,1},\gamma_{1,2})=(t_1,T_1-t_1)$ yields $\delta(1, (\gamma_{1,1},\gamma_{1,2}))=T_1$ and taking $(\gamma_{1,1},\gamma_{1,2})=(T_2-t_2, t_2)$ yields $\delta(1, (\gamma_{1,1},\gamma_{1,2}))=T_1$, hence $\overline \Delta (\{1,2\})\le \min (T_1,T_2)$,  so $\dim_BK_\omega\le \max (T_1,T_2)$.

\subsection{Lower bound for $\dim_B K_\omega$}

The following lemma extends to the random case an observation made in~\cite[Eq. (36)]{ref1} in the deterministic case. Let $t_1$ and $t_2$ be as in the previous section, that is the box dimensions of $\pi^{\{1\}}(K_\omega)$ and $\pi^{\{2\}}(K_\omega)$ respectively, conditional on $K_\omega\neq\emptyset$. 

\begin{lemma}\label{t1t2}
One has $\max(T_1,T_2)\le t_1+t_2$.
\end{lemma}
\begin{proof}By symmetry, it is enough to prove that $T_1\le t_1+t_2$. We have $\sum_{i\in\mathcal I} \mathbb{P}(c_i=1) a_{i,2}^{T_1-t_1} a_{i,1}^{t_1}=1$, so proving that 
$\sum_{i\in\mathcal I} \mathbb{P}(c_i=1) a_{i,2}^{t_2} a_{i,1}^{t_1}\le1$ is enough to conclude. In the deterministic case, where $\mathbb{P}(c_i=1)=1$, $\sum_{j\in\mathcal I_1} a_{j,1}^{t_1}=1$ and $\sum_{j\in\mathcal I_2} a_{j,2}^{t_2}=1$, this is just a consequence of the fact that $\sum_{i\in\mathcal I} a_{i,2}^{t_2} a_{i,1}^{t_1}\le\Big ( \sum_{j\in\mathcal I_1} a_{j,1}^{t_1}\Big)\Big (\sum_{j\in\mathcal I_2} a_{j,2}^{t_2}\Big)$.

For the random case, let $\theta_1\in[0,1]$ and $\theta_2$ at which $t_1(\cdot)$ and $t_2(\cdot)$ defined in the statement of Theorem~\ref{Minkowski-piK} attain their minima $t_1$ and $t_2$ respectively (they correspond to the $\theta_D$ considered for $D=(\{1,2\},\{1\})$ and $D=(\{1,2\},\{2\})$ in the previous section). To get the desired inequality $\sum_{i\in\mathcal I} \mathbb{P}(c_i=1) a_{i,2}^{t_2} a_{i,1}^{t_1}\le1$ it is enough to prove that for all $j\in\mathcal I_1$, one has  $\sum_{i\in \pi_1^{-1}(\{j\})}\mathbb{P}(c_i=1)a_{i,2}^{t_2}\le \mathbb{E}(N_j^{(1)})^{\theta_1}$. 

Let $j\in \mathcal I_1$. Two cases must be distinguished. If $\mathbb{E}(N_j^{(1)})\le 1$, then $\sum_{i\in \pi_1^{-1}(\{j\})}\mathbb{P}(c_i=1)a_{i,2}^{t_2}\le \sum_{i\in \pi_1^{-1}(\{j\})}\mathbb{P}(c_i=1)=\mathbb{E}(N_j^{(1)})\le \mathbb{E}(N_j^{(1)})^{\theta_1}$, as desired. If $\mathbb{E}(N_j^{(1)})> 1$, fix $q>1$ and $p=q/(q-1)$. Noting that for all $i\in\mathcal I$ one has $\mathbb{P}(c_{i}=1)^{\frac{1}{q}} \leq 1 <\mathbb{E}\left(N_j^{(1)}\right)$ so that $\mathbb{P}(c_{i}=1)^{\frac{1}{q}} \leq \mathbb{E}\left(N_j^{(1)}\right)^{\theta_1}$, and that one also has  $\mathbb{P}(c_{i}=1)^{\frac{1}{p}} \leq \mathbb{P}(c_{i}=1)^{\frac{\theta_2}{p}} \leq \mathbb{E}\left(N_{\pi_2(i)}^{(2)}\right)^{\frac{\theta_2}{p}}$, and recalling that we defined $b_{\pi_2(i)}=b_i$ since $b_{i'}$ is independent of $i'\in \pi_2^{-1}(j')$ for $j'\in\mathcal I_2$, one can get 
\begin{align*}
\begin{split}
\sum_{i\in \pi_1^{-1}(\{j\})} \mathbb{P}\left(c_{i}=1\right) a_{i,2}^{t_2}& =\sum_{i\in \pi_1^{-1}(\{j\})} \mathbb{P}\left(c_{i}=1\right) b_i^{t_2}\\
&=\sum_{i\in \pi_1^{-1}(\{j\})} \mathbb{P}\left(c_{i}=1\right) b_{\pi_2(i)}^{t_2}\\&= \sum_{i\in \pi_1^{-1}(\{j\})} \mathbb{P}\left(c_{i}=1\right)^{\frac{1}{p}}\mathbb{P}\left(c_{i}=1\right)^{\frac{1}{q}} b_{\pi_2(i)}^{\frac{t_2}{p}} b_{\pi_2(i)}^{\frac{t_2}{q}} \\&\leq \mathbb{E}\left(N_j^{(1)}\right)^{\theta_1} \sum_{i\in \pi_1^{-1}(\{j\})} \mathbb{E}\left(N_{\pi_2(i)}^{(2)}\right)^{\frac{\theta_2}{p}}  b_{\pi_2(i)}^{\frac{t_2}{p}}  b_{\pi_2(i)}^{\frac{t_2}{q}} \\&=\mathbb{E}\left(N_j^{(1)}\right)^{\theta_1} \sum_{j\in\mathcal I_2}\mathbb{E}\left(N_j^{(2)}\right)^{\frac{\theta_2}{p}}  b_{j}^{\frac{t_2}{p}}  b_{j}^{\frac{t_2}{q}} \\&\le \mathbb{E}\left(N_j^{(1)}\right)^{\theta_1}\Big (\sum_{j\in\mathcal I_2}\mathbb{E}\left(N_j^{(2)}\right)^{{\theta_2}}  b_{j}^{{t_2}}\Big)^{\frac{1}{p}} \Big (\sum_{j\in\mathcal I_2} b_{j}^{{t_2}}\Big )^{\frac{1}{q}}\\&=\mathbb{E}\left(N_j^{(1)}\right)^{\theta_1} \Big (\sum_{j\in\mathcal I_2} b_{j}^{{t_2}}\Big )^{\frac{1}{q}}.
\end{split}    
\end{align*}
Letting $q$ tend to $+\infty$  yields the desired inequality.
\end{proof}
We will need another lemma. 

\begin{lemma}\label{T1T2}Suppose that $T_1\ge T_2$. Let $q_1=\big (\mathbb{P}(c_i=1) a_{i,2}^{T_1-t_1}a_{i,1}^{t_1}\big )_{{i\in\mathcal I}}$. If $T_1>T_2$, or $T_2<t_1+t_2$ and $a_{i,1}\neq a_{i,2}$ for some $i\in\mathcal I$, then $\chi_2(q_1)>\chi_1(q_1)$. If $T_1=T_2$ and $a_{i,1}= a_{i,2}$ for all $i\in\mathcal I$ ($K$ is self-similar), then $\chi_2(q_1)=\chi_1(q_1)$. If $T_1=T_2=t_1+t_2$, then $\mathbb P(c_i=1)=1$ for all $i\in\mathcal I$, $K$ is deterministic, and $\mathcal I$ has the product structure, and so does~$K$. 
\end{lemma} 
\begin{proof}
Let us consider the mapping $\varphi:s\mapsto \sum_{i\in\mathcal I} \mathbb{P}(c_i=1) a_{i,2}^{T_1-t_1}a_{i,1}^{t_1} \Big(\frac{a_{i,1}}{a_{i,2}}\Big)^s$. Taking  $s=T_2-(t_1+t_2)$ yields $\varphi(s)=\sum_{i\in\mathcal I} \mathbb{P}(c_i=1) a_{i,1}^{T_2-t_2} a_{i,2}^{t_2} a_{i,2}^{T_1-T_2}$. 

If $T_1>T_2$, due to Lemma~\ref{t1t2}, one has $s<0$; moreover, by definition of $T_2$, since the $a_{i,2}$ are smaller than 1, we get $\varphi(s)<1=\varphi(0)$. The function $\varphi$ being convex, this implies that $\varphi'(0)>0$, which is $\chi_2(q_1)>\chi_1(q_1)$. 

Suppose now that $T_1=T_2$ and $s=T_2-(t_1+t_2)<0$. This time $\varphi(s)=1=\varphi(0)$. If $a_{i,1}\neq a_{i,2}$ for some $i\in\mathcal I$, then $\varphi$ is strictly convex so that $\varphi'(0)>0$, and we get the same conclusion as when $T_1>T_2$. 

If $T_1=T_2$ and $a_{i,1}= a_{i,2}$ for all $i\in\mathcal I$, then $\chi_2(q_1)=\chi_1(q_1)$ holds immediately. 

If $T_1=T_2=t_1+t_2$, then $ \sum_{i\in\mathcal I} \mathbb{P}(c_i=1) a_{i,2}^{t_2}a_{i,1}^{t_1} =1$. Moreover, the proof of Lemma~\ref{t1t2} yields $\sum_{i\in\pi^{-1}(\{j\})}\mathbb{P}(c_i=1) a_{i,2}^{t_2}\le (\mathbb{E}(N_j^{(1)}))^{\theta_1}$ for all $j\in\mathcal I_1$, so that $\sum_{i\in\mathcal I} \mathbb{P}(c_i=1) a_{i,2}^{t_2}a_{i,1}^{t_1}\le \sum_{j\in\mathcal I_1}   (\mathbb{E}(N_j^{(1)}))^{\theta_1}a_{i,1}^{t_1}=1$. Thus, if $T_1=T_2=t_1+t_2$, then the equality $ \sum_{i\in\mathcal I} \mathbb{P}(c_i=1) a_{i,2}^{t_2}a_{i,1}^{t_1}=  \sum_{j\in\mathcal I_1}   (\mathbb{E}(N_j^{(1)}))^{\theta_1}a_{i,1}^{t_1}$ holds, which forces  $\sum_{i\in\pi^{-1}(\{j\})}\mathbb{P}(c_i=1) a_{i,2}^{t_2}=(\mathbb{E}(N_j^{(1)}))^{\theta_1}$ for all $j\in\mathcal I_1$. Also, for all $j\in\mathcal I_1$, one has (since $t_2>0$ and $a_{i,2}<1$) $\mathbb{E}(N_j^{(1)})> \sum_{i\in\pi^{-1}(\{j\})}\mathbb{P}(c_i=1) a_{i,2}^{t_2}$; consequently $\mathbb{E}(N_j^{(1)})>1$. Then, if $\theta_1>0$, there exists $c\in(0,1)$ such that in the proof of Lemma~\ref{t1t2}, one can replace the inequality $\mathbb{P}(c_{i}=1)^{\frac{1}{q}} \leq 1 < \mathbb{E}(N_j^{(1)})$ by $\mathbb{P}(c_{i}=1)^{\frac{1}{q}}  < c (\mathbb{E}(N_j^{(1)}))^{\theta_1}$ (independently of $q$), which prevents the equality $\sum_{i\in\pi^{-1}(\{j\})}\mathbb{P}(c_i=1) a_{i,2}^{t_2}=(\mathbb{E}(N_j^{(1)}))^{\theta_1}$ to hold, yielding a contradiction. Hence $\theta_1=0$. Similarly, $\theta_2=0$. Consequently, by definition of $t_1$ and $t_2$, we must have $\sum_{j\in\mathcal I_1}a_{j,1}^{t_1}=1=\sum_{j\in\mathcal I_2}a_{j,2}^{t_2}$. This is compatible with $ \sum_{i\in\mathcal I} \mathbb{P}(c_i=1) a_{i,2}^{t_2}a_{i,1}^{t_1} =1$ if and only if $\mathcal I=\mathcal I_1\times \mathcal I_2$ and $\mathbb{P}(c_i=1)=1$ for all $i\in\mathcal I$. 
\end{proof}
We can now establish the lower for $\dim_B K_\omega$. We will exploit Theorem~\ref{main theorem}(1)$(i)$ and Lemma~\ref{T1T2}. Without loss of generality we assume that $T_1\ge T_2$. We distinguish the same cases as in the proof of Lemma~\ref{T1T2}.

If $T_1>T_2$ or $T_1=T_2$ and $a_{i,1}\neq a_{i,2}$ for some $i\in\mathcal I$, set $D=(\{1,2\},\{1\})$, $q_1=\big(\mathbb{P}(c_i=1) a_{i,2}^{T_1-t_1}a_{i,1}^{t_1}\big )_{{i\in\mathcal I}}$ and $q_2=\big((\mathbb{E}(N_{j}^{(1)}))^{\theta_1}a_{j,1}^{t_1}\big)_{j\in\mathcal I_1}$. Also, set 
$$
W_1=\left(a_{i,2}^{T_1-t_1}a_{i,1}^{t_1}\mathbf{1}_{\{c_i=1\}}\right)_{i\in\mathcal I}\text{ and } W_2=\Big((\mathbb{E}(N_{\pi_1(i)}^{(1)}))^{\theta_1}a_{i,1}^{t_1}\frac{\mathbf{1}_{\{c_i=1\}}}{\mathbb{E}(N_{\pi_1(i)}^{(1)})}\Big)_{i\in\mathcal I}.
$$
Using the notations introduced before stating Theorem~\ref{main theorem}, we have $\widetilde h^D_1(q_1)=H(W_1)$ and it is easily checked that this number is positive since the  weights $a_{i,2}^{T_1-t_1}a_{i,1}^{t_1}$ are smaller than 1. Moreover, note that $\mathcal I^D_2=\mathcal I_1$,  $N^D_{2,j}=N^{(1)}_j$ for all $j\in \mathcal I_1$, $H(W_2)=\widetilde h^D_2(q_2)$, and it is  established in the proof of Theorem~\ref{Minkowski-piK} that the $\Big (W_2(v)=\Big((\mathbb{E}(N_{\pi_1(i)}^{(1)}))^{\theta_1}a_{i,1}^{t_1}\frac{\mathbf{1}_{\{c_i(v)=1\}}}{\mathbb{E}(N_{\pi_1(i)}^{(1)})}\Big)_{i\in\mathcal I} \Big )_{v\in\Sigma^*}$ generate Mandelbrot measure $\mu_\omega$ a  fully supported on $K_\omega$, and  whose projection on the first axis has, conditional on $K_\omega\neq\emptyset$,  $t_1=\min \Big(\frac{H(W_2)}{\chi_1(q_2)},\frac{h(q_2)}{\chi_1(q_2)}\Big )$ as Hausdorff dimension. In particular  $\widetilde h^D_2(q_2)>0$. 

We also have $\alpha^D_2(q_1,q_2)= \frac{1}{\chi_2(q_2)}\Big (1-\frac{\chi_1(q_1)}{\chi_2(q_1)}\Big )>0$ (by Lemma~\ref{T1T2}). Consequently, $(D,(q_1,q_2))\in\widetilde {\mathscr{C}}$. 

Moreover, $\Delta(D,(q_1,q_2))=\alpha^D_1(q_1)\widetilde h^D_1(q_1)+\alpha^D_2(q_1,q_2) \min (\widetilde h^D_2(q_2),h(q_2))=T_1$, as shows a direct calculation.

We can conclude thanks to Theorem~\ref{main theorem}(1)$(i)$ that with probability 1, conditional on $\{K_\omega\neq\emptyset\}$, $\dim_B K_\omega\ge T_1=\max (T_1,T_2)$. Moreover, we note that $W_1$ and $W_2$ would be the random vectors used in the proof of the lower bound part of Theorem~\ref{main theorem}(1)$(i)$ for the special case of the Bara\'nski carpet under study. 

If $T_1=T_2$ and $a_{i,1}= a_{i,2}$ for all $i\in\mathcal I$, then $\chi_2(q_1)=\chi_1(q_1)$, and we set $D=\{1,2\}$ and $W_1=\left(a_{i,2}^{T_1-t_1}a_{i,1}^{t_1}\mathbf{1}_{\{c_i(w)=1\}}\right)_{i\in\mathcal I}$. Clearly $(D,q_1)\in \widetilde {\mathscr{C}}$ and we recover the well known fact that the statistically self-similar Mandelbrot measure associated with $(C,W_1)$ is of maximal Hausdorff dimension on $K_\omega$, equal to $T_1$.

If $T_1=T_2=t_1+t_2$, then $K_\omega=K$ almost surely, $\mathcal I=\mathcal I_1\times \mathcal I_2$, and it is direct that $t_1+t_2=T_1$ is a lower bound for $\dim_B K$.  Let us make the connection with $\widetilde {\mathscr{C}}$. Here $q_1=(a_{i,1}^{t_1}a_{j,2}^{t_2})_{(i,j)\in\mathcal I_1\times \mathcal I_2}$ and $q_2=\big(a_{j,1}^{t_1}\big)_{j\in\mathcal I_1}$. If $\chi_2(q_1)=\sum_{j\in\mathcal I_2} a_{j,2}^{t_2}|\log(a_{j,2})|> \sum_{i\in\mathcal I_1} a_{j,1}^{t_1}|\log(a_{j,1})|=\chi_1(q_1)=\chi_1(q_2)$, then taking $D=(\{1,2\},\{1\})$ yields $(D,(q_1,q_2))\in\widetilde {\mathscr{C}}$, while if $\chi_2(q_1)=\chi_1(q_1)$ (resp. $\chi_2(q_1)<\chi_1(q_1)$, then the same holds with $((\{1,2\}),q_1)$ (resp. $((\{1,2\},\{2\}),(q_1,\widetilde q_2))$, where $\widetilde q_2=\big(a_{j,2}^{t_2}\big)_{j\in\mathcal I_2}$).

\subsection{Conditions for equality between Hausdorff and box dimensions} It is a direct consequence of Theorem~\ref{main theorem}(2) and the previous section, which describes for which elements $(D,\boldsymbol{q})$ of $\widetilde C$ one has $\dim_B K_\omega=\Delta (D,\boldsymbol{q})$. 

\section{Proofs of Theorem~\ref{Formula}(2), Corollary~\ref{cormain} and Proposition~\ref{propKol}}\label{last}

\subsection{Proof of Theorem~\ref{Formula}(2)} Fix $D=(D_r)_{r=1}^s\in \widetilde {\mathscr D}$ such that  $\Delta(D,\boldsymbol{q},1)=\dim_B K$ for some  $\boldsymbol{q}=(q_1,\ldots,q_s)\in \prod_{r=1}^s P_{\mathcal I_r}$, where $\mathcal I_r$ stands for $\mathcal I^D_r$.  We now from Theorem~\ref{main theorem}(1)$(ii)$ that the components of such a vector are positive. Below we study the optimisation problem consisting in studying the maximum of $\Delta(D,\boldsymbol{q},1)$ over those $(q_1,\ldots,q_r)\in \prod_{r=1}^s P_{\mathcal I_r}$ which whose components have positive entries, under the constraint that $(D,\boldsymbol{q})\in  \widetilde {\mathscr C}=\mathscr C$ (we are in the deterministic case). 

For each $1\le R\le s$ and $(k_1,\cdots,k_R)\in \prod_{r'=1}^R A_{r'}$ and $\boldsymbol{q}=(q_1,\ldots,q_s)\in  \prod_{r=1}^s (0,+\infty)^{\mathcal I_{r}}$, for all $1\le r\le R$, set ${\boldsymbol{k}}_{r}=(k_1,\cdots,k_{r})$ and  define recursively $\alpha_{1,{\boldsymbol{k}}_1}(\boldsymbol{q})=\displaystyle  \frac{1}{\chi_{k_1}(q_1)}$ and for all $2\le r\le R$, 
\begin{equation}\label{recalpha}
\alpha_{r,{\boldsymbol{k}}_{r}}(\boldsymbol{q})=\frac{1}{\chi_{k_{r}}(q_{r})}\left (1-\sum_{r'=1}^{r-1} \chi_{k_{r}}(\Pi_{r',r}q_{r'}) \alpha_{r',{\boldsymbol{k}}_{r'}}(\boldsymbol{q})\right ),
\end{equation}
where $\Pi_{r',r}$ stands for $\Pi^D_{r',r}$. In particular, $\alpha_{r,{\boldsymbol{k}}_{r}}(\boldsymbol{q})$ depends only on $\boldsymbol{k}_{r}$ and $(q_1,\ldots,q_r)$. 

For $(k_1,\cdots,k_s)\in \prod_{i=1}^s A_i$,  $\boldsymbol{q}=(q_1,\ldots,q_s)\in \prod_{r=1}^s (0,+\infty)^{\mathcal I_r}$ and $1\le r\le q$ set 
$$
\boldsymbol{h}_r(\boldsymbol{q})=h(q_r)
$$
(recall that $h(\cdot)$ has been defined in\eqref{entropy} has an extension of the Shannon entropy to vectors of non negative entrie) and 
$$
f_{\boldsymbol{k}_s}(\boldsymbol{q})= \sum_{r=1}^{s} \alpha_{r,{\boldsymbol{k}}_{r}}(\boldsymbol{q})\boldsymbol{h}_r(\boldsymbol{q}).
$$

For any  real valued differentiable function $g$ of $(q_1,\ldots,q_s)\in \prod_{r=1}^s(0,+\infty)^{\mathcal I_{r}}$, the differential of $g$ will be denoted $\mathrm{D}g$, and  its partial differential with respect to $q_{r}$, $1\le r\le s$, will be denoted $\mathrm{D}_{r}g$. Setting  for $1\le r\le s$ 
$$
\mathscr{E}_r: q_r\in   \mathbb{R}^{\mathcal I_r}\mapsto (0_{ \mathbb{R}^{\mathcal I_1}},\ldots,  0_{ \mathbb{R}^{\mathcal I_{r-1}}},q_r, 0_{\mathbb{R}^{\mathcal I_{r+1}}},\ldots,  0_{ \mathbb{R}^{\mathcal I_{s}}})
$$
one has  $\mathrm{D}_{r}g(\boldsymbol{q})=\mathrm{D}g(\boldsymbol{q})\circ \mathscr{E}_r$ for all $\boldsymbol{q}\in \prod_{r=1}^s(0,+\infty)^{\mathcal I_{r}}$. 

Apart from the fact that the components $q_r$, $1\le r\le s$, of the vector $\boldsymbol{q}$ we seek for are probability vectors with positive entries, we also have the constraints that for all $(k_1,\cdots,k_s), (k'_1,\cdots,k'_s)\in \prod_{i=1}^s A_i$ we must have 
\begin{equation}
\label{constraints}
\alpha_{r,{\boldsymbol{k}}_{r}}(\boldsymbol{q})-\alpha_{r,{\boldsymbol{k}}'_{r}}(\boldsymbol{q})=0
\end{equation}  
and  $\alpha_{r,{\boldsymbol{k}}_{r}}(\boldsymbol{q})>0$ for all $1\le r\le s$; but the later constraint $\alpha_{r,{\boldsymbol{k}}_{r}}(\boldsymbol{q})>0$ being a strict inequality, it will not enter in the search to follow for the form taken by $q_1,\ldots,q_s$ via Lagrange multipliers method. 

Before applying this method, we make three observations. 

\noindent
(1) If $2\le r\le s$ and if $\# A_r=1$ or all the $f_i$, $i\in\mathcal I$, are similarities in restriction to $\mathbb{R}^{A_r}$, due to the definition of the $\alpha_{r,{\boldsymbol{k}}_{r}}(\boldsymbol{q})$, constraint \eqref{constraints}  for $r$  does not bring any new information with respect to that brought by  \eqref{constraints} for $r-1$. Also,  if $\# A_1=1$ or all the $f_i$, $i\in\mathcal I$, are similarities in restriction to $\mathbb{R}^{A_1}$, then $\eqref{constraints}$ for $r=1$ holds automatically  for all $q_1$, so it is not a constraint. 

\noindent 
(2) Let $\mathcal R=\{1\le r\le s: \, \# A_r\ge 2 \text{ and } \exists\, i\in\mathcal I_r,\ f_i \text{ is not a similarity}\}$ (this set may be empty), and fix $\boldsymbol{k}_s=(k_1,\cdots,k_s)\in \prod_{r=1}^s A_r$.

Fix $R\in\mathcal R$ and  $\boldsymbol{q}=(q_1,\ldots,q_s)\in  \prod_{r=1}^{s} (0,+\infty)^{\mathcal I_r}$.  

Then consider a family $( L_{R,m}:=\mathrm{D} (\alpha_{R,{\boldsymbol{k}}_{R}})(\boldsymbol{q})-\mathrm{D}( \alpha_{R,{\boldsymbol{k}}^{(m)}_{R}})(\boldsymbol{q}))_{1\le m\le m_R}$ among the linear forms $\mathrm{D}( \alpha_{R,{\boldsymbol{k}}_{R}})(\boldsymbol{q})-\mathrm{D} (\alpha_{R,{\boldsymbol{k}}'_{R}})(\boldsymbol{q})$, ${\boldsymbol{k}}'_{R}\neq {\boldsymbol{k}}_{R}$, such that the linear forms $L_{R,m}\circ\mathscr{E}_R= \mathrm{D}_R (\alpha_{R,{\boldsymbol{k}}_{R}})(\boldsymbol{q}_R)-\mathrm{D}_R (\alpha_{R,{\boldsymbol{k}}^{(m)}_{R}})(\boldsymbol{q})$, $1\le m\le m_R$, which act on $\mathbb{R}^{\mathcal I_R}$,  constitute a maximal family of linearly independent forms among the $\mathrm{D}_R (\alpha_{R,{\boldsymbol{k}}_{R}})(\boldsymbol{q})-\mathrm{D}_R (\alpha_{R,{\boldsymbol{k}}'_{R}})(\boldsymbol{q})$, ${\boldsymbol{k}}'_{R}\neq {\boldsymbol{k}}_{R}$; note that this implies that the $L_{R,m}$ are linearly independent as well. A direct calculation shows  that for each ${\boldsymbol{k}}'_{R}$ and $\boldsymbol{q}'=(q'_1,\ldots,q'_R)\in \prod_{r=1}^R (0,+\infty)^{\mathcal I_r}$, one has 
\begin{equation}\label{DRaction} 
\mathrm{D}_R (\alpha_{R,{\boldsymbol{k}}'_{R}})(\boldsymbol{q}')\cdot u_R=-\frac{\alpha_{R,{\boldsymbol{k}}'_{R}}(\boldsymbol{q}')}{\chi_{k'_R}(q'_R)}\sum_{i\in \mathcal I_R} |\log (|a_{i,k'_R}|)| u_{R,i}, \ \forall \, u_R\in\mathbb{R}^{\mathcal I_R},
\end{equation}
so that 
\begin{equation} \label{Dalpharq}
\mathrm{D}_R( \alpha_{R,{\boldsymbol{k}}'_{R}})(\boldsymbol{q}')\cdot q'_R=-\alpha_{R,\boldsymbol{k}'_R}(\boldsymbol{q}')
\end{equation} 
(note that the expression in \eqref{DRaction} shows that the $k^{(m)}_R$s, that is the $R$-th components of the  $\boldsymbol{k}^{(m)}_R$s, must be pairwise distinct integers and distinct from $k_R$ for the $L_{R,m}$ to be independent). Consequently, if $\alpha_{R,\boldsymbol{k}^{(m)}_R}(\boldsymbol{q})=\alpha_{R,\boldsymbol{k}_R}(\boldsymbol{q})$ for all $1\le m\le m_R$, then  for all $\boldsymbol{k}'_{R}\in \prod_{r=1}^R A_r$, writing  $\mathrm{D}_R (\alpha_{R,{\boldsymbol{k}}_{R}})(\boldsymbol{q})-\mathrm{D}_R (\alpha_{R,\boldsymbol{k}'_{R}})(\boldsymbol{q})=\sum_{m=1}^{m_R} \lambda_{m,\boldsymbol{k}'_{R}} L_{R,m}\circ \mathscr{E}_R$ and evaluating the two sides of the quality at the vector $q_R$ one deduces that $\alpha_{R,{\boldsymbol{k}'}_{R}}(\boldsymbol{q})=\alpha_{R,{\boldsymbol{k}}_R}(\boldsymbol{q})$. In other words, \eqref{constraints} holds for $r=R$ and all $\boldsymbol{k}'_{R}\in \prod_{r=1}^{R} A_r$. 

\noindent
(3) Next  consider $\boldsymbol{q}=(q_1,\ldots,q_s)\in \prod_{r=1}^s (0,+\infty)^{\mathcal I_r}$ such that each $q_r$ is a probability vector with positive entries and $(D,\boldsymbol{q})\in\mathscr C$. If $\mathcal R$ is not empty, for each $R\in\mathcal R$, take $(L_{R,m}=\mathrm{D} (\alpha_{R,{\boldsymbol{k}}_{R}})(\boldsymbol{q})-\mathrm{D} (\alpha_{R,{\boldsymbol{k}}^{(m)}_{R}})(\boldsymbol{q}))_{1\le m\le m_R}$ as in observation (2).

This observation shows that the fact that \eqref{constraints} holds for all $1\le r\le s$ and $\boldsymbol{k}'_r\in  \prod_{r'=1}^r A_{r'}$ reduces to the fact that it holds for all $1\le r\le s$ and $\boldsymbol{k}^{(m)}_r$, $1\le m\le m_r$. So we can restrict the constraints of \eqref{constraints} type satisfied by $\boldsymbol{q}$ to $R\in\mathcal R$ and   $\boldsymbol{k}'_{R}\in\{\boldsymbol{k}^{(m)}_{R}:\, 1\le m\le m_R\}$ .

 Then, setting   $L_r: \boldsymbol{q}'_s\in  \prod_{r=1}^s \mathbb{R}^{\mathcal I_r}\mapsto\sum_{i\in\mathcal I_r} q'_{r,i}$ for $1\le r\le s$, the  $L_r$, $1\le r\le s$, and  the $L_{R,m}$,  $R\in\mathcal R,\,  1\le m\le m_R$, form a collection of linearly independent linear forms. Indeed, if $\mathcal R=\emptyset$ this is trivial since the $L_r$, $1\le r\le s$ are independent. Otherwise set $\tilde r=\max(\mathcal R)$ and consider  a linear combination of these linear forms,  $\widetilde S=\sum_{r=1}^s \lambda_r L_R+ \sum_{R\in\mathcal R} \sum_{m=1}^{m_R}\lambda_{R,m} L_{R,m}$, which vanishes. If $\tilde r<s$, then for all $\tilde r<r\le s$  one has $0=\widetilde S\circ \mathscr{E}_r= \lambda_r L_r\circ \mathscr{E}_r$ so $\lambda_r= 0$. Moreover, $0=\widetilde S\circ \mathscr{E}_{\tilde r}= \lambda_{\widetilde r} L_{\tilde r}\circ \mathscr{E}_{\tilde r}+\sum_{m=1}^{m_{\tilde r}}\lambda_{\tilde r,m}L_{\tilde r,m}\circ \mathscr{E}_{\tilde r}$, so  
$$
0=\lambda_{\tilde r}L_{\tilde r} \circ \mathscr{E}_{\tilde r}(q_{\tilde r})+  \sum_{m=1}^{m_{\tilde r}}\lambda_{\tilde r,m} L_{\tilde r,m} \circ \mathscr{E}_{\tilde r}(q_{\tilde r})=\lambda_{\tilde r}\sum_{i\in\mathcal I_{\tilde r}} q_{\tilde r,i}=\lambda_{\tilde r}
$$ 
since all the $L_{\tilde r,m}\circ \mathscr{E}_{\tilde r}(q_{\tilde r})$ are equal to 0 and $\sum_{i\in\mathcal I_{\tilde r}} q_{\tilde r,i}=1$. We also know that the $L_{\tilde r,m} \circ \mathscr{E}_{\tilde r}$, $1\le m\le m_{\tilde r}$,  are independent, so  $\lambda_{\tilde r,1}=\cdots=\lambda_{\tilde r,m_{\tilde r}}=0$. Then, using the previous arguments in  a descending recursion on the elements of $\mathcal R$ in case $\mathcal R$ contains more than one element, we can get that $\lambda_r=0$ for all $r\ge \min(\mathcal R)$ and $\lambda_{r,m}=0$ for all $r\in\mathcal R$ and $1\le m\le m_r$. If $\min(\mathcal R)>1$, we are left with $\widetilde S=\sum_{r=1}^{\min (\mathcal R)-1}\lambda_r L_r=0$, which   implies that $\lambda_r=0$ for all $1\le r<\min (\mathcal R)$ as well.

We can now apply the Lagrange multipliers method. Fix $\boldsymbol{k}_s=(k_1,\cdots,k_s)\in \prod_{r=1}^s A_r$, as well as $L_r$, $1\le r\le s$ and $L_{R,m}$,  $R\in\mathcal R,\,  1\le m\le m_R$ as in obervations (3) and (4) above.  It is necessary for $\boldsymbol{q}=(q_1,\ldots,q_s)\in \prod_{r=1}^s (0,+\infty)^{\mathcal I_r}$ to be such that $(D,\boldsymbol{q})\in\mathscr C$ and $f_{\boldsymbol{k}_s}$ attains its maximum at $\boldsymbol{q}$ that there exists $(\lambda_r)_{1\le r\le s}\in\mathbb{R}^s$ and $(\lambda_{R,m})_{\substack{R\in\mathcal R\\1\le m\le m_R}}\in \prod_{R\in\mathcal R} \mathbb{R}^{m_R}$ such that 
$$
\mathrm{D}f_{\boldsymbol{k}_s}=\sum_{r=1}^s \lambda_r  L_r+ \sum_{R\in\mathcal R} \sum_{m=1}^{m_R}\lambda_{R,m} L_{R,m}=\sum_{r=1}^s \lambda_r  L_r+ \sum_{R=1}^s \sum_{m=1}^{m_R}\lambda_{R,m} L_{R,m},
$$
after setting $m_R=0$  for $R\not\in \mathcal R$ so that  the summation $\sum_{m=1}^{m_R}\lambda_{R,m} L_{R,m}$ is taken over the empty set. This can be reformulated as  
\begin{align}
\label{gendiff}
\sum_{r=1}^s\boldsymbol{h}_r(\boldsymbol{q})\mathrm{D} \alpha_{r,{\boldsymbol{k}}_{r}}(\boldsymbol{q})+ \alpha_{r,{\boldsymbol{k}}_{r}}(\boldsymbol{q}) &\mathrm{D}\boldsymbol{h}_r(\boldsymbol{q})\\
\nonumber &=\sum_{r=1}^s \lambda_r L_r+ \sum_{r=1}^s \sum_{m=1}^{m_r}\lambda_{r,m}( \mathrm{D} \alpha_{r,{\boldsymbol{k}}_{r}}(\boldsymbol{q})-\mathrm{D} \alpha_{r,{\boldsymbol{k}}^{(m)}_{r}}(\boldsymbol{q})).
\end{align}

For $1\le r\le s$ and $r+1\le r_1\le s$ set 
\begin{align*}
A_{r,\boldsymbol{k}_{r}}(\boldsymbol{q})&=\frac{1}{\chi_{k_{r}}(q_{r})},\\
A_{r,\boldsymbol{k}_{r_1}}(\boldsymbol{q})&=\sum_{\ell=2}^{r_1-r+1} (-1)^\ell\sum_{r_2=r+1}^{r_1-1}\cdots\sum_{r_{\ell-1}=r+1}^{r_{\ell-2}-1} \frac{1}{\chi_{k_{r_1}}(q_{r_1})}\Big (\prod_{j=2}^{\ell-1} \frac{\chi_{k_{r_{j-1}}}(q_{r_j})}{\chi_{k_{r_j}}(q_{r_j})}\Big )\frac{ \chi_{k_{r_{\ell-1}}}(q_{r_{\ell-1}})}{\chi_{k_{r}}(q_{r})}.
\end{align*}
Then, similarly as above, define $A_{r,\boldsymbol{k}^{(m)}_{r}}(\boldsymbol{q})$,  $1\le m\le m_{r}$, and $A_{r,\boldsymbol{k}^{(m)}_{r_1}}(\boldsymbol{q})$, $1\le m\le m_{r_1}$. 

Also, for $1\le r\le s$,  $r\le r_1\le s$ and $1\le m\le m_{r_1}$ set 
\begin{align}
\label{delta0}\delta^{(0)}_{r}(\boldsymbol{q})&=\sum_{r_1=r}^s\Big (h(q_{r_1})-\sum_{m=1}^{m_{r_1}}\lambda_{r_1,m}\Big )A_{r,\boldsymbol{k}_{r_1}}(\boldsymbol{q}),\\
\label{deltam}\delta^{(m)}_{r,r_1}(\boldsymbol{q})&=\lambda_{r_1,m} A_{\boldsymbol{k}^{(m)}_r,\boldsymbol{k}^{(m)}_{r_1}}(\boldsymbol{q}).
\end{align}

\begin{lemma}\label{lemidentification} For all $1\le r\le s$, one has 

\begin{enumerate}
\item[$(i)$]  $\lambda_r=-\alpha_{r,{\boldsymbol{k}}_{r}}(\boldsymbol{q})$;
\item [$(ii)$] 
\begin{equation}\label{qr}
\forall i\in\mathcal I_r,\ q_{r,i}=q_{r+1,\Pi_{r,r+1}(i)}
\cdot |a_{i,k_r}|^{\delta^{(0)}_{r}(\boldsymbol{q})}\prod_{r_1=r}^s\prod_{m=1}^{m_{r_1}} |a_{i,k^{(m)}_r}|^{\delta^{(m)}_{r,r_1}(\boldsymbol{q})},
\end{equation}
with the convention that $q_{s+1,\Pi_{s,s+1}(i)}=1$ for all $i\in\mathcal I_s$. 
\item [$(iii)$] For all $(k'_1,\ldots,k'_s)\in\prod_{r=1}^s A_r$, for all $r+1\le r'\le s$, $\mathrm{D}_r(\alpha_{r',\boldsymbol{k}'_{r'}})(\boldsymbol{q})\cdot q_r=0$.
\end{enumerate}
\end{lemma}

\begin{corollary}\label{corpreconclusion} For all $1\le r\le s$, and $k\in A_r$ set 
$$
\gamma_{r,k}=\mathbf{1}_{\{k_r=k\}}\delta^{(0)}_{r}(\boldsymbol{q})+ \sum_{r_1=r}^s\sum_{m=1}^{m_{r_1}} \mathbf{1}_{\{k^{(m)}_r=k\}}\delta^{(m)}_{r,r_1}(\boldsymbol{q})
.
$$ 
Then define $\delta_r=\sum_{k\in A_r}\gamma_{r,k}$ and recall that $\Delta(D,\boldsymbol{q},1)=\sum_{r=1}^s  \alpha_{r,\boldsymbol{k}_{r}}(\boldsymbol{q}) h(q_r)$ (by definition, see \eqref{SigmaDqr}). 

For all $1\le r\le s$ and $i\in \mathcal I_r$, one has 
$$
q_{r,i}=q_{r+1,\Pi_{r,r+1}(i)}\cdot \prod_{k\in A_r} |a_{i,k}|^{\gamma_{r,k}}
= \prod_{r'=r}^s\prod_{k\in A_{r'}} |a_{\Pi_{r,r'}(i),k}|^{\gamma_{r',k}}=\prod_{r'=r}^s\prod_{k\in A_{r'}} |a_{i,k}|^{\gamma_{r',k}}.
$$
Moreover, $$
\Delta(D,\boldsymbol{q},1)=\sum_{r=1}^s \delta_r.
$$
\end{corollary}

This, together with the definition of $\overline \Delta_0 (D)$,  yields immediately the following second corollary and ends the proof of Theorem~\ref{Formula}(2). 
\begin{corollary} Let $\gamma=(\gamma_r=(\gamma_{r,k})_{k\in A_r})_{r=1}^{s(D)}$ and recall the definition of $\boldsymbol{q}_\gamma$ in Theorem~\ref{Formula}(2). One has $\boldsymbol{q}_\gamma=\boldsymbol{q}$ and $\dim_B K=\Delta(D,\boldsymbol{q}_\gamma,1)=\sum_{r=1}^s\delta_r(0,\gamma)=\overline \Delta_0 (D)$. 
\end{corollary}

It remains to prove Lemma~\ref{lemidentification} and Corollary~\ref{corpreconclusion}.

\begin{proof}[Proof of Lemma~\ref{lemidentification}]
Composing both sides  of~\eqref{gendiff}  to the right  with $\mathcal E_s$ yields
\begin{align}
\label{Ds}&h(q_s)\mathrm{D}_s (\alpha_{s,{\boldsymbol{k}}_{s}})(\boldsymbol{q})+\alpha_{s,{\boldsymbol{k}}_{s}}(\boldsymbol{q})\mathrm{D}(h_{|(\mathbb{R}_+^*)^{\mathcal I_s}})(q_s)\\&
\nonumber\qquad =\lambda_sL_s\circ \mathcal E_s+ \sum_{m=1}^{m_s}\lambda_{s,m}\big (\mathrm{D}_s (\alpha_{s,{\boldsymbol{k}}_{s}})(\boldsymbol{q})-\mathrm{D}_s (\alpha_{s,{\boldsymbol{k}}^{(m)}_{s}})(\boldsymbol{q})\big ).
\end{align}
Moreover, for $u_s\in \mathbb{R}^{\mathcal I_s}$, one has $\mathrm{D}(h_{|(\mathbb{R}_+^*)^{\mathcal I_s}})(q_s)\cdot u_s=\sum_{i\in\mathcal I_s} (-1-\log(q_{s,i}))u_{s,i}$. Recalling that $ \mathrm{D}_s(\alpha_{s,{\boldsymbol{k}}_{s}})(\boldsymbol{q})\cdot q_s=-\alpha_{s,{\boldsymbol{k}}_{s}}(\boldsymbol{q})$ and $ \mathrm{D}_s(\alpha_{s,{\boldsymbol{k}^{(m)}_s}})(\boldsymbol{q})\cdot q_s= -\alpha_{s,{\boldsymbol{k}}^{(m)}_{s}}(\boldsymbol{q}))=-\alpha_{s,{\boldsymbol{k}}_{s}}(\boldsymbol{q})$ for all $1\le m\le m_s$ if $s\in\mathcal R$, and noting that $\Big (\sum_{i\in\mathcal I_s} (-1-\log(q_{s,i}))\mathrm{d}q_{s,i}\Big)\cdot q_s=-1+h(q_s)$ as well as $L_s\circ \mathcal E_s(q_s)=1$, we get $\lambda_s=-\alpha_{s,{\boldsymbol{k}}_{s}}(\boldsymbol{q})$. Then, identifying the coefficients of the linear forms involved in \eqref{Ds} we can get
$$
q_{s,i}= |a_{i,k_s}|^{\frac{h(q_s)-\sum_{m=1}^{m_s}\lambda_{s,m_s}}{\chi_{k_s}(q_s)}}\prod_{m=1}^{m_s} |a_{i,k^{(m)}_s}|^{\frac{\lambda_{s,m}}{\chi_{k^{(m)}_s}(q_s)}}, \ \forall\, i\in \mathcal I_s.
$$
Thus, $(i)$  and $(ii)$ are established for $r=s$. Moreover, $(iii)$ holds automatically since the condition is empty for $r=s$.

Next, suppose that $s\ge 2$ and $1\le r\le s-1$. Let us first prove property $(iii)$ that is for all $r+1\le r_1\le s$ one has $ \mathrm{D}_r(\alpha_{r_1,\boldsymbol{k}_{r_1}})(\boldsymbol{q})\cdot q_r=0$ (the same calculation  as the one to follow works for any $(k'_1,\ldots,k'_s)\in\prod_{r=1}^s A_r$ in place of $(k_1,\ldots,k_s)$). At first, note that in \eqref{recalpha} written for $(r_1,\boldsymbol{k}_{r_1})$ at $\boldsymbol{q}$, only the terms indexed by  $r'\ge r$ can have a non vanishing partial differential with respect to $r$. Starting from \eqref{recalpha}, a simple calculation then yields, for all $i\in\mathcal I_r$, 
$$
\frac{\partial \alpha_{r,\boldsymbol{k}_{r}}}{\partial q'_{r,i}}(\boldsymbol{q})=\frac{-|\log(|a_{i,k_r}|)|}{\chi_{k_{r}}(q_{r})}\alpha_{r,\boldsymbol{k}_r}(\boldsymbol{q})
$$
and for $r+1\le r_1\le s$
\begin{align}\label{decomppartialder}
\frac{\partial \alpha_{r_1,\boldsymbol{k}_{r_1}}}{\partial q'_{r,i}}(\boldsymbol{q})=\frac{-|\log(|a_{\Pi_{r,r_1}(i),k_{r_1}}|)|}{\chi_{k_{r_1}}(q_{r_1})}\alpha_{r,\boldsymbol{k}_r}(\boldsymbol{q})&-\frac{\chi_{k_{r_1}}(\Pi_{r,r_1}q_{r})}{\chi_{k_{r_1}}(q_{r_1})} \frac{\partial \alpha_{r,\boldsymbol{k}_{r}}}{\partial q'_{r,i}}(\boldsymbol{q})\\
\nonumber&-\sum_{r'=r+1}^{r_1-1} \frac{\chi_{k_{r_1}}(\Pi_{r',r_1}q_{r'})}{\chi_{k_{r_1}}(q_{r_1})} \frac{\partial \alpha_{r',\boldsymbol{k}_{r'}}}{\partial q_{r,i}}(\boldsymbol{q}).
\end{align}
Applying both sides of the above equation to $q_r$ and remembering \eqref{Dalpharq}, one gets that the two first terms of the right hand side cancel, hence

$$
\mathrm{D}_r(\alpha_{r_1,\boldsymbol{k}_{r_1}})(\boldsymbol{q})\cdot q_r=-\sum_{r'=r+1}^{r_1-1} \frac{\chi_{k_{r_1}}(\Pi_{r',r_1}q_{r'})}{\chi_{k_{r_1}}(q_{r_1})} \mathrm{D}_r(\alpha_{r',\boldsymbol{k}_{r'}})(\boldsymbol{q})\cdot q_r.
$$
The desired property then follows by an immediate recursion on $r_1$. 

To get $(i)$ and $(ii)$, note that  due to \eqref{gendiff}, in which we take the $r$-th partial differential, 
\begin{align*}
&\Big (\sum_{r_1=r}^s h(q_{r_1})\mathrm{D}_r (\alpha_{r_1,{\boldsymbol{k}}_{r_1}})(\boldsymbol{q})\Big )+\alpha_{r,{\boldsymbol{k}}_{r}}(\boldsymbol{q})\mathrm{D}(h_{|(\mathbb{R}_+^*)^{\mathcal I_{r}}})(q_{r})\\&
=\sum_{r_1=r}^s\lambda_{r_1} L_{r_1}\circ \mathcal E_r+ \sum_{m=1}^{m_{r_1}}\lambda_{r_1,m}\big( \mathrm{D}_{r}(\alpha_{r_1,{\boldsymbol{k}}_{r_1}})(\boldsymbol{q})-\mathrm{D}_{r} (\alpha_{r_1,{\boldsymbol{k}}^{(m)}_{r_1}})(\boldsymbol{q})\big)\\
&=\lambda_{r} L_{r}\circ \mathcal E_r+\sum_{r_1=r}^s \sum_{m=1}^{m_{r_1}}\lambda_{r_1,m}\big ( \mathrm{D}_{r}(\alpha_{r_1,{\boldsymbol{k}}_{r_1}})(\boldsymbol{q})-\mathrm{D}_{r} (\alpha_{r_1,{\boldsymbol{k}}^{(m)}_{r_1}})(\boldsymbol{q})\big) .
\end{align*}
Applying to $q_r$ the left hand side of the first equality and the right hand side of the second one,  and taking $(iii)$ and \eqref{Dalpharq} into account  we conclude that $\lambda_r=-\alpha_{r,{\boldsymbol{k}}_{r}}(\boldsymbol{q})$, that is $(i)$ (indeed, $h(q_{r})\mathrm{D}_r (\alpha_{r,{\boldsymbol{k}}_{r}})(\boldsymbol{q})\cdot q_r+\alpha_{r,{\boldsymbol{k}}_{r}}(\boldsymbol{q})\mathrm{D}(h_{|(\mathbb{R}_+^*)^{\mathcal I_{r}}})(q_{r})\cdot q_r=-\alpha_{r,{\boldsymbol{k}}_{r}}(\boldsymbol{q})$ and $\lambda_{r} L_{r}\circ \mathcal E_r\cdot q_r=\lambda_r$, while all the other terms vanish). Consequently, 
\begin{align}
\label{Fundamentalequation}
\Big (\sum_{r_1=r}^s h(q_{r_1})\mathrm{D}_r (\alpha_{r_1,{\boldsymbol{k}}_{r_1}})(\boldsymbol{q})\Big )-\alpha_{r,{\boldsymbol{k}}_{r}}(\boldsymbol{q})&\sum_{i\in\mathcal I_r} \log(q_i)\mathrm{d}q'_i\\
\nonumber&=\sum_{r_1=r}^s \sum_{m=1}^{m_{r_1}}\lambda_{r_1,m}\big ( \mathrm{D}_{r}(\alpha_{r_1,{\boldsymbol{k}}_{r_1}})(\boldsymbol{q})-\mathrm{D}_{r} (\alpha_{r_1,{\boldsymbol{k}}^{(m)}_{r_1}})(\boldsymbol{q})\big ).
\end{align}

Also, developing further the expression of $\frac{\partial \alpha_{r_1,\boldsymbol{k}_{r_1}}}{\partial q'_{r,i}}(\boldsymbol{q})$ provided by \eqref{decomppartialder}, by decomposing each $\frac{\partial \alpha_{r',\boldsymbol{k}_{r'}}}{\partial q_{r,i}}(\boldsymbol{q})$ in the sum $\sum_{r'=r+1}^{r_1-1} \frac{\chi_{k_{r_1}}(\Pi_{r',r_1}q_{r'})}{\chi_{k_{r_1}}(q_{r_1})} \frac{\partial \alpha_{r',\boldsymbol{k}_{r'}}}{\partial q_{r,i}}(\boldsymbol{q})$, for all $i\in\mathcal I_r$ one gets  $(\alpha_{r,\boldsymbol{k}_r}(\boldsymbol{q}))^{-1}\frac{\partial \alpha_{r,\boldsymbol{k}_{r}}}{\partial q'_{r,i}}(\boldsymbol{q})=\frac{-|\log(|a_i,k_{r}|)|}{\chi_{k_{r}}(q_{r})}$ and for $r+1\le r_1\le s$
\begin{align*}
&(\alpha_{r,\boldsymbol{k}_r}(\boldsymbol{q}))^{-1}\frac{\partial \alpha_{r_1,\boldsymbol{k}_{r_1}}}{\partial q'_{r,i}}(\boldsymbol{q})\\
&=\frac{-|\log(|a_{\Pi_{r,r_1}(i),k_{r_1}}|)|}{\chi_{k_{r_1}(q_{r_1})}}\\&\qquad +\sum_{\ell=2}^{r_1-r+1} (-1)^\ell\sum_{r_2=r}^{r_1-1}\cdots\sum_{r_\ell=r}^{r_{\ell-1}-1} \frac{1}{\chi_{k_{r_1}}(q_{r_1})}\Big (\prod_{j=2}^\ell \frac{\chi_{k_{r_{j-1}}}(\Pi_{r_j,r_{j-1}}q_{r_j})}{\chi_{k_{r_j}}(q_{r_j})}\Big ) |\log(|a_{\Pi_{r,r_\ell}(i),k_{r_\ell}}|)|\\
\\
&=A_{r,\boldsymbol{k}_{r_1}}(\boldsymbol{q})\cdot (-|\log(|a_{i,k_{r}}|)|)+A'_{r,\boldsymbol{k}_{r_1},i}(\boldsymbol{q}),
\end{align*}
where $A_{r,\boldsymbol{k}_{r_1}}(\boldsymbol{q})\cdot (-|\log(|a_{i,k_{r}}|)|)$ contains only the terms such that $r_\ell=r$,  and 
\begin{align*}
&A'_{r,\boldsymbol{k}_{r_1},i}(\boldsymbol{q})\\
&= \frac{-|\log(|a_{i,k_{r_1}}|)|}{\chi_{k_{r_1}(q_{r_1})}}\\
&\qquad+ \sum_{\ell=2}^{r_1-r+1} (-1)^\ell\sum_{r_2=r+1}^{r_1-1}\cdots\sum_{r_{\ell}=r+1}^{r_{\ell-1}-1} \frac{1}{\chi_{k_{r_1}}(q_{r_1})}\Big (\prod_{j=2}^{\ell} \frac{\chi_{k_{r_{j-1}}}(q_{r_j})}{\chi_{k_{r_j}}(q_{r_j})}\Big ) \frac{-|\log(|a_{i,k_{r_\ell}}|)|}{\chi_{k_{r_\ell}}(q_{r_\ell})}\\
&= \frac{-|\log(|a_{\Pi_{r+1,r_1}(\Pi_{r,r+1}(i)),k_{r_1}}|)|}{\chi_{k_{r_1}(q_{r_1})}}\\
&\qquad+ \sum_{\ell=2}^{r_1-r} (-1)^\ell\sum_{r_2=r+1}^{r_1-1}\cdots\sum_{r_{\ell}=r+1}^{r_{\ell-1}-1} \frac{\displaystyle \Big (\prod_{j=2}^{\ell} \frac{\chi_{k_{r_{j-1}}}(\Pi_{r_j,r_{j-1}}q_{r_j})}{\chi_{k_{r_j}}(q_{r_j})}\Big ) \frac{-|\log(|a_{\Pi_{r+1,r_\ell}(\Pi_{r,r+1}(i)),k_{r_\ell}}|)|}{\chi_{k_{r_\ell}}(q_{r_\ell})}}{\chi_{k_{r_1}}(q_{r_1})}\\
&=(\alpha_{r+1,\boldsymbol{k}_{r+1}}(\boldsymbol{q}))^{-1}\frac{\partial \alpha_{r_1,\boldsymbol{k}_{r_1}}}{\partial q_{r+1,\Pi_{r,r+1}(i)}}(\boldsymbol{q}).
\end{align*}
Recall that given $r\le r_1\le s$, $1\le m\le m_{r_1}$ and $\boldsymbol{k}^{(m)}_{r_1}=(k^{(m)}_{1},\ldots, k^{(m)}_{r_1})$, $\boldsymbol{k}^{(m)}_{r}$ stands for $(k^{(m)}_{1},\ldots, k^{(m)}_{r})$). Then, setting $\beta_{\boldsymbol{k}_r,\boldsymbol{k}_{r_1},i}(\boldsymbol{q})=\alpha_{r,\boldsymbol{k}_r}(\boldsymbol{q}))^{-1}\frac{\partial \alpha_{r_1,\boldsymbol{k}_{r_1}}}{\partial q_{r,i}}(\boldsymbol{q})$ and recalling \eqref{delta0} and \eqref{deltam}, we deduce from the previous computations and \eqref{Fundamentalequation}
 that 
 \begin{align*}
 \log(q_{r,i})&=\sum_{r_1=r}^s\Big (h(q_{r_1})-\sum_{m=1}^{m_{r_1}}\lambda_{r_1,m}\Big )\beta_{\boldsymbol{k}_r,\boldsymbol{k}_{r_1},i}(\boldsymbol{q})+\sum_{r_1=r}^s \sum_{m=1}^{m_{r_1}}\lambda_{r_1,m} \beta_{\boldsymbol{k}^{(m)}_r,\boldsymbol{k}^{(m)}_{r_1},i}(\boldsymbol{q})\\
 &=\delta^{(0)}_r(\boldsymbol{q})\cdot (-|\log(|a_{i,k_{r}}|)|) +\sum_{r_1=r}^s\sum_{m=1}^{m_r}{\delta^{(m)}_{r,r_1}(\boldsymbol{q}) (-|\log ( |a_{i,k^{(m)}_r}|})|\\
 &\quad +\sum_{r_1=r+1}^s\Big (h(q_{r_1})-\sum_{m=1}^{m_{r_1}}\lambda_{r_1,m}\Big )\beta_{\boldsymbol{k}_{r+1},\boldsymbol{k}_{r_1},\Pi_{r,r+1}(i)}(\boldsymbol{q}) \\
 &\quad +\sum_{r_1=r+1}^s \sum_{m=1}^{m_{r_1}}\lambda_{r_1,m} \beta_{\boldsymbol{k}^{(m)}_r,\boldsymbol{k}^{(m)}_{r_1},\Pi_{r,r+1}(i)}(\boldsymbol{q}).
\end{align*}
Consequently, 
$$
\log(q_{r,i})=\delta^{(0)}_r(\boldsymbol{q}) \log(|a_{i,k_{r}}|)+\Big (\sum_{r_1=r}^s\sum_{m=1}^{m_r}{\delta^{(m)}_{r,r_1}(\boldsymbol{q}) \log (|a_{i,k^{(m)}_r}|})\Big )+\log(q_{r+1,\Pi_{r,r+1}(i)}).
$$
\end{proof}

\begin{proof}[Proof of Corollary~\ref{corpreconclusion}]One has 
\begin{align*}
\sum_{r=1}^s\alpha_{r,\boldsymbol{k}_r}(\boldsymbol{q})h(q_r)&=\sum_{r=1}^s\alpha_{r,\boldsymbol{k}_r}(\boldsymbol{q})\sum_{i\in\mathcal I_r}(-q_{r,i})\log(q_{r,i})\\
&=\sum_{r=1}^s\alpha_{r,\boldsymbol{k}_r}(\boldsymbol{q}) \sum_{i\in\mathcal I_r}(-q_{r,i})\sum_{r'=r}^s\sum_{k\in A_{r'}}\gamma_{r',k} \log(|a_{i,k}|)\\
&=\sum_{r=1}^s\alpha_{r,\boldsymbol{k}_r}(\boldsymbol{q}) \sum_{r'=r}^s\sum_{k\in A_{r'}}\gamma_{r',k}\chi_k(q_r)\\
&=\sum_{r'=1}^s\sum_{k\in A_{r'}}\gamma_{r',k} \sum_{r=1}^{r'} \alpha_{r,\boldsymbol{k}_r}(\boldsymbol{q}) \chi_k(q_r)\\
&=\sum_{r'=1}^s\sum_{k\in A_{r'}}\Big (\gamma_{r',k} \alpha_{r',\boldsymbol{k}_{r'}}(\boldsymbol{q}) \chi_k(q_{r'}) +\gamma_{r',k}  \sum_{r=1}^{r'-1} \alpha_{r,\boldsymbol{k}_r}(\boldsymbol{q}) \chi_k(q_r)\Big)
\end{align*}
If $r'=1$, we notice that  $\alpha_{r',\boldsymbol{k}_{r'}}(\boldsymbol{q}) \chi_k(q_r)= \frac{1}{\chi_{k_1}(q_1)} \chi_k(q_1)=1$, since $ \chi_k(q_1)$ does not depend on $k\in A_1$. If $r'\ge 2$, setting 
$\widetilde{\boldsymbol{k}}_{r'}=(k_1,\ldots,k_{r'-1},k)$, since $\alpha_{r',\boldsymbol{k}_{r'}}(\boldsymbol{q}) =\alpha_{r',\widetilde {\boldsymbol{k}}_{r'}}(\boldsymbol{q})$, we have  
$$
\alpha_{r',\boldsymbol{k}_{r'}}(\boldsymbol{q}) \chi_k(q_{r'})=\alpha_{r',\widetilde {\boldsymbol{k}}_{r'}}(\boldsymbol{q}) \chi_k(q_{r'})=1-\sum_{r=1}^{r'-1}\chi_{k}(q_r)  \alpha_{r,\boldsymbol{k}_r}(\boldsymbol{q}).
$$ It follows that $\gamma_{r',k} \alpha_{r',\boldsymbol{k}_{r'}}(\boldsymbol{q}) \chi_k(q_{r'}) +\gamma_{r',k}  \sum_{r=1}^{r'-1} \alpha_{r,\boldsymbol{k}_r}(\boldsymbol{q}) \chi_k(q_r)=\gamma_{r',k}$ for all $1\le r'\le s$ and $k\in A_{r'}$,  hence 
$$
 \sum_{r=1}^s\alpha_{r,\boldsymbol{k}_r}(\boldsymbol{q})h(q_r)=\sum_{r'=1}^s\sum_{k\in A_{r'}}\gamma_{r',k}=\sum_{r'=1}^s\delta_{r'}.
 $$  
\end{proof}

\subsection{Proof of Theorem~\ref{Application}}Recall that  $\delta$ is the solution of $a^{\delta}+c^{\delta}=1$, that is the box dimension of $\pi^{\{1\}}(K)$. 

By definition, $\mathcal I^D_1=\mathcal I=\{1,2,\ldots,N+1\}$ and once $\mathcal I$ is endowed with the standard order,  $\mathcal I^D_2=\mathcal I^D_3=\{1,N+1\}$. The same holds with $D$ replaced by $D'$. One has $s(D)=s(D')=3$. In each case the associated $A_r$ are singletons: for $D$, $A_1=\{3\}$, $A_2=\{1\}$ and  $A_3=\{2\}$, while for $D'$, $A_1=\{3\}$, $A_2=\{2\}$ and  $A_3=\{1\}$. 

A simple verification shows that $\overline \Delta_0(D)$ is attained at $(0,\gamma)$, with $\gamma=((\gamma_{1,3}),(\gamma_{2,2}),(\gamma_{3,1}))$ that we denote by $((\gamma_1),(\gamma_2),(\gamma_3))$ such that the $\gamma_i$ are the real numbers given by  $\gamma_3=1$, $\gamma_2=0$ and $\gamma_1$ he unique solution of $N N^{-\gamma_1}b+N^{-\gamma_1}(1-b)=1$. 

Moreover, $q_2:=q_2\big (D,((0, \gamma_2),(0,\gamma_3))\big)=(b,1-b)=q_3(D,(0,\gamma_3))=:q_3$, and $q_1:=q_1\big(D,((0,\gamma_1),(0,\gamma_2),(0,\gamma_3))\big)=\big (\underbrace{N^{-\gamma_1}b,\ldots,N^{-\gamma_1}b}_{N \, \text{times}}, N^{-\gamma_1}(1-b)\big )$. 

Similarly, $\overline \Delta_0(D')$ is attained at $(0,\gamma')$, with $\gamma'=((\gamma'_1),(\gamma'_2),(\gamma'_3))$, where the $\gamma'_i$ are real numbers given by  $\gamma'_3=\delta$, $\gamma'_2=0$ and $\gamma'_1$, the unique solution of $N N^{-\gamma'_1}a^\delta+N^{-\gamma'_1}c^\delta=1$. Moreover, $q'_2:=q_2\big(D',((0, \gamma'_2),(0,\gamma'_3))\big)=(a^\delta,c^\delta)=q_3(D',(0,\gamma'_3))=:q'_3$, and $q'_1:=q_1(D',((0,\gamma'_1),(0,\gamma'_2),(0,\gamma'_3)))=\big (\underbrace{N^{-\gamma'_1}a^\delta,\ldots,N^{-\gamma'_1}a^\delta}_{N \, \text{times}}, N^{-\gamma'_1}c^\delta\big )$. 

Moreover, $\overline \Delta_0 (D'')\le \overline \Delta_0 (D)$ since  $\gamma''=\big (0, ((\gamma_1), (\gamma_2,\gamma_3))\big )\in \Gamma_{D''}$ and $\delta(0,\gamma'')=\delta(0,\gamma)$. 

By construction,  $\alpha^D_1(q_1)$,  $\alpha^{D'}_1(q'_1)$, $\alpha^D_2(q_1,q_2)$ and $\alpha^{D'}_2(q'_1,q'_2)$ are positive. Let us study the signs of $\alpha^D_3(q_1,q_2,q_3)$ and $\alpha_3^{D'}(q'_1,q'_2,q'_3)$. 

By definition, one has 
\begin{align}
\nonumber&\chi_2(q_3)\alpha^D_3(q_1,q_2,q_3)\\
\nonumber&=1-\chi_2(q_2)\alpha^D_2(q_1,q_2)-\chi_2(q_1)\alpha^D_1(q_1)\\
\nonumber&=1-\frac{\chi_2(q_2)}{\chi_1(q_2)}\Big (1-\chi_1(q_1)\alpha^D_1(q_1)\Big)-\chi_2(q_1)\alpha^D_1(q_1)\\
\nonumber&=1-\frac{\chi_2(q_2)}{\chi_1(q_2)}\Big (1-\frac{\chi_1(q_1)}{\chi_3(q_1)}\Big)-\frac{\chi_2(q_1)}{\chi_3(q_1)}\\
\label{ineqD}&=1-\frac{b\log(b)+(1-b)\log(1-b)}{b\log(a)+(1-b)\log(c)}\Big (1-\frac{b\log(a)+N^{-1}(1-b)\log(c)}{b\log(1/N)+N^{-1}(1-b)\log(1/N)}\Big )\\
\nonumber&\quad \quad -\frac{b\log (b)+N^{-1}(1-b)\log(1-b)}{b\log(1/N)+N^{-1}(1-b)\log(1/N)}.
\end{align}

We notice that $\frac{b\log(b)+(1-b)\log(b)}{b\log(a)+(1-b)\log(c)}=\delta \frac{b\log(b)+(1-b)\log(b)}{b\log(a^\delta)+(1-b)\log(c^\delta)}\le \delta<1$, since for all $q\in (0,1)$, $\frac{b\log(b)+(1-b)\log(b)}{b\log(q)+(1-b)\log(1-q)}\le 1$.  Due to \eqref{ineqD} this is enough to conclude that $\alpha^D_3(q_1,q_2,q_3)>0$ for $N$ large enough.

We can also write 
\begin{align}
\nonumber&\chi_1(q'_3)\alpha^{D'}_3(q'_1,q'_2,q'_3)\\
\nonumber&=1-\chi_1(q'_2)\alpha^{D'}_2(q'_1,q'_2)-\chi_1(q'_1)\alpha^{D'}_1(q'_1)\\
\nonumber&=1-\frac{\chi_1(q'_2)}{\chi_2(q'_2)}\Big (1-\chi_2(q'_1)\alpha^{D'}_1(q'_1)\Big)-\chi_1(q'_1)\alpha^{D'}_1(q'_1)\\
\nonumber&=1-\frac{\chi_1(q'_2)}{\chi_2(q'_2)}\Big (1-\frac{\chi_2(q'_1)}{\chi_3(q'_1)}\Big)-\frac{\chi_1(q'_1)}{\chi_3(q'_1)}\\
\nonumber &=1-\frac{a^\delta\log(a)+c^\delta \log(c)}{a^\delta\log(b)+c^\delta \log(1-b)}\Big (1-\frac{a^\delta\log(b)+N^{-1}c^{\delta}\log(1-b)}{a^\delta\log(1/N)+N^{-1}c^\delta\log(1/N)}\Big )\\
\nonumber&\quad \quad -\frac{a^\delta\log(a)+N^{-1}c^\delta\log(c)}{a^\delta\log(1/N)+N^{-1}c^\delta\log(1/N)}.
\end{align}
Recall that $b_0$ is the unique $b\in (0,a)$ such that $a^\delta\log(a/b)+c^\delta\log(c/(1-b))=0$. For $b\in (0,b_0)$, one has $\frac{a^\delta\log(a)+c^\delta \log(c)}{a^\delta\log(b)+c^\delta \log(1-b)}<1$ so for $N$ large enough $\alpha^{D'}_3(q'_1,q'_2,q'_3)>0$. For $b=b_0$, $\frac{a^\delta\log(a)+c^\delta \log(c)}{a^\delta\log(b)+c^\delta \log(1-b)}=1$ and the sign of $\alpha^{D'}_3(q'_1,q'_2,q'_3)$ is that of $a^\delta\log(b_0/a)+N^{-1}c^\delta\log((1-b_0)/c)=(N^{-1}-1)c^\delta\log((1-b_0)/c)$. Since by construction one has $b_0+c<1$, we get $\alpha^{D'}_3(q'_1,q'_2,q'_3)<0$ independently of $N$. And for  $b\in (b_0,a)$, $\frac{a^\delta\log(a)+c^\delta \log(c)}{a^\delta\log(b)+c^\delta \log(1-b)}>1$, so for $N$ large enough one has $\alpha^{D'}_3(q'_1,q'_2,q'_3)<0$.

\subsection{Proof of Corollary~\ref{cormain}} For $(D^{(\ell)})_{\ell=1}^L\in\widetilde{\boldsymbol{D}}$ and $\boldsymbol{q}\in\mathscr{Q}_D$, collect all the indices $\ell_1<\cdots<\ell_s$ such that $C^D_{\ell_r}({\boldsymbol{q}}^D)>0$ for $1\le r\le s$. By construction, $\big ((D_{\ell_{r}})_{r=1}^s, (q_{\ell_r})_{r=1}^s\big )\in\mathscr C$ with $C^D_{\ell_r}({\boldsymbol{q}}^D)=\alpha_r((q_{\ell_r})_{r=1}^s)$, and 
$$
\min_{1\le\ell\le L}\sum_{\ell'=1}^\ell C^D_{\ell'}(\boldsymbol{q}) \widetilde {h}^{D^{(\ell')}}(q_{\ell'})+ \sum_{\ell'=\ell+1}^L C^D_{\ell'}(\boldsymbol{q}) h(q_{\ell'})=\Delta\big ((D_{\ell_{r}})_{r=1}^s, (q_{\ell_r})_{r=1}^s\big ). 
$$
This is enough to conclude. 

\subsection{Proof of Proposition~\ref{propKol}} \eqref{B2} implies \eqref{inegKol}:
let $D=(D_r)_{r=1}^{s(D)}\in \boldsymbol{D}$ and consider the associated sets $A_{r,m}$, $1\le r\le s(D)$, $1\le m\le m_r$ as defined in Section~\ref{Gsponge} and rewritten as  $(A^{(\ell)})_{\ell=1}^L\in\widetilde {\boldsymbol{D}}$, and for $1\le \ell\le L$ take $k_\ell$ as in \eqref{exform}. Set $\mathscr L_r=\{1\le \ell\le L: \, A^{(\ell)}=A_{r,m} \text{ for some }1\le m\le m_r\}$. Then, for $1\le r \le s(D)$ and $k\in A_r$,  if $k\in A^{(\ell)}=A_{r,m}$,  set $\gamma_{r,k}=\delta^D_\ell$ if $k=k_\ell$, and $\gamma_{r,k}=0$ otherwise (this latter case can occur only if $\#A^{(\ell)}\ge 2$). By construction, setting $\gamma_r=(\gamma_{r,k})_{k\in A_r}$, it is easily checked that $(0,\gamma=(\gamma_r)_{r=1}^{s(D)})\in \Gamma_{D}$, and $\delta(0,\gamma)= \sum_{\ell=1}^L\delta^D_\ell$, which by \eqref{B2} is enough to get~\eqref{inegKol}. 

Suppose that there exists $(D^{(\ell)})_{\ell=1}^L\in \widetilde{\boldsymbol{D}}$ such that the right-hand side of \eqref{inegKol} is attained at $(D^{(\ell)})_{\ell=1}^L$, and the associated ${\boldsymbol{q}}^D=(q^D_\ell)_{\ell=1}^L$ satisfies  $C^{D}_\ell({\boldsymbol{q}}^D)\ge 0$ for all $1\le \ell\le L$. A direct calculation (similar to and even simpler  than that of Corollary~\ref{corpreconclusion}) using the definition of $\boldsymbol{q}^D$ shows that $\sum_{\ell=1}^L\delta^D_\ell=\sum_{\ell=1}^L C^D_\ell(\boldsymbol{q}) h(q^D_\ell)$, which is enough to conclude.

\end{document}